\documentclass[11pt,reqno]{amsart}
\usepackage[T1]{fontenc}
\usepackage{lmodern}
\usepackage{amsmath,amssymb,amsthm,mathtools}
\usepackage{microtype}
\usepackage{graphicx,tikz}
\usetikzlibrary{arrows.meta,calc}
\usepackage[a4paper,margin=30mm]{geometry}
\usepackage{enumitem}
\usepackage{verbatim}
\usepackage{url}
\input xy
\xyoption{all}
\parskip=\smallskipamount
\usepackage[hidelinks,pdfencoding=auto,psdextra]{hyperref}
\hypersetup{
  pdftitle={Equidimensional holomorphic immersions of parallelizable Stein manifolds},
  pdfauthor={Yun-Heng Du, Franc Forstneri\v{c}, Song-Yan Xie},
  pdfsubject={Holomorphic immersion approximation and the fixed-complex-structure Stein immersion problem},
  pdfkeywords={Stein manifold, equidimensional holomorphic immersion, convex approximation, holomorphic parallelizability, holomorphic h-principle}
}
\numberwithin{equation}{section}
\newtheorem{theorem}{Theorem}[section]
\newtheorem{proposition}[theorem]{Proposition}
\newtheorem{lemma}[theorem]{Lemma}
\newtheorem{corollary}[theorem]{Corollary}
\theoremstyle{definition}

\newtheorem{problem}[theorem]{Problem}
\newcommand{\C}{\mathbb C}
\newcommand{\R}{\mathbb R}
\newcommand{\Z}{\mathbb Z}
\newcommand{\N}{\mathbb N}
\newcommand{\OO}{\mathcal O}
\newcommand{\Id}{\operatorname{Id}}
\newcommand{\dd}{\mathrm d}

\DeclareMathOperator{\GL}{GL}
\DeclareMathOperator{\dist}{dist}
\DeclareMathOperator{\supp}{supp}
\DeclareMathOperator{\CT}{CT}
\DeclareMathOperator{\Rea}{Re}
\DeclareMathOperator{\Ima}{Im}

\DeclareMathOperator{\Int}{int}

\newcommand{\eps}{\varepsilon}
\setlist[enumerate,1]{label=\textup{(\roman*)},leftmargin=2.3em}
\title[Equidimensional holomorphic immersions]{Equidimensional holomorphic immersions\\of parallelizable Stein manifolds}
\author{Yun-Heng Du}
\address[Yun-Heng Du]{Academy of Mathematics and Systems Science, Chinese Academy of Sciences, Beijing 100190, China}
\email{duyunheng@amss.ac.cn}

\author{Franc Forstneri\v{c}}
\address[Franc Forstneri\v{c}]{Faculty of Mathematics and Physics, University of Ljubljana, Jadranska 19, 1000 Ljubljana, Slovenia; Institute of Mathematics, Physics, and Mechanics, Jadranska 19, 1000 Ljubljana, Slovenia}
\email{franc.forstneric@fmf.uni-lj.si}

\author{Song-Yan Xie}
\address[Song-Yan Xie]{State Key Laboratory of Mathematical Sciences, Academy of Mathematics and Systems Science, Chinese Academy of Sciences, Beijing 100190, China; School of Mathematical Sciences, University of Chinese Academy of Sciences, Beijing 100049, China}
\email{xiesongyan@amss.ac.cn}
\date{\today}
\subjclass[2020]{32E30, 32H02, 32Q28, 32Q56}
\keywords{Stein manifold, equidimensional holomorphic immersion, convex approximation, holomorphic parallelizability, holomorphic h-principle}
\begin{document}
\raggedbottom
\begin{abstract}
We prove that every Stein manifold of complex dimension \(n\ge1\) with trivial 
holomorphic tangent bundle admits a local biholomorphism to \(\C^n\), which 
can be chosen to be surjective with every fibre infinite. For \(n>1\), this 
resolves the long-standing equidimensional existence problem in the 
homotopy principle for holomorphic immersions and submersions of Stein manifolds to complex Euclidean spaces.
Applications concern the existence of closed holomorphic
coframes with prescribed integral cohomology classes and of holomorphic 
symplectic and contact forms on Stein manifolds.
\end{abstract}
\maketitle

\section{Introduction}
\label{sec:introduction}

The following theorem is a simplified version of our main result, Theorem~\ref{thm:main}. 

\begin{theorem}\label{thm:main0} Every Stein manifold $X$ of complex dimension $n\ge 1$ with trivial holomorphic tangent bundle $TX$ admits a holomorphic immersion $X\to\C^n$. More precisely, every complex vector bundle isomorphism $\Theta:TX\stackrel{\cong}{\longrightarrow}X\times\C^n$ is homotopic, through such isomorphisms, to the differential of a holomorphic immersion $f:X\to\C^n$. The immersion can be chosen to be surjective, with every fibre infinite.
\end{theorem} 

Conversely, the differential of a holomorphic immersion $X^n\to\C^n$ gives a holomorphic trivialization $TX\cong X\times\C^n$. By the Oka--Grauert principle \cite{Grauert1958}, the holomorphic tangent bundle $TX$ is holomorphically trivial if and only if it is topologically trivial. The existence assertion in Theorem~\ref{thm:main0} can equivalently be stated as follows: 

{\em Every Stein $n$-manifold with trivial tangent bundle is a Riemann domain over $\C^n$.}

For $n=1$, this was proved by Gunning and Narasimhan \cite{GunningNarasimhan1967}. 
In this case, $X$ is an open Riemann surface and its tangent bundle is 
necessarily trivial. For $n>1$, Theorem \ref{thm:main0} answers the 
long-standing open problem whether the homotopy principle (h-principle) 
for holomorphic immersions and submersions of Stein manifolds to 
complex Euclidean spaces also holds in the equidimensional case.
Although the problem was likely known since the early 1960s, 
the first discussion of it that we are aware of appears in Gromov's monograph \cite[p.~70]{Gromov1986} from 1986. It was subsequently discussed by 
Bell and Narasimhan~\cite[p.~19]{BellNarasimhan1998}, who
gave some explicit examples, and Forstneri\v{c}  
\cite[Problem~1, p.~145]{Forstneric2003}, 
\cite[Problem~9.13.3]{Forstneric2017}. 

The following corollary is worth mentioning. 
By Forster \cite[Corollary 2]{Forster1967}, every smooth closed complex 
hypersurface in $\C^{n+1}$ is parallelizable.

\begin{corollary}
Every closed smooth complex hypersurface in $\C^{n+1}$ admits
a holomorphic immersion to $\C^n$.
\end{corollary}

%
%
\subsection{Historical background of the immersion and submersion problems}
\label{SS:historical}
Bishop~\cite{Bishop1961AJM} and Narasimhan~\cite{Narasimhan1960AJM} 
established in the early 1960s that every Stein manifold of complex dimension 
$n\ge 1$ admits a proper holomorphic map to $\C^{n+1}$, a proper 
holomorphic immersion into $\C^{2n}$, and a proper 
holomorphic embedding into $\C^{2n+1}$. Another major development of the 
time was the Oka--Grauert principle: \emph{on Stein manifolds 
and Stein spaces, analytic problems that admit a cohomological 
formulation have only topological obstructions}; see 
Grauert \cite{Grauert1958} and the exposition 
by Cartan \cite{Cartan1958}. This principle pertains in particular 
to questions concerning vector bundles and principal bundles on 
Stein spaces.

At about the same time, the h-principle for immersions between differentiable
manifolds was discovered by Smale \cite{Smale1959} (for immersions of
spheres into Euclidean spaces) and Hirsch \cite{Hirsch1959,Hirsch1961}. 
Given a differentiable map $f:X\to Y$, we denote by 
$Tf:TX\to TY$ its tangent map $Tf(x,v)=(f(x),\dd f_x(v))$
($x\in X$, $v\in T_xX$). Consider a commutative diagram
\begin{equation}\label{eq:dgm1}
\xymatrixcolsep{3pc}
\xymatrix{TX \ar[d] \ar[r]^{\Theta_0} &TY \ar[d] \\ X \ar[r]^{f_0} & Y}
\end{equation}
where $X$ and $Y$ are differentiable manifolds with $\dim X<\dim Y$ and 
$\Theta_0:TX\to TY$ is a fibrewise injective vector bundle map over $f_0$. 
The h-principle says that there is a homotopy $\{(f_t,\Theta_t)\}_{t\in[0,1]}$ 
of such pairs such that $f_1:X\to Y$ is an immersion and $\Theta_1=Tf_1$. 
In the equidimensional case $\dim X=\dim Y$, the result still holds if $X$ is 
an open manifold. In this case, immersions coincide with submersions
and with local diffeomorphisms. 

For $Y=\R^N$ with $N\ge n=\dim X$, the base map imposes no additional restriction. The result says that every vector bundle monomorphism $TX\hookrightarrow X\times\R^N$ over $X$ is homotopic, through such monomorphisms, to the differential of an immersion $f:X\to\R^N$. Here and below, for a Euclidean target, we tacitly identify the differential with the bundle 
map $(x,v)\mapsto(x,\dd f_x(v))$ over $X$. In particular, an open parallelizable $n$-manifold immerses in $\mathbb R^n$ \cite[Theorem~4.7]{Hirsch1961}. Po\'enaru's paper \cite{Poenaru1962} forms a link 
between immersion theory and the h-principle for smooth submersions 
from open manifolds, developed by Phillips~\cite{Phillips1967}.
In this case, the vector bundle map $\Theta_0$ in \eqref{eq:dgm1} is 
assumed to be fibrewise surjective (a vector bundle epimorphism), 
and the conclusion is that it is homotopic through such maps
to the tangent map of a submersion. See also 
Gromov's paper \cite{Gromov1969} on the subject.

These developments naturally raised the question of whether analogous 
h-principles hold for holomorphic immersions and submersions of Stein manifolds into complex Euclidean spaces.  
In 1971, Gromov and Eliashberg~\cite{GromovEliashberg1971} announced
the h-principle for holomorphic immersions of Stein \(n\)-manifolds
to $\C^N$ with \(N>n\). The proof was given by Gromov 
\cite[\S2.1.5]{Gromov1986}, and Kolari\v{c}~\cite{Kolaric2011} supplied 
further details and versions with approximation and holomorphic parameters.
Combining this with the topology of Stein manifolds and the
Oka--Grauert principle (see Ramspott \cite{Ramspott1965}) 
gives holomorphic immersions $X^n\to \C^{[3n/2]}$, 
and this bound is optimal for the class of all Stein $n$-manifolds. 
For a particular manifold, the bundle criterion may yield an immersion into a lower-dimensional Euclidean space. It shows in particular 
that every parallelizable Stein $n$-manifold admits a 
holomorphic immersion into $\mathbb C^{n+1}$.
See also \cite[\S9.6]{Forstneric2017}, especially 
\cite[Theorem 9.6.3]{Forstneric2017}. 

The corresponding h-principle for holomorphic submersions of Stein 
manifolds to Euclidean spaces was established considerably later.
The aforementioned result of Gunning and Narasimhan
\cite{GunningNarasimhan1967} says that every open Riemann surface 
$X$ admits a holomorphic function without critical points. 
The existence of noncritical holomorphic functions on an arbitrary 
Stein manifold of dimension $>1$ remained unresolved for decades. 
The question is discussed in \cite[p.~70]{Gromov1986}; see also the 
historical remarks in \cite[p.~143]{Forstneric2003}. 

In 2003, Forstneri\v{c}~\cite{Forstneric2003} established the h-principle for holomorphic submersions into lower-dimensional Euclidean spaces, leaving open the equidimensional case addressed by Theorem~\ref{thm:main0}.
He showed that if $X$ is a Stein manifold of complex dimension $n$ 
and $1\leq q<n$ then a complex vector bundle epimorphism 
$TX\to X\times \C^q$ is homotopic through such epimorphisms 
to the differential of a holomorphic submersion
$X\to\C^q$; see \cite[Theorem~II and Theorem~2.5]{Forstneric2003}.
(The proof is also presented in \cite[Theorem 9.13.1]{Forstneric2017}.) 
Combining this with the bundle-theoretic results of Ramspott
\cite{Ramspott1965} yields a holomorphic submersion
$X^n\to \C^{[(n+1)/2]}$, $n\geq2$, and this bound 
is sharp for the class of all Stein $n$-manifolds
(see \cite[Proposition 2.12]{Forstneric2003} 
or \cite[Corollary 9.13.2]{Forstneric2017}). In particular, every 
Stein manifold admits a noncritical holomorphic function. 
In \cite{Forstneric2016JEMS} this was extended to all Stein spaces.
Examples showing optimality of $[(n+1)/2]$ are obtained from 
Forster's manifolds 
\cite{Forster1970} (see \cite[Proposition 2.12]{Forstneric2003}), 
or from the examples of Ho et al.\ \cite{HoJacobowitzLandweber2012}.  
For parallelizable $X$, the formal obstruction vanishes for every $1\le q<n$, 
so there is a holomorphic submersion $X\to\C^{n-1}$. 
The subsequent paper \cite{Forstneric2004} established the existence 
and homotopy classification results for submersions of Stein manifolds
to more general targets.  

We emphasise that in the results of this paper the Stein structure on $X$ is 
kept fixed. This distinguishes the problem from the constructions 
of objects and structures on Stein manifolds which
allow a homotopic change of the Stein structure, as in \cite{ForstnericSlapar2007MZ,ForstnericSlapar2007MRL,GiraldoSanchezArellano2025,Joricke2025}.

%
%
\subsection{The main results}\label{ss:mainresults}
We denote by  \(\OO(X)\) the algebra of holomorphic functions
on a complex manifold $X$. A compact set $K\subset X$ is said to be
\(\OO(X)\)-convex if 
\[
	K=\widehat K_{\OO(X)}=\{x\in X: |f(x)|\le \max_K|f|
	\ \text{for every}\ f\in \OO(X)\}.
\]
For $X=\C^n$, such a set is said to be polynomially convex.
In general, $\widehat K_{\OO(X)}$ is called the \(\OO(X)\)-convex
hull of $K$. The following main theorem of the paper 
strengthens Theorem~\ref{thm:main0} by including approximation 
on compact holomorphically convex subsets.

\begin{theorem}\label{thm:main}
Assume that \(X\) is a Stein manifold of complex dimension \(n\ge1\),
\(K\subset X\) is a compact \(\OO(X)\)-convex subset,
\(f_0:X\to\C^n\) is a continuous map which is a holomorphic immersion 
on an open neighbourhood \(U\subset X\) of \(K\), and 
\[
 	\Theta_0:TX\overset{\cong}{\longrightarrow}X\times\C^n
\]
is a continuous complex vector bundle isomorphism satisfying
\(\Theta_0|_{TU}=\dd f_0|_{TU}\). 
Given $\varepsilon>0$, there exist a neighbourhood $V\subset U$ of $K$ 
and a continuous path $(f_t,\Theta_t)$, $t\in[0,1]$, starting at $(f_0,\Theta_0)$ and satisfying the following conditions.
\begin{enumerate}
\item 
For every $t\in[0,1]$, \(f_t:X\to\C^n\) is a continuous map such that 
$f_t|_V:V\to\C^n$ is a holomorphic immersion satisfying 
$\sup_{x\in K}|f_t(x)-f_0(x)|<\varepsilon$. 
\item 
For every $t\in[0,1]$, \(\Theta_t:TX\to X\times\C^n\) is a continuous complex 
vector bundle isomorphism which satisfies $\Theta_t=\dd f_t$ on $TX|_V=TV$.
\item
The map \(f_1:X\to\C^n\) is a holomorphic immersion and 
\(\Theta_1=\dd f_1\) on $TX$.
\end{enumerate}
\end{theorem}

Theorem~\ref{thm:main} proves existence with approximation in a prescribed 
formal homotopy class; it does not assert a parametric h-principle.
The main new analytic result underlying the proof 
is the following convex approximation theorem for holomorphic immersions.

%
%
\begin{theorem}\label{thm:cap}
Assume that \(K\subset\C^n\), \(n\ge1\), is a compact convex set,  
\(U\subset\C^n\) is an open neighbourhood of \(K\), and \(f:U\to\C^n\) is 
a holomorphic immersion. For every nonnegative integer \(r\) 
and every \(\varepsilon>0\) there is an entire 
holomorphic immersion \(F:\C^n\to\C^n\) such that 
\[
 	\|F-f\|_{C^r(K)}<\varepsilon.
\]
\end{theorem}

The $C^r(K)$ norm includes all derivatives of order at most \(r\) on $K$.
%

Theorem~\ref{thm:cap} extends to the equidimensional case the 
approximation theorem for holomorphic submersions $\C^n\to\C^q$, 
$1\le q<n$, on compact convex sets $K\subset\C^n$; 
see \cite[Theorem~9.12.2]{Forstneric2017} and 
\cite[Proposition~3.3]{Forstneric2003}.
It gives an affirmative answer to \cite[Problem~2, p.~145]{Forstneric2003}.
As observed in \cite[Problem 2]{Forstneric2003} and more explicitly in 
\cite[Theorem~9.13.4]{Forstneric2017}, the proof of 
\cite[Theorem~2.5]{Forstneric2003} reduces 
Theorem~\ref{thm:main} (and hence Theorem \ref{thm:main0})
to Theorem \ref{thm:cap}. 

The principal task of the present paper is therefore to prove Theorem~\ref{thm:cap}.

Applications in Section~\ref{sec:applications} include the existence of a 
surjective local biholomorphism from every connected parallelizable Stein 
\(n\)-fold to \(\C^n\), with all fibres infinite; see Corollary \ref{cor:surjective}.
Such a manifold also admits local biholomorphisms to complex tori of
dimension \(n\) in every homotopy class, as well as   
closed holomorphic coframes with prescribed integral cohomology
classes; see Corollary \ref{cor:torus-periods}. 
In Corollary~\ref{cor:low-dimensional-forms} we show that,
for Stein surfaces, triviality of the canonical bundle characterizes the 
existence of an exact holomorphic symplectic form, and for Stein threefolds, 
it characterizes the existence of a scalar-valued holomorphic contact form.
The results here give forms on $X$ itself. For earlier constructions 
of such forms on neighbourhoods of Stein skeleta, see 
\cite{Forstneric2020Contact} and \cite{GiraldoSanchezArellano2025}.

We mention a related problem which remains open; see
\cite[Problem 3, p.\ 146]{Forstneric2003} or 
\cite[Problem 9.14.4]{Forstneric2017}. It was proposed as a
possible way of proving 
Theorem \ref{thm:main0}. Nevertheless, it is interesting in its own right
since it concerns the existence of holomorphic functions that are 
noncritical on every leaf of a nonsingular holomorphic foliation
on a Stein manifold.

\begin{problem}
Assume that $X$ is a Stein manifold of dimension $n>1$, $1\le q<n$,
and $f_1,\ldots,f_q$ are holomorphic functions on $X$ satisfying 
$\dd f_1\wedge\cdots \wedge \dd f_q\ne 0$. 
Assume that $\theta$ is a continuous $(1,0)$-form on $X$ such that
\[
    \dd f_1\wedge\cdots \wedge \dd f_q \wedge \theta \ne 0
\]
at every point of $X$. Is $\theta$ homotopic to an exact holomorphic 
differential $\theta_1=\dd g$ in the space of $(1,0)$-forms on $X$ 
satisfying the above independence condition?
\end{problem}

That is, we are looking for a function $g\in \OO(X)$
whose restriction to every nonempty fibre $f^{-1}(z)$ ($z\in \C^q$)
of the holomorphic submersion $f=(f_1,\ldots,f_q)\colon X\to\C^q$
is noncritical. This problem seems to be open even for $q=1$,
i.e., when the fibres are hypersurfaces.

%
%
\subsection{The main ideas of the proof}
The proof of the analogue of Theorem \ref{thm:cap} for holomorphic
submersions $\C^n\to\C^q$ with $1\le q<n$ 
(see \cite[Theorem 9.12.2]{Forstneric2017}) proceeds as follows.  
Let $U\subset \C^n$ be a neighbourhood of a compact convex set 
$K\subset\C^n$ and $f:U\to\C^q$ be a holomorphic submersion.
Choose compact convex sets $L\subset L'\subset U$ such 
that $K$ is contained in the interior of $L$ 
and $L$ is contained in the interior of $L'$. Fix $\varepsilon>0$. 
By the Oka--Weil theorem and Cauchy estimates, there is a polynomial map 
$h:\C^n\to\C^q$ satisfying $\sup_{L'}|f-h|<\varepsilon/2$ whose critical locus 
$\Sigma\subset\C^n$ is disjoint from $L$. A generic choice of $h$ ensures 
that $\dim\Sigma\le q-1\le n-2$.
Given $\delta >0$, \cite[Corollary 4.12.2]{Forstneric2017} furnishes 
an injective holomorphic map $\phi:\C^n\to \C^n\setminus \Sigma$ 
such that $\sup_{z\in L} |\phi(z)-z|<\delta$. 
This relies on the theory of holomorphic 
automorphisms of complex Euclidean spaces; see 
\cite{AndersenLempert1992,ForstnericRosay1993} and 
the surveys \cite[Chap.\ 4]{Forstneric2017} and 
\cite{ForstnericKutzschebauch2022}. The entire map 
$F = h\circ \phi : \C^n \to \C^q$ is then a submersion.
If $\delta>0$ is small enough then $\sup_K |F-h| < \varepsilon/2$, 
and hence $\sup_K |F-f|<\varepsilon$.

In the equidimensional case $n=q$, the critical locus of a 
polynomial map $h:\C^n\to\C^n$ is an algebraic hypersurface
or the whole space, so the
codimension hypothesis in \cite[Corollary~4.12.2]{Forstneric2017}
no longer holds. Indeed, the complement of the critical locus 
of a nondegenerate polynomial map need
not contain the image of any nondegenerate entire map $\C^n\to\C^n$:
for $h(z)=(z_1^3/3-z_1,z_2,\ldots,z_n)$, the first component of any
entire map avoiding the critical locus omits $\pm1$ and hence is
constant by Picard's theorem.

We instead glue immersions by changing their source coordinates.
In equal dimensions, an immersion is a local biholomorphism.
Thus, if two immersions $f$ and $g$ are sufficiently close on a
fixed complex neighbourhood of the overlap, the holomorphic inverse
function theorem with parameters gives a map $\gamma$ close to the
identity such that $g=f\circ\gamma$. On a smaller neighbourhood of
the overlap, $\gamma$ is a biholomorphism onto its image. Under the
hypotheses of the compositional splitting theorem
\cite[Theorem~4.1]{Forstneric2003},
\cite[Theorem~9.7.1]{Forstneric2017}, there are biholomorphic
changes of coordinates $\alpha$ and $\beta$, close to the identity
on neighbourhoods of the two compact pieces, such that
$\gamma\circ\beta=\alpha$ where the two neighbourhoods meet.
Consequently, $f\circ\alpha=g\circ\beta$ there, and these two
compositions glue to a holomorphic immersion on a neighbourhood
of the union. The main task is therefore to construct an immersion
on the new piece that approximates the given immersion arbitrarily
closely on a fixed neighbourhood of the overlap.

For approximation on polydiscs, we adapt the construction 
introduced by OpenAI \cite{OpenAI2026} and developed by 
An, Du, Guo, Wang, 
and Xie~\cite{ADGWX2026} in their proof that a local approximation 
property, LAP, of a complex manifold $Y$ implies the convex 
approximation property (CAP), which amounts to approximation 
of holomorphic maps to $Y$ on compact convex sets $K\subset\C^n$
in affine spaces by entire maps $\C^n\to Y$. 
This property was introduced in \cite{Forstneric2006} and was shown 
to characterize Oka manifolds. The construction in \cite{ADGWX2026} uses
a H\'enon-type polynomial automorphism to place the relevant part
of the source in a thin neighbourhood of a complex curve, drawing
on the use of thin neighbourhoods in the approximation and gluing
of maps to Oka-$1$ manifolds by Alarc{\'o}n and Forstneri{\v c}
\cite[Theorem~1.1]{AlarconForstneric2025}.

In our setting, the data along the curve consists of a framed holomorphic
immersion. We approximate these data on an annulus by data defined 
on $\C^*$ and extend them to a
holomorphic immersion on $\C^*\times\C^{n-1}$. On a thin annular
product, the discrepancy between this model and the given map is
absorbed by a small change of source coordinates. By the
Anders\'en--Lempert method
\cite{AndersenLempert1992,ForstnericRosay1993} and the density
property of $\C^*\times\C^{n-1}$ \cite{Varolin2001}, this change
of coordinates can be approximated by automorphisms of
$\C^*\times\C^{n-1}$. Precomposing the model with these
automorphisms gives arbitrarily close approximation on the
annular product. 
Splitting and gluing on finitely many such annular products 
then extend the immersion by approximation to a neighbourhood of a
larger polydisc. Iterating along an exhaustion by polydiscs gives
an entire immersion approximating the original one.

To pass from polydiscs to general compact convex sets, we enlarge
the domain across real faces, that is, compact convex subsets of
real affine hyperplanes. The complex tangent space of such a
hyperplane has dimension $n-1$. An adaptation of Kolari\v{c}'s
method~\cite{Kolaric2011} gives an approximation whose differential
has rank $n-1$ in these complex tangential directions. A periodic
correction in the remaining real tangential direction makes the
leading transverse coefficient nowhere zero. At sufficiently high
frequency, the lower-order terms do not destroy full rank, while
the normalization of the correction keeps the $C^1$ error small
on the face. Approximation on product domains then gives an
entire immersion $G$ that is $C^1$-close to the given immersion
$f$ on the face.

This $C^1$ approximation on the face does not by itself give
arbitrarily close approximation on a fixed complex neighbourhood.
To obtain it, we fix $G$ and the source transition $\gamma$
satisfying $G=f\circ\gamma$. Polynomial convexity of the face
images along the transition isotopy allows us to apply
\cite[Theorem~2.1]{ForstnericRosay1993}: there are automorphisms
$\Psi_\nu$ of $\C^n$ converging to $\gamma^{-1}$ locally uniformly
on a fixed complex neighbourhood of the deformed face. Hence the
entire immersions $G\circ\Psi_\nu$ converge there to
$G\circ\gamma^{-1}=f$. We choose the overlap around the deformed
face before choosing the approximant used for splitting and
gluing.

Starting with a compact convex polytope containing the given
compact convex set, we remove its halfspace constraints one at
a time inside an enclosing polydisc. After finitely many such
extensions, the immersion is defined on a neighbourhood of the
polydisc, where the polydisc approximation theorem applies.
This proves Theorem~\ref{thm:cap}. As noted above, it implies
Theorem~\ref{thm:main}, and hence Theorem~\ref{thm:main0}, by
\cite[Theorem~9.13.4]{Forstneric2017}.

\smallskip
\noindent\textbf{Outline of the paper.}
In Section~\ref{sec:dirrected} we prove a convex approximation
theorem for holomorphic selfmaps of $\C^n$ that immerse a family 
of parallel complex hyperplanes; see Theorem \ref{thm:dir-approximation}. 
We also show that a framed holomorphic immersion $X\to\C^n$ from an 
open Riemann surface extends to a holomorphic immersion 
$X\times\C^{n-1}\to\C^n$; see Theorem \ref{th:norm-extension}.
Approximation of immersions on polydiscs and product domains 
is established in Section~\ref{sec:products}; see 
Theorem \ref{prod:polydisc-approx} and Corollary \ref{prod:product-approx}.
We then obtain \(C^1\) approximation of immersions 
on real faces in Section~\ref{sec:real-approximation} and inverse
approximation on a fixed complex neighbourhood in
Section~\ref{sec:inverse}. These results are combined with
compositional splitting in Section~\ref{sec:convex} to carry out the
halfspace extensions and prove Theorem \ref{thm:cap}.
Section~\ref{sec:applications} contains applications concerning surjective 
holomorphic immersions, closed holomorphic coframes with prescribed 
integral cohomology classes, and holomorphic symplectic and contact forms.

%
%
\section{Directed approximation and normal extensions}
\label{sec:dirrected}

This section provides two main tools for the proof of Theorem~\ref{thm:cap}.
In Subsection~\ref{ss:directed}, we consider holomorphic maps from open 
subsets of $\C^n$ into $\C^n$ that restrict to immersions on 
a family of parallel complex hyperplanes. For maps
of this class, we prove an approximation theorem on compact 
convex sets; see Theorem \ref{thm:dir-approximation}. 
This result is used in Section~\ref{sec:real-approximation} for
\(C^1\) approximation of immersions on real faces. In 
Subsection~\ref{sec:normal} we show that a holomorphic immersion 
$X\to\C^n$ of an open Riemann surface, equipped with a complementary 
frame, extends to a holomorphic immersion 
\(X\times\C^{n-1}\to\C^n\); see Theorem \ref{th:norm-extension}. 
These extensions, applied with $X=\C^*$, provide the annular models 
used in Section~\ref{sec:products}.

%
%
\subsection{Directed approximation on convex sets}
\label{ss:directed}

For $n\ge2$, we first seek maps that restrict to immersions on
the parallel hyperplanes $\{z_1=c\}$ in $\C^n$. The tangent
directions to these hyperplanes form the trivial subbundle
\begin{equation}\label{eq:E}
 	E=\operatorname{span}(\partial_{z_2},\ldots,\partial_{z_n})
       \subset T\C^n
\end{equation}
of corank $1$ in the holomorphic tangent bundle $T\C^n$.
The differential of a holomorphic function $u$ on an open subset of $\C^n$
along the hyperplanes $\{z_1=c\}$ is
\[
 	\dd_Eu=\dd u|_E.
\]
Let $\boldsymbol{\omega}=(\omega_1,\ldots,\omega_n)$ 
be an $n$-tuple of holomorphic sections of the dual bundle $E^*$. 
We may view $\boldsymbol{\omega}$ as a vector bundle morphism 
over $\C^n$:
\begin{equation}\label{eq:morphism}
	\boldsymbol{\omega}: E\longrightarrow T\C^n=\C^n\times \C^n,
	\quad 
	\boldsymbol{\omega}_x(v)
 	=\bigl(\omega_{1,x}(v),\ldots,\omega_{n,x}(v)\bigr)
	 \ \ (x\in\C^n,\ v\in E_x).
\end{equation}
In the standard frame $\partial_{z_2},\ldots,\partial_{z_n}$
of $E$, $\boldsymbol{\omega}$ is represented by 
the $n\times (n-1)$ matrix $[\boldsymbol{\omega}]$ whose $j$th row is
$\bigl(\omega_j(\partial_{z_2}),\ldots,\omega_j(\partial_{z_n})\bigr)$.
In the sequel, we shall often call $\omega_j$ the $j$th row of 
$\boldsymbol{\omega}$. The tuple $\boldsymbol{\omega}$ is 
said to be \emph{generating} if its 
components span $E_x^*$ at every $x$. 
Equivalently, the morphism \eqref{eq:morphism} is injective.
For an entire map $u=(u_1,\ldots, u_n):\C^n\to\C^n$, the tuple 
\[
	\dd_Eu=(\dd_E u_1,\ldots,\dd_E u_n) 
\]
is generating precisely when $u$ immerses each hyperplane $\{z_1=c\}$. 
The component $\omega_j$ is \emph{exact} if $\omega_j=\dd_E u_j$
for an entire function $u_j\in\OO(\C^n)$. In the standard frame,
$\dd_Eu_j$ has entries $(\partial_{z_2}u_j,\ldots,\partial_{z_n}u_j)$. If all components are exact then 
$\boldsymbol{\omega}=\dd_Eu$ for $u=(u_1,\ldots, u_n)$.

Given an exact generating tuple $\dd_E u$ on a neighbourhood
of a compact convex set $K\subset \C^n$, the Oka principle
furnishes a global generating tuple $\boldsymbol{\omega}$ 
approximating $\dd_E u$ on $K$. 
We adapt Kolari\v{c}'s row replacement
method~\cite[proof of Theorem~1.1]{Kolaric2011} to make its components
(that is, rows of the matrix $[\boldsymbol{\omega}]$) exact. 

Fix a global generating tuple 
$\boldsymbol{\omega}=(\omega_1,\ldots,\omega_n)$. 
For each $i=1,\ldots,n$, set 
\begin{equation}\label{eq:Fi}
 	F_i=\det(\omega_j)_{j\ne i},\quad \Sigma_i=\{F_i=0\},
	\quad U_i=\{F_i\ne0\}=\C^n\setminus \Sigma_i.
\end{equation}
More precisely, $F_i$ is the determinant of the square matrix $B_i$ 
obtained by deleting row $i$ from the matrix $[\boldsymbol{\omega}]$
and keeping the remaining rows in their original order. 

Fix the index $k\in\{1,\ldots,n\}$ of the row $\omega_k$ to be replaced.
On $U_k=\C^n\setminus \Sigma_k$, the remaining rows form a basis of 
$E_x^*$ at every point $x$. At $x\in\Sigma_k$, they have rank $n-2$, 
since adjoining $\omega_{k,x}$ yields rank $n-1$. Their common kernel
$\bigcap_{j\ne k}\ker\omega_{j,x}\subset E_x$ is therefore a complex line.
A replacement of $\omega_{k}$ preserves rank at the point $x$ precisely 
when its restriction to this line is nonzero.

The open sets $U_i=\{F_i\ne0\}$, $i\ne k$, cover $\Sigma_k$. 
On $U_i$, the basis $(\omega_j)_{j\ne i}$ determines the holomorphic
section $V_i$ of $E|_{U_i}$ (a holomorphic vector field tangent to $E$) given by
\begin{equation}\label{eq:normalized-field}
 	\omega_k(V_i)=1,\qquad \omega_j(V_i)=0\quad(j\ne i,k).
\end{equation}
To compute $F_k$, expand the remaining row $\omega_i$ in the basis
$(\omega_j)_{j\ne i}$ on $U_i$: 
\[
 	\omega_i=c_k\omega_k+\sum_{j\ne i,k}c_j\omega_j.
\]
Evaluating at $V_i$ gives $\omega_i(V_i)=c_k$, since
$\omega_k(V_i)=1$ and the other basis rows vanish on $V_i$.
After this expansion is substituted for $\omega_i$ in $F_k$, every term
with $j\ne i,k$ repeats a row of the determinant and hence vanishes.
In the remaining term $c_k\omega_k$, moving the row $\omega_k$
to its position in the matrix for $F_i$ takes $|k-i|-1$ adjacent
row swaps. Hence
\begin{equation}\label{dir:local-ideal}
 	F_k=(-1)^{|k-i|-1}F_i\,\omega_i(V_i) \quad\text{on }U_i.
\end{equation}
Let $e_j$ denote the $j$th standard basis vector of $\C^n$, written as 
a column. By \eqref{eq:normalized-field} and \eqref{dir:local-ideal}, 
\[
 	\boldsymbol{\omega}(V_i)-e_k=\omega_i(V_i)e_i
 	=F_k\,\frac{(-1)^{|k-i|-1}}{F_i}\,e_i
 	\quad\text{on }U_i.
\]
Since $F_i$ is nowhere zero on $U_i$, the preceding identity gives
\begin{equation}\label{dir:scheme-normalization}
 	\boldsymbol{\omega}(V_i)\equiv e_k\pmod{F_k}
	 \quad\text{on }U_i.
\end{equation}
On $U_i\cap U_j$, subtracting the two congruences shows that every entry of
$\boldsymbol{\omega}(V_i-V_j)$ is divisible by $F_k$. 
Deleting the $i$th entry gives $B_i(V_i-V_j)$ for the matrix $B_i$ above.
Multiplying by $B_i^{-1}$ shows that $V_i-V_j$ is the product of
$F_k$ and a holomorphic section of $E|_{U_i\cap U_j}$.

We use Kolari\v{c}'s derivative ideal
argument~\cite[proof of Lemma~4.2]{Kolaric2011} for the principal
ideal $(F)$, where $F$ is a holomorphic function on a domain in $\C^n$. 
Suppose that two holomorphic vector fields $V,W$ differ by a multiple of $F$. 
Starting with $(F)$ and adjoining at each step the $V$-derivatives of all
functions in the current ideal produces $(F,VF,\ldots,V^\ell F)$ after
$\ell$ steps by the product rule. Since $Wg-Vg\in(F)$ for every
holomorphic function $g$, replacing $V$ by $W$ yields the same ideal at 
each step. Hence
\begin{equation}\label{dir:field-invariance}
	 (F,WF,\ldots,W^\ell F)=(F,VF,\ldots,V^\ell F)
 	\quad\text{for every integer }\ell\ge0.
\end{equation}
Write $Z_k(\boldsymbol{\omega})$ for the common zero set of
$F_k,V_iF_k,\ldots,V_i^nF_k$ on $U_i$. 
Apply \eqref{dir:field-invariance} with $F=F_k$, $V=V_i$, and $W=V_j$ 
to see that the conditions agree on overlaps $U_i\cap U_j$. Thus,
$Z_k(\boldsymbol{\omega})$ is a well-defined closed complex subvariety
of $\C^n$ satisfying 
\begin{equation}\label{dir:contact-locus}
 	Z_k(\boldsymbol{\omega})\subset\Sigma_k,\quad  
	Z_k(\boldsymbol{\omega})\cap U_i
	=\{F_k=V_iF_k=\cdots=V_i^nF_k=0\}\cap U_i\quad(i\neq k).
\end{equation}
For $x\in U_i$, the condition $x\in Z_k(\boldsymbol{\omega})$ depends only 
on the $n$-jets of the sections $\omega_j$ at $x$; indeed, the minor $F_k$
is polynomial in the row entries, and the coefficients of $V_i$ are entries of
$B_i^{-1}$. To remove this locus we use the jet transversality argument in 
\cite[proof of Theorem~8.8.5]{Forstneric2017}. For an entire scalar- or 
vector-valued map $f$ on $\C^n$, let $Q$ range over polynomial maps 
of degree at most $n+1$ with the same target. The jet evaluation map
\begin{equation}\label{dir:jet-evaluation}
 	(x,Q)\longmapsto j_x^{n+1}(f+Q)
\end{equation}
is a submersion because Taylor polynomials prescribe arbitrary
jets in each fibre. If a submanifold in an open jet chart has
complex codimension greater than $n$, its preimage under this evaluation map has dimension smaller than that of the parameter space of $Q$. By Sard's theorem, its projection to that space has measure
zero. Thus there exist polynomials $Q$ with arbitrarily small coefficients for which
the jet map $x\mapsto j_x^{n+1}(f+Q)$ avoids finitely many such submanifolds simultaneously.

\begin{lemma}\label{dir:finite-sweep}
Let $\boldsymbol{\omega}=(\omega_1,\ldots,\omega_n)$ 
be a generating tuple as above, and fix $k\in\{1,\ldots,n\}$.
For every compact set $K\subset\C^n$ and integer $m\ge0$,
there exist entire functions $u_i$, $i\ne k$, such that the tuple
$\widetilde{\boldsymbol{\omega}}=(\widetilde\omega_1,\ldots,\widetilde\omega_n)$ 
given by
\[
 	\widetilde{\omega}_k=\omega_k,\qquad
 	\widetilde{\omega}_i=\omega_i+\dd_Eu_i\quad(i\ne k)
\]
is generating and satisfies
\begin{equation}\label{eq:Zkempty}
	 Z_k(\widetilde{\boldsymbol{\omega}})=\varnothing.
\end{equation}
The functions $u_i$ can be chosen to have arbitrarily small $C^{m+1}(K)$ norm.
If $\omega_i=\dd_Ep_i$ for an entire function $p_i$ and an index $i\ne k$, then
\[
	 \widetilde{\omega}_i=\dd_E(p_i+u_i).
\]
\end{lemma}

\begin{proof}
Fix an index $i\ne k$ such that the open set $U_i=\{F_i\ne0\}$ 
in \eqref{eq:Fi} is nonempty. Adapting Kolari\v{c}'s jet perturbation argument
\cite[proofs of Lemmas~4.3--4.4]{Kolaric2011}, change only
row $i$ by taking
\begin{equation}\label{dir:spare-change}
 	\omega_i'=\omega_i+\dd_Eu,\qquad u=F_i^{n+2}v,
\end{equation}
where $v$ is a polynomial to be chosen. Both the function $F_i$ in \eqref{eq:Fi} and the vector field $V_i$ in
\eqref{eq:normalized-field} depend only on the rows of index $j\ne i$,
so they are not affected by this change.
On $U_i$, the unchanged rows indexed by $j\ne i$ still form a
basis. On $\Sigma_i=\C^n\setminus U_i$, $F_i^{n+2}$ vanishes to order 
at least $n+2$, so the $n$-jet of $\dd_Eu$ vanishes there. Thus the tuple
is still generating, and the subvariety $Z_k$ is unchanged outside $U_i$.

Write $\boldsymbol{\omega}'$ for the perturbed tuple and $F_k'$ for the
minor obtained by deleting row $k$ from $[\boldsymbol{\omega}']$. Applying \eqref{dir:local-ideal} to
this tuple, with the same $F_i$ and $V_i$, gives
\[
 	F_k'=(-1)^{|k-i|-1}F_i\,g,\qquad
 	g=\omega_i'(V_i)=\omega_i(V_i)+V_i u .
\]
The multiplier $(-1)^{|k-i|-1}F_i$ has a holomorphic reciprocal
on $U_i=\{F_i\ne0\}$, so $(F_k')=(g)$ on $U_i$. Iterating the
derivative-ideal construction along the same field $V_i$ through
order $n$ therefore gives the same ideal from either generator.
For the changed tuple, $Z_k\cap U_i$ is the common zero set of
the functions 
\begin{equation}\label{dir:spare-contact}
 	g,\ V_i g,\ \ldots,\ V_i^n g.
\end{equation}
One has 
\[
	V_i^{r-1}g=V_i^{r-1}(\omega_i(V_i))+V_i^r u \quad (1\le r\le n+1). 
\]
At \(x\in U_i\), take linear coordinates
\(w\) with \(V_i(x)=\partial_{w_1}\). Then \(V_i^r u(x)\) is
\(\partial_{w_1}^r u(x)\) plus terms of lower order in \(u\),
arising when derivatives fall on the coefficients of \(V_i\).
Thus the vanishing of \eqref{dir:spare-contact} imposes \(n+1\) equations triangular in \(\partial_{w_1}u(x),\ldots,\partial_{w_1}^{n+1}u(x)\), with
diagonal entries \(1\). Their common zero set in the jet chart
is a smooth submanifold of complex codimension \(n+1\).

Since $F_i^{n+2}$ is nowhere zero on $U_i$, multiplication by $F_i^{n+2}$
induces a fibrewise linear automorphism of jets over $U_i$.
The jet transversality argument via \eqref{dir:jet-evaluation} therefore yields a 
polynomial $v$ with arbitrarily small coefficients for which the quantities in
\eqref{dir:spare-contact} never vanish simultaneously on $U_i$.
Small coefficients also make $u$ arbitrarily small in $C^{m+1}(K)$.
For the resulting tuple $\boldsymbol{\omega}'$, we obtain
\begin{equation}\label{dir:contact-intersection}
 	Z_k(\boldsymbol{\omega}')=Z_k(\boldsymbol{\omega})\setminus U_i.
\end{equation}
Repeat this perturbation once for each $i\ne k$, forming $U_i$ from
the current tuple and taking $u_i=0$ if $U_i$ is empty.
By \eqref{dir:contact-intersection}, any point 
$x\in Z_k(\widetilde{\boldsymbol{\omega}})$
belongs to the initial set $Z_k(\boldsymbol{\omega})$ and lies outside the
open set $U_i$ formed at step $i$ for every $i\ne k$.
The values of the rows at $x$ therefore never change. Since the initial
sets $U_i$ ($i\ne k$) cover $\Sigma_k$, some initial minor $F_i(x)$ is
nonzero; it remains nonzero at step $i$, contradicting the fact that
$x$ lies outside $U_i$ at that step.
This establishes \eqref{eq:Zkempty}. The other properties
of the functions $u_i$ are evident from the construction.
\end{proof}

\begin{lemma}\label{dir:replacement}
If $\boldsymbol{\omega}$ is generating and $Z_k(\boldsymbol{\omega})=\varnothing$, then for every
entire function $p$ there is an entire function $H$ for which replacing
row $k$ by $\dd_E(p+H)$ leaves the tuple generating.
\end{lemma}

\begin{proof}
Off $\Sigma_k$, the remaining rows of $\boldsymbol{\omega}$ 
with indices $\ne k$ span $E^*$. On $\Sigma_k\cap U_i$, the remaining 
rows have common kernel spanned by the vector field $V_i$, so it 
suffices to find an entire function $H$ satisfying 
\begin{equation}\label{eq:pplusH}
	\dd_E(p+H)(V_i)=1\quad \text{on}\ \ \Sigma_k\cap U_i.
\end{equation}

The generating condition on $\boldsymbol{\omega}$ makes the fibre map 
$\boldsymbol{\omega}_x:E_x\to\C^n$ injective at every $x$. 
Holomorphic splitting of the bundle inclusion 
$\boldsymbol{\omega}:E\hookrightarrow T\C^n$ 
(see \cite[Corollary~2.6.5]{Forstneric2017}) gives a
holomorphic family of left inverses
\begin{equation}\label{eq:leftinverse}
 	R_x:\C^n\longrightarrow E_x,\qquad
 	R_x\boldsymbol{\omega}_x=\Id_{E_x}\qquad(x\in\C^n).
\end{equation}
In the standard frames of $E$ and $\C^n$, $\boldsymbol{\omega}_x$ 
and $R_x$ have matrices of sizes $n\times(n-1)$ and $(n-1)\times n$, 
respectively. Write $R$ for the bundle map with fibre maps $R_x$ and set
$V(x)=R_xe_k$. For $x\in U_i$,
\[
 	V(x)-V_i(x)=R_x\bigl(e_k-\boldsymbol{\omega}_x(V_i(x))\bigr).
\]
Since $\boldsymbol{\omega}(V_i)\equiv e_k\pmod{F_k}$ on $U_i$ 
by \eqref{dir:scheme-normalization}, we obtain 
\begin{equation}\label{dir:left-inverse-field}
 	V\equiv V_i\pmod{F_k E}\quad\text{on }U_i .
\end{equation}
On each $U_i$, \eqref{dir:field-invariance} identifies the
derivative ideals of $F_k$ along $V$ and $V_i$. The open sets $U_i$ cover
$\{F_k=0\}$, so $Z_k(\boldsymbol{\omega})=\varnothing$ implies
that $F_k,VF_k,\ldots,V^nF_k$ have no common zero.
The tuple $(F_k,VF_k,\ldots,V^nF_k)$ determines a surjective 
holomorphic bundle morphism from
the trivial rank-\((n+1)\) bundle to the trivial line bundle.
Surjectivity on global sections~\cite[Corollary~2.6.2]{Forstneric2017}
lifts the constant section $1$ to entire coefficients $b_\ell$ satisfying
\begin{equation}\label{dir:bezout}
 	\sum_{\ell=0}^n b_\ell V^\ell F_k=1.
\end{equation}

We seek an entire function $H$ satisfying 
\begin{equation}\label{eq:VH}
	VH=(\omega_k-\dd_Ep)(V)\quad \text{on $\Sigma_k$}.
\end{equation}
To construct $H$, we use Kolari\v{c}'s integration by parts
method~\cite[proof of Theorem~3.3]{Kolaric2011}:
\begin{equation}\label{dir:correction}
 	\chi=(\omega_k-\dd_Ep)(V),\qquad 
 	H=\sum_{\ell=1}^n\sum_{j=0}^{\ell-1}
  	    (-1)^jV^j(b_\ell\chi)\,V^{\ell-1-j}F_k.
\end{equation}
For each $\ell$, applying $V$ to the inner sum produces a telescoping sum whose only remaining terms are $b_\ell\chi V^\ell F_k$ and
$(-1)^{\ell-1}F_k V^\ell(b_\ell\chi)$. Summing in $\ell$ and
using \eqref{dir:bezout} gives
\[
	 VH-\chi=F_k\left(\,
 	\sum_{\ell=1}^n(-1)^{\ell-1}V^\ell(b_\ell\chi)-b_0\chi \right),
\]
so $VH=\chi$ on $\Sigma_k$. On $\Sigma_k\cap U_i$,
\eqref{dir:left-inverse-field} gives $V=V_i$, so the last display and
\eqref{dir:correction} imply
\[
	\dd_E(p+H)(V_i)=\dd_E(p)(V_i) + V_i(H) 
	= \dd_E(p)(V_i) + (\omega_k-\dd_Ep)(V_i)
	= \omega_k(V_i)=1.
\]
The last equation holds by \eqref{eq:normalized-field}. This establishes \eqref{eq:pplusH}.
\end{proof}

The next theorem extends injectivity of the differential along $E$
from a neighbourhood of a convex compact set to all of $\C^n$.

\begin{theorem}\label{thm:dir-approximation}
Let $g:U\to\C^n$ be a holomorphic map on an open set $U\subset\C^n$
with $\dd_Eg$ injective. Given a nonempty compact convex set 
$K\subset U$, an integer $m\ge0$ and a number $\varepsilon>0$,
there is an entire map $G:\C^n\to\C^n$ with
$\dd_EG$ injective everywhere and
\[
 	\|G-g\|_{C^m(K)}<\varepsilon .
\]
\end{theorem}

\begin{proof}
To prove the theorem, we replace the rows of a generating tuple one 
by one by exact rows while preserving full rank and controlling the 
error in their primitives. The proof proceeds in three steps.

\emph{Step 1: Choosing the reference map and solving the reference equations.}
Choose compact convex neighbourhoods of $K$ satisfying 
\begin{equation}\label{dir:compact-chain}
 	K\Subset K_n\Subset\cdots\Subset K_0\Subset K^+\Subset U .
\end{equation}
The strict inclusions $K_k\Subset K_{k-1}$ mean that $K_k$ is contained
in the interior of $K_{k-1}$, thus providing room for the Cauchy
estimates used when replacing row $k$. Fix also a convex open set $U_0$
with $K_0\subset U_0\Subset\Int K^+$.

By Oka--Weil approximation~\cite[Corollary~5.2.9]{Hormander1990}
on $K^+$ and Cauchy estimates, there is an entire map
$P=(P_1,\ldots,P_n)$ such that $\|P-g\|_{C^m(K)}<\varepsilon/2$
and $\boldsymbol{\omega}^0=\dd_EP$ is generating on a neighbourhood
of $\overline U_0$. A sufficiently small polynomial perturbation
preserves these conditions. Write $F_j^0$ for the minor obtained
by deleting row $j$ of $[\boldsymbol{\omega}^0]$.
Let $V_i$ be the vector field \eqref{eq:normalized-field}.
On the open set $U_i=\{F_i^0\ne0\}$ with $i\ne k$, \eqref{dir:local-ideal} 
reads $F_k^0=(-1)^{|k-i|-1}F_i^0 V_iP_i$, where $F_i^0\ne0$. Thus the 
equations in \eqref{dir:contact-locus} have no solution on $U_i$ if
\begin{equation}\label{dir:actual-bad-jets}
 	\bigl(V_iP_i,V_i^2P_i,\ldots,V_i^{n+1}P_i\bigr)%
 	\ne0 \quad\text{on }U_i.
\end{equation}
The rows of $[\boldsymbol{\omega}^0]$ 
indexed by $j\ne i$ determine $V_i$. Once the jets
of the corresponding $P_j$ are fixed, the displayed components
depend on the $(n+1)$-jet of $P_i$ as in \eqref{dir:spare-contact}.
The excluded common-zero set has codimension $n+1$, so
\eqref{dir:jet-evaluation} gives a small polynomial
perturbation satisfying \eqref{dir:actual-bad-jets} for all $k,i$.
We fix such a map $P$.

Consider $\boldsymbol{\omega}^0$ as a morphism 
$E\to T\C^n$ as in \eqref{eq:morphism}. Since $\boldsymbol{\omega}^0$
is generating on the convex set $U_0$, this morphism is injective
there. Holomorphic splitting of this inclusion 
(see \cite[Corollary~2.6.5]{Forstneric2017}) gives a left inverse $R^0$ of 
$\boldsymbol{\omega}^0$ on $U_0$; see \eqref{eq:leftinverse}. Set 
\[
	\beta^0_{\ell,k}=(R^0e_k)^\ell F_k^0 \quad (0\le\ell\le n).
\]
At a zero of $F_k^0$ in $U_0$, choose an open set $U_i$ containing that 
zero and apply $R^0$ to \eqref{dir:scheme-normalization} to get
$R^0e_k\equiv V_i\pmod{F_k^0E}$. By \eqref{dir:field-invariance},
the functions $\beta^0_{\ell,k}$ have no common zero there because
\eqref{dir:actual-bad-jets} 
excludes the common zeros in \eqref{dir:contact-locus} on $U_0$.
Elsewhere $\beta^0_{0,k}=F_k^0\ne0$. Lifting the section $1$
on $U_0$ by the same surjectivity
argument~\cite[Corollary~2.6.2]{Forstneric2017} gives
holomorphic coefficients $b^0_{\ell,k}$ satisfying
\begin{equation}\label{dir:reference-bezout}
 	\sum_{\ell=0}^n b^0_{\ell,k}\beta^0_{\ell,k}=1 \quad(1\le k\le n).
\end{equation}

\emph{Step 2: Making one row exact with error control.} 
For each $k=1,\ldots,n$, fix compact convex neighbourhoods $L'_k$ and $L_k$ such that 
\[
	 K_k\subset\Int L'_k,\qquad L'_k\subset\Int L_k,
	 \qquad L_k\subset\Int K_{k-1}. 
\] 
These sets are chosen before the perturbations. We shall approximate the 
local left inverse on $L_k$ and the local B\'ezout solution on $L'_k$. 
The inclusions $K_k\subset \Int L'_k$ and $L'_k\subset\Int L_k$ allow us 
to apply Cauchy estimates on the smaller sets.
Suppose that $\boldsymbol\omega^{(k-1)}$ is a globally 
generating tuple whose first $k-1$ rows have entire primitives: 
\[ 
	\omega_i^{(k-1)}=\dd_Ep_i,\qquad i<k. 
\] 
Set 
\[ 
	\varepsilon_{k-1} = \sup_{x\in K_{k-1}} 
	\|[\boldsymbol\omega^{(k-1)}](x)-[\boldsymbol\omega^0](x)\|, 
\] 
where the matrix norm is the Euclidean operator norm. Given $a_k>0$, 
Lemma~\ref{dir:finite-sweep} supplies entire functions $u_i$, $i\ne k$, 
such that 
\[ 
	\sum_{i\ne k}\|u_i\|_{C^{2n+1}(L_k)}<a_k. 
\] 
After replacing row $i$ by 
\[ 
	\omega_i^{(k-1)}+\dd_Eu_i,\qquad i\ne k, 
\] 
denote the resulting tuple by $\boldsymbol\omega$. Then 
\[ 
	Z_k(\boldsymbol\omega)=\varnothing. 
\] 
For $i<k$, the new primitive is $p_i+u_i$. By choosing the $u_i$ sufficiently 
small, we also have 
\[ 
	\|\boldsymbol\omega-\boldsymbol\omega^{(k-1)} \|_{C^{2n}(L_k)} <a_k. 
\] 
In particular, since $L_k\subset K_{k-1}$, 
\[ 
	\|\boldsymbol\omega-\boldsymbol\omega^0\|_{C^0(L_k)} 
	\le \varepsilon_{k-1}+a_k=:\sigma. 
\] 

We will now construct an entire function $H$ of the form
\eqref{dir:correction} satisfying $\|H\|_{C^1(K_k)}\le C_k\sigma$.
Since $R^0\boldsymbol\omega^0=\Id_E$, we have
\[
   \|R^0\boldsymbol\omega-\Id_E\|_{C^0(L_k)}
   \le \|R^0\|_{C^0(L_k)}\,\sigma .
\]
For $\sigma$ sufficiently small, $R^0\boldsymbol\omega$ is invertible
on $L_k$, and hence on a neighbourhood of $L_k$ in $U_0$. On that
neighbourhood,
\begin{equation}\label{dir:controlled-left-inverse}
   R_{\mathrm{loc}}=(R^0\boldsymbol\omega)^{-1}R^0
\end{equation}
is a holomorphic left inverse of $\boldsymbol\omega$, and
\[
   \|R_{\mathrm{loc}}-R^0\|_{C^0(L_k)}\le C_k\sigma .
\]
Let $R_*$ be a global holomorphic left inverse of
$\boldsymbol\omega$, which exists by holomorphic splitting on
$\C^n$. The difference $R_{\mathrm{loc}}-R_*$ is a section of
the kernel sheaf of the morphism $S\mapsto S\boldsymbol\omega$
on a neighbourhood of $L_k$. By Oka--Weil approximation for
coherent sheaves, it can be approximated uniformly on $L_k$,
with error at most $\sigma$, by a global section of that kernel.
Adding this section to $R_*$ gives a global left inverse $R$ with
\[
   \|R-R^0\|_{C^0(L_k)}\le C_k\sigma .
\]
Multilinearity of the determinant likewise gives
\[
   \|F_k-F_k^0\|_{C^0(L_k)}\le C_k\sigma .
\]
Cauchy estimates applied to the pair $L'_k\Subset L_k$ now give
\begin{equation}\label{dir:R-high-order}
   \|R-R^0\|_{C^{2n}(L'_k)}
   +\|F_k-F_k^0\|_{C^{2n}(L'_k)}
   \le C_k\sigma .
\end{equation}
Here and below $C_k$ may increase from line to line, but depends
only on the fixed reference data and compact sets.

Set $V=Re_k$ and $\beta_\ell=V^\ell F_k$ for $0\le\ell\le n$.
By the product rule and \eqref{dir:R-high-order},
\begin{equation}\label{dir:beta-control}
   \|\beta_\ell-\beta^0_{\ell,k}\|_{C^n(L'_k)}
   \le C_k\sigma,\qquad 0\le\ell\le n .
\end{equation}
Indeed, taking up to $n$ further derivatives of $V^\ell F_k$
uses derivatives of the coefficients of $V$ and of $F_k$ of
order at most $n+\ell\le2n$.

Since $Z_k(\boldsymbol\omega)=\varnothing$,
\eqref{dir:left-inverse-field} and \eqref{dir:field-invariance}
show that $\beta_0,\ldots,\beta_n$ have no common zero on $\C^n$.
By \eqref{dir:reference-bezout} and \eqref{dir:beta-control},
\[
   \left\|\sum_{\mu=0}^n b^0_{\mu,k}\beta_\mu-1
   \right\|_{C^0(L'_k)}\le C_k\sigma .
\]
For sufficiently small $\sigma$, the denominator in
\begin{equation}\label{dir:controlled-bezout}
   b_\ell^{\mathrm{loc}}
   =\frac{b^0_{\ell,k}}
          {\sum_{\mu=0}^n b^0_{\mu,k}\beta_\mu},
   \qquad 0\le\ell\le n,
\end{equation}
is therefore nowhere zero on a neighbourhood of the fixed set
$L'_k$. The tuple $b^{\mathrm{loc}}$ solves \eqref{dir:bezout} there
and satisfies
\[
   \|b^{\mathrm{loc}}-b^0_{\cdot,k}\|_{C^0(L'_k)}
   \le C_k\sigma .
\]
By Cartan's Theorem~B, the surjective morphism
$b\mapsto\sum_{\ell=0}^n b_\ell\beta_\ell$ admits a global section
$b_*$ over $1$. As above, approximate $b^{\mathrm{loc}}-b_*$ on
$L'_k$, with error at most $\sigma$, by a global section of the
kernel sheaf of this morphism. Adding it to $b_*$ gives a global
solution $b$ of \eqref{dir:bezout}. Cauchy estimates from $L'_k$
to $K_k$ give
\begin{equation}\label{dir:bezout-high-order}
   \|b-b^0_{\cdot,k}\|_{C^n(K_k)}\le C_k\sigma .
\end{equation}
Take $p=P_k$ in \eqref{dir:correction}, so that
$\chi=(\omega_k-\dd_EP_k)(V)$. Cauchy estimates from $L_k$ to $K_k$
give
\[
   \|\omega_k-\dd_EP_k\|_{C^n(K_k)}\le C_k\sigma .
\]
The product rule, \eqref{dir:R-high-order}, and
\eqref{dir:bezout-high-order} therefore give
\[
	\|\chi\|_{C^n(K_k)}\le C_k\sigma,
\]
while $b,V,F_k$ are uniformly bounded in $C^n(K_k)$. 

For these choices, let the function $H$ be determined by \eqref{dir:correction}. 
Note that each term in the formula is linear in $\chi$ and its derivatives, 
and estimating one further derivative uses derivatives of order at most $n$.
Consequently,
\begin{equation}\label{dir:correction-bound}
   	\|H\|_{C^1(K_k)}\le C_k\sigma .
\end{equation}
The proof of Lemma~\ref{dir:replacement} applies to the 
above choices of $R$ and $b$. It gives $VH=\chi$ on $\Sigma_k$, 
so replacing row $k$ by $\dd_E(P_k+H)$ leaves the tuple globally generating.
The other rows still have error at most $\sigma$ on $K_k$.
Denote the tuple after this replacement by $\boldsymbol\omega^{(k)}$,
and set $\varepsilon_k=\|\boldsymbol\omega^{(k)}
-\boldsymbol\omega^0\|_{C^0(K_k)}$.
Its first $k$ rows have entire primitives. Since there are only $n$ steps,
there are constants $C_*\ge1$ and $\eta>0$ depending only on the fixed 
reference data such that whenever $\sigma<\eta$, the new error
$\varepsilon_k$ on $K_k$ and the correction $H_k$ satisfy
\[
	 \max\{\varepsilon_k,\|H_k\|_{C^0(K_k)}\}\le C_*\sigma .
\]

%
%
\emph{Step 3: Choosing the error bounds and completing the induction.}
Let $C_K$ be the Cauchy constant from the maximum of component
supremum norms on $K_n$ to the $C^m(K)$ norm. Choose $\delta>0$
so that 
\[
	(2C_*)^n\delta<\eta\ \ \ \text{and}\ \ \ 
	C_K((2C_*)^n+n)\delta<\varepsilon/2.
\]
Let $r:\C^n\to\overline U_0$ be the Euclidean nearest-point
retraction onto the closed convex set $\overline U_0$.
In the standard frame of $E$ in \eqref{eq:E}, define a continuous tuple
$\widetilde{\boldsymbol{\omega}}$ on $\C^n$ by
\[
  [\widetilde{\boldsymbol{\omega}}](x)
  =[\boldsymbol{\omega^0}](r(x)),\qquad x\in\C^n.
\]
This tuple is generating, and the two tuples agree on $U_0$.
The action of $\GL_n(\C)$ on full-rank $n\times(n-1)$ matrices is transitive
and gives a dominating spray. The Oka principle with approximation on
$K_0\subset U_0$~\cite[Theorem~5.4.4]{Forstneric2017} gives an entire
generating tuple $\boldsymbol\omega^{(0)}$ with 
\[ 
	\varepsilon_0 =
	\|\boldsymbol\omega^{(0)}-\boldsymbol\omega^0\|_{C^0(K_0)} <\delta. 
\]
Take $a_k<\delta$ at each step. Inductively,
\[
	\varepsilon_{k-1}+a_k<2(2C_*)^{k-1}\delta\le(2C_*)^n\delta<\eta,
\]
so $\varepsilon_k$ and $\|H_k\|_{C^0(K_k)}$ are less than
$(2C_*)^k\delta$. Row $k$ becomes $\dd_E (P_k+H_k)$.
At each later step $j>k$, Lemma~\ref{dir:finite-sweep}
adds to the primitive $P_k+H_k$ an entire function of norm at most $a_j$ on
$K_n\subset L_{j}$. Thus the final generating tuple is $\dd_EG$ for an
entire map $G$ with
\[
	 \max_{1\le k\le n}\|G_k-P_k\|_{C^0(K_n)}
 	\le ((2C_*)^n+n)\delta .
\]
Cauchy estimates yield $\|G-P\|_{C^m(K)}<\varepsilon/2$.
Since $\|P-g\|_{C^m(K)}<\varepsilon/2$, the triangle inequality implies
$\|G-g\|_{C^m(K)}<\varepsilon$.
\end{proof}

%
%
\subsection{Normal extensions of immersed curves}\label{sec:normal}

In this subsection, we prove the following extension theorem for 
holomorphic immersions from open Riemann surfaces.

\begin{theorem}\label{th:norm-extension}
Let $X$ be an open Riemann surface, and let $f:X\to\mathbb C^{d+1}$ be 
a holomorphic immersion, where $d\ge1$. Suppose that holomorphic maps 
$N_1,\ldots,N_d:X\to\mathbb C^{d+1}$ give a complementary frame along 
$f$; that is, 
\[ 
	df(T_xX)\oplus \operatorname{span}_{\mathbb C} 
	\{N_1(x),\ldots,N_d(x)\} =\mathbb C^{d+1} \qquad (x\in X). 
\] 
Then there exists a holomorphic immersion 
$F:X\times\mathbb C^d\longrightarrow\mathbb C^{d+1}$ such that 
\begin{equation}\label{norm:prescribed-jet} 	
	F(x,0)=f(x),\qquad \frac{\partial F}{\partial t_j}(x,0)=N_j(x) 
	\quad (j=1,\ldots,d). 
\end{equation} 
\end{theorem} 

Since every holomorphic vector bundle on an open Riemann surface
is holomorphically trivial by the Oka--Grauert principle 
(see \cite[Theorem 5.3.1]{Forstneric2017}), 
the holomorphic normal bundle of any immersion $f:X\to\C^n$
from an open Riemann surface is trivial. This gives the following
corollary to Theorem \ref{th:norm-extension}.

\begin{corollary}
Let $X$ be an open Riemann surface. Every holomorphic 
immersion $f:X\to\C^n$, $n>1$, extends to a holomorphic 
immersion $F:X\times\C^{n-1}\to\C^n$. 
\end{corollary}

%
%
\begin{proof}[Proof of Theorem \ref{th:norm-extension}]
Choose a nowhere vanishing holomorphic $1$-form 
$\theta$ on $X$ \cite{GunningNarasimhan1967}. Write 
\[ 
	df=f_\theta\,\theta,\qquad dN_j=N_{j,\theta}\,\theta. 
\] 
Set 
\begin{equation}\label{norm:coefficients} 	
	\Delta= \det(f_\theta,N_1,\ldots,N_d),\qquad 
	a_j = \frac{\det(N_{j,\theta},N_1,\ldots,N_d)}{\Delta}
	\quad (j=1,\ldots,d). 
\end{equation} 
The assumption implies that $\Delta$ is nowhere 
zero, so every $a_j$ is holomorphic on $X$. 
Let $v=(v_1,\ldots,v_d)\in\C^d$ and consider the  
extension $G:X\times \C^d\to\C^{d+1}$ given by 
\[ 
	G(x,v)=f(x)+\sum_{j=1}^d N_j(x)v_j. 
\] 
For the standard volume form 
$\Omega=dz_0\wedge\cdots\wedge dz_{d}$ on $\C^{d+1}$,
multilinearity gives 
\begin{equation}\label{eq:Gstar}
	G^*\Omega = \Delta(x) \bigg(1+\sum_{j=1}^d a_j(x)v_j\bigg) 
	\theta\wedge dv_1\wedge\cdots\wedge dv_d. 
\end{equation} 
We shall make a fibre-preserving holomorphic substitution that replaces
the factor $1+\sum_{j=1}^d a_j(x)v_j$ in \eqref{eq:Gstar} by a
nowhere-vanishing exponential while keeping the fibre Jacobian nowhere zero. 
For $t=(t_1,\ldots,t_d)\in\C^d$, set 
\[ 
	S_0=0,\qquad S_j(x,t)=\sum_{k=1}^j a_k(x)t_k 
	\quad (j=1,\ldots,d). 
\] 
We are looking for a holomorphic map 
$\varphi=(\varphi_1,\ldots,\varphi_d):X\times\C^d\to\C^d$ such that 
\[
 	1+\sum_{k=1}^ja_k(x) \varphi_k(x,t)
	= e^{S_j(x,t)} \qquad(0\le j\le d).
\]
For $j=0$ both sides are $1$. Subtracting consecutive identities gives
\[
 	a_j\varphi_j
	= e^{S_j}-e^{S_{j-1}}
  	= e^{S_{j-1}}\bigl(e^{a_j t_j}-1\bigr).
\]
Since $e^{a_j t_j}-1=a_j\int_0^{t_j}e^{a_j u}\,du$,
we take
\begin{equation}\label{norm:triangular-functions}
 	\varphi_j(x,t)= \varphi_j(x,t_1,\ldots,t_j)=
 	e^{S_{j-1}(x,t_1,\ldots,t_{j-1})}\int_0^{t_j} e^{a_j(x)u}\,du
 	\quad(1\le j\le d),
\end{equation}
where the integral is along the segment from $0$ to $t_j$. 
The resulting extension is
\begin{equation}\label{norm:extension-formula}
 	F(x,t)= G(x,\varphi(x,t)) = f(x)+\sum_{j=1}^d \varphi_j(x,t)N_j(x).
\end{equation}
Since $\varphi_j(x,t)=t_j+O(|t|^2)$ near $t=0$, $F$ satisfies
\eqref{norm:prescribed-jet}.
At $j=d$, the partial-sum identity gives the desired affine factor
$e^{S_d}$. Furthermore, in view of \eqref{norm:triangular-functions}
the matrix $\partial\varphi/\partial t$ is lower 
triangular, with diagonal entries 
$\frac{\partial\varphi_j}{\partial t_j}=e^{S_j}$. It follows that 
\[ 
	\det\frac{\partial\varphi}{\partial t} 
	= \exp\bigg(\sum_{j=1}^d S_j\bigg). 
\]
Finally, pulling back \eqref{eq:Gstar} under the map $(x,t)\mapsto(x,\varphi(x,t))$ gives 
\[ 
	F^*\Omega = \Delta(x) \exp\bigg(S_d+\sum_{j=1}^d S_j\bigg) 
	\theta\wedge dt_1\wedge\cdots\wedge dt_d. 
\] 
Terms involving base derivatives of $\varphi$ vanish after wedging with 
$\theta$. The displayed form is nowhere zero. Thus 
$F:X\times\C^d\to\C^{d+1}$ is a holomorphic immersion.
\end{proof}

The next proposition shows that we can approximate a framed immersion
on a Runge domain in an open Riemann surface by globally defined framed 
immersions. Fix a nowhere-vanishing holomorphic $1$-form $\theta$ on $X$. 
A prime denotes differentiation with respect to $\theta$; thus, for a 
holomorphic map $h:X\to\C^N$, we write $\dd h=h'\theta$ where
$h':X\to\C^N$.

\begin{proposition}\label{norm:annular-data}
Assume that $X$ is an open Riemann surface, $d\ge 1$ is an integer,
$K\subset X$ is a compact Runge set, $U\subset X$ is an open 
neighbourhood of $K$, $f_0:U\to\C^{1+d}$ is a holomorphic immersion, 
and $N_{1},\ldots,N_{d}:U\to \C^{d+1}$ are holomorphic maps 
such that the matrix $[f'_0(x)\;N_{1}(x)\;\cdots\;N_{d}(x)]$ is 
invertible for every $x\in U$. Given an integer $k\ge 0$ and 
$\varepsilon>0$, there are holomorphic maps 
$f,M_1,\ldots,M_d:X\to\C^{d+1}$ such that
\[
 \begin{gathered}
 	\bigl[f'(x)\;M_1(x)\;\cdots\;M_d(x)\bigr]\in\GL_{d+1}(\C)
 	\quad(x\in X),\\
 	\|f-f_0\|_{C^k(K)} +\sum_{j=1}^d\|M_j-N_{j}\|_{C^k(K)}<\varepsilon.
 \end{gathered}
\]
\end{proposition}

\begin{proof}
Choose smoothly bounded compact Runge sets 
$K_1\subset K_2\subset U$ with $K\subset\Int K_1$ and 
$K_1\subset \Int K_2$. By Runge's theorem on open Riemann surfaces, 
we can approximate $f_0$ uniformly on $K_2$ as closely as desired by a 
holomorphic map $f:X\to\C^{1+d}$.
Using also holomorphic jet transversality
\cite[Theorem~8.8.5 and Corollary~8.8.7]{Forstneric2017}, 
we can ensure that $f$ is an immersion.
If the approximation is close enough then the matrix
$[f'(x)\;N_{1}(x)\;\cdots\;N_{d}(x)]$ is invertible for every $x\in K_1$.

Consider the holomorphic fibre bundle $\mathcal F\to X$ of complementary frames:
\[
 	\mathcal F=\big\{(x,M)\in X\times\C^{(d+1)\times d}:
               \det[f'(x)\;M]\ne0\big\}.
\]
Let $L\subset X\times\C^{d+1}$ be the holomorphic line subbundle
spanned by $f'$. Since $X$ is Stein, the short exact sequence
\[
  0\longrightarrow L\longrightarrow X\times\C^{d+1}
    \longrightarrow (X\times\C^{d+1})/L\longrightarrow 0
\]
splits holomorphically by Cartan's Theorem~B. The quotient bundle
is holomorphically trivial by
\cite[Theorem~5.3.1(iii)]{Forstneric2017}. Lifting a holomorphic
frame of the quotient by the splitting gives holomorphic columns
$P_1,\ldots,P_d:X\to\C^{d+1}$ such that
\[
  A=[f'\;P_1\;\cdots\;P_d]:X\longrightarrow\GL_{d+1}(\C).
\]
Write $N=[N_1\;\cdots\;N_d]$ and decompose its coefficient matrix as
\[
  A^{-1}N=\begin{pmatrix} a\\ B\end{pmatrix},
  \qquad a\in\C^{1\times d},\quad B\in\C^{d\times d}.
\]
The identity
$
  A^{-1}[f'\;N]=\begin{pmatrix}1&a\\0&B\end{pmatrix}
$
shows that $B$ is invertible on a neighbourhood of $K_1$.
Choose a smoothly bounded compact Runge neighbourhood $K'_1$ of
$K_1$ contained in this neighbourhood. Since $K'_1$ is Runge in the open
Riemann surface $X$, there is a relative handle decomposition of
$X$ starting from $K'_1$ with handles of index at most one.
As $\GL_d(\C)$ is path-connected, $B|_{K'_1}$ extends continuously
over these handles to all of $X$. The extension agrees with $B$
on $\Int K'_1$, so it is holomorphic near $K_1$.
By the Oka principle with approximation
\cite[Theorem~5.4.4]{Forstneric2017}, the extension can be
approximated uniformly on $K_1$ by holomorphic maps
$\widetilde B:X\to\GL_d(\C)$. Approximate $a$ uniformly on $K_1$
by holomorphic row-valued maps $\widetilde a$ on $X$ using Runge's
theorem. The matrix function 
\[
  	M=[M_1\;\cdots\;M_d]
   	 =A\begin{pmatrix}\widetilde a\\ \widetilde B\end{pmatrix}
\]
then approximate $N$ uniformly on $K_1$, and
\[
  	\det[f'\;M]=\det A\,\det\widetilde B\ne0
  	\qquad\text{on }X.
\]
Cauchy estimates on $K\subset\Int K_1$ give the required $C^k(K)$ approximation.
\end{proof}

%
%
\section{Entire approximation of holomorphic immersions on products}
\label{sec:products}

In this section, we prove Theorem~\ref{thm:cap} on polydiscs
(Theorem~\ref{prod:polydisc-approx}) and deduce the corresponding result
on products of simply connected planar domains (Corollary~\ref{prod:product-approx}).

%
%
\subsection{The attracting basin and exterior coordinates}\label{ss:basin}

The construction in this subsection combines the normalized basin
coordinates of Rosay--Rudin [57, Theorem 9.1] with the thin-basin 
viewpoint of Buzzard and Hubbard [9, Section 3]. In dimension two 
the polynomial automorphism \eqref{geom:polynomial-maps}
is a scaled H\'enon map; in higher dimensions it 
is a scaled composition of shift-like automorphisms in the setting
of Bedford and Pambuccian [7]. This family of maps was used for $n=2$ 
in \cite{OpenAI2026} and adapted to $n>2$ in \cite{ADGWX2026}.

\smallskip
\noindent\textit{The attracting basin.}
Fix $n\ge2$ and choose radii $r_j$ and a contraction factor $a$ such that
\begin{equation}\label{geom:fixed-data}
  	1<r_n<\cdots<r_1,\qquad
  	0<a<1,\qquad r_j<ar_{j-1}\quad(2\le j\le n).
\end{equation}
For an integer $d\ge2$, set
\begin{equation}\label{geom:polynomial-maps}
  	p_j(w)=(w/r_j)^d\quad(2\le j\le n),\quad
  	H_d(x)=\bigl(ax_n,p_2(x_2)-ax_1,\ldots,p_n(x_n)-ax_{n-1}\bigr).
\end{equation}
The map $H_d$ is a polynomial automorphism: its first component
determines $x_n$, and the remaining components determine
$x_{n-1},\ldots,x_1$ successively. Its differential at the origin
is $a$ times a signed permutation matrix, so the origin is attracting. Let
\[
 	 \Omega_d=\{x\in\C^n: \lim_{k\to\infty} H_d^k(x)=0\}
\]
be its basin of attraction. We write
\[
 	 \overline\Delta_R^{\,n} =\{x\in\C^n:|x_j|\le R,\ 1\le j\le n\}.
\]
Using the linearization theorem of Rosay and
Rudin~\cite[Theorem~9.1]{RosayRudin1988},
An et al.~\cite[proof of Lemma~4.1]{ADGWX2026} constructed
biholomorphisms $h_d:\C^n\to\Omega_d$ satisfying
\begin{equation}\label{geom:basin-parametrization}
  	\lim_{d\to\infty} \|h_d-\Id\|_{\overline\Delta_1^{\,n}}=0,
\end{equation}
where the norm is the supremum of the Euclidean norm on the
indicated polydisc.

We use estimates (4.1) and (4.2) from 
\cite[proof of Lemma~4.1]{ADGWX2026}. For the second estimate, 
we choose $\vartheta\in(q,1)$, where $q<1$ is the constant
in (4.2). There are constants $C\ge1$, $\vartheta\in(0,1)$, and $d_0\in\N$, 
depending only on the data in \eqref{geom:fixed-data} and on $n$, with 
the following properties for $d\ge d_0$. First,
\begin{equation}\label{geom:polynomial-bound}
  	|p_j(x_j)|\le C\max(1,|x_1|) \qquad(x\in\Omega_d,\ 2\le j\le n).
\end{equation}
Second, if $x\in\Omega_d$ and $|x_1|>r_1$, then all its
coordinates are nonzero and
\begin{equation}\label{geom:ratio-bound}
  	\left|\frac{p_j(x_j)}{ax_{j-1}}-1\right|
 	 =\left|\frac{H_{d,j}(x)}{ax_{j-1}}\right|<\vartheta
  	\qquad(2\le j\le n),
\end{equation}
where $H_{d,j}$ denotes the $j$th component of $H_d$.
The first estimate \eqref{geom:polynomial-bound} 
controls the coordinate moduli on the part
of the basin where $|x_1|$ is bounded. The second 
estimate \eqref{geom:ratio-bound} gives the
logarithmic coordinates used on the exterior part.

\smallskip
\noindent\textit{Exterior coordinates.}
Let $\operatorname{Log}$ be the 
logarithm on $\{|w-1|<1\}$ with $\operatorname{Log}1=0$. Set
\[
  	\Lambda_\vartheta
  	=\{\operatorname{Log}w:|w-1|<\vartheta\},\qquad
  	R_\vartheta=-\log(1-\vartheta).
\]
The domain $\Lambda_\vartheta$ is simply connected, and the
power series for $\operatorname{Log}(1+z)$ gives
$|\xi|\le R_\vartheta$ for $\xi\in\Lambda_\vartheta$.
Whenever the ratios in \eqref{geom:ratio-bound} lie in the
indicated disc, set
\begin{equation}\label{eq:xij}
  	\xi_j=\operatorname{Log}\!\left(\frac{p_j(x_j)}{ax_{j-1}}\right)
  	\qquad(2\le j\le n).
\end{equation}
The corresponding equations are
\[
  	x_j^d=ar_j^d x_{j-1}e^{\xi_j}\qquad(2\le j\le n).
\]
To parametrize their solutions, choose a variable $s$ so that the last
coordinate is a nonzero multiple of $s$ for fixed $\xi$.
The recurrence then forces the power of $s$ in $x_j$ to be
$d^{n-j}$. Set $D=d^{n-1}$ and define positive constants by
\begin{equation}\label{geom:rho}
  	\rho_1=1,\qquad
  	\rho_j=r_j(a\rho_{j-1})^{1/d}\qquad(2\le j\le n).
\end{equation}
For $\xi=(\xi_2,\ldots,\xi_n)\in\C^{n-1}$, define the auxiliary
exponents $u_j=u_j(\xi)$ recursively by
\[
  	u_1=0,\qquad u_j=\frac{u_{j-1}+\xi_j}{d}
  	\quad (2\le j\le n).
\]
Then, for every $s\in\C^*$, the coordinates
\[
 	 x_1=s^D,\qquad
  	x_j=\rho_j s^{d^{n-j}}e^{u_j(\xi)}
  	\quad (2\le j\le n)
\]
satisfy $x_j^d=ar_j^d x_{j-1}e^{\xi_j}$, since
$\rho_j^d=ar_j^d\rho_{j-1}$ and $d u_j=u_{j-1}+\xi_j$.
Iterating the recurrence for $u_j$ gives the holomorphic map
$\Phi_d:\C^*\times\C^{n-1}\to\C^n$,
\begin{equation}\label{geom:phi}
  	\Phi_{d,1}(s,\xi)=s^D,\qquad
  	\Phi_{d,j}(s,\xi)=\rho_j s^{d^{n-j}}
    	\exp\!\left(\sum_{k=2}^j\frac{\xi_k}{d^{j-k+1}}\right)
  	\qquad(2\le j\le n).
\end{equation}
Note that $\Phi_{d,n}(s,\xi)$ is linear in $s$.

\begin{proposition}\label{geom:exterior}
For every $d\ge2$, the map $\Phi_d$ \eqref{geom:phi} has the following properties.
\begin{enumerate}
\item Its restriction to
$\{|s|>r_1^{1/D}\}\times\Lambda_\vartheta^{\,n-1}$
is a biholomorphism onto
\[
  \mathcal W_d=
  \left\{x\in(\C^*)^n:
    |x_1|>r_1,\quad
    \left|\frac{H_{d,j}(x)}{ax_{j-1}}\right|<\vartheta
    \ (2\le j\le n)\right\}.
\]
The inverse map $\chi_d(x)=(s(x),\xi(x))$ is given by
\begin{equation}\label{geom:chi}
  \begin{aligned}
  	s(x)&=\frac{x_n}{\rho_n}
      	\exp\!\left(-\sum_{k=2}^n\frac{\xi_k(x)}{d^{n-k+1}}\right), \\
    	\xi_j(x)&=\operatorname{Log}\!\left(
     	 \frac{p_j(x_j)}{ax_{j-1}}\right)\qquad(2\le j\le n).    	
  \end{aligned}
\end{equation}
\item On $\C^*\times\C^{n-1}$ one has
\begin{equation}\label{geom:phi-jacobian}
  \det\frac{\partial\Phi_d}{\partial(s,\xi_2,\ldots,\xi_n)}
  =\frac{\Phi_{d,1}\cdots\Phi_{d,n}}{s}\ne0.
\end{equation}
\item If $d\ge d_0$, then
$\Omega_d\cap\{|x_1|>r_1\}\subset\mathcal W_d$.
\end{enumerate}
\end{proposition}

\begin{proof}
\textup{(i)}
For $(s,\xi)\in\{|s|>r_1^{1/D}\}\times
\Lambda_\vartheta^{\,n-1}$, the components of $\Phi_d$ are
nonzero, $|\Phi_{d,1}|>r_1$, and the recurrence gives
\[
  \frac{p_j(\Phi_{d,j})}{a\Phi_{d,j-1}}=e^{\xi_j}
  \qquad(2\le j\le n).
\]
Since $|e^{\xi_j}-1|<\vartheta$, the image lies in $\mathcal W_d$.
The logarithm in \eqref{geom:chi} recovers $\xi_j$, and its
first formula then recovers $s$.

Conversely, for $x\in\mathcal W_d$, define $(s,\xi)$ by
\eqref{geom:chi}. The last component of $\Phi_d(s,\xi)$ is $x_n$.
Both $x$ and $\Phi_d(s,\xi)$ satisfy the same backward recurrence
\begin{equation}\label{eq:recurrence}
  	x_{j-1}=\frac{x_j^d e^{-\xi_j}}{ar_j^d}
  	\qquad(j=n,n-1,\ldots,2).
\end{equation}
Hence all their components agree. In particular, $s^D=x_1$,
so $|s|>r_1^{1/D}$. This proves that the two holomorphic maps
are inverse to each other.

\textup{(ii)}
Dividing row $j$ of the Jacobian matrix by $\Phi_{d,j}$
gives a lower triangular matrix with diagonal
$D/s,1/d,\ldots,1/d$. Its determinant is $1/s$ since
$D=d^{n-1}$, which gives \eqref{geom:phi-jacobian}.

\textup{(iii)}
The inclusion follows from \eqref{geom:ratio-bound} and the
nonvanishing of the coordinates on
$\Omega_d\cap\{|x_1|>r_1\}$.
\end{proof}

\smallskip
\noindent\textit{Rescaled coordinates and uniform estimates.}
For the estimates in Subsection~\ref{sec:annular}, we pass to the
logarithmic cover $s=e^{q/D}$, so $x_1=e^q$.
Differentiating $x_j^d=ar_j^d x_{j-1}e^{\xi_j}$ \eqref{eq:recurrence} gives
\[
 	 \frac{\dd x_j}{x_j}
  	=\frac1d\frac{\dd x_{j-1}}{x_{j-1}}+\frac1d\,\dd\xi_j 
	\quad (j=2,\ldots,n).
\]
In the rescaled variables $\eta_j=\xi_j/d$ the map
$(q,\eta)\mapsto\Phi_d(e^{q/D},d\eta)=x$ is given by
\begin{equation}\label{geom:weighted-phi}
  	x_1=e^q,\qquad
  	x_j=\rho_j\exp\!\left(
     	\frac{q}{d^{j-1}}+\sum_{k=2}^j\frac{\eta_k}{d^{j-k}}  \right)
    	 \quad(2\le j\le n).
\end{equation}
By Proposition~\ref{geom:exterior}\textup{(i)}, the domain
of the biholomorphic parametrization $\Phi_d$ in $(s,\xi)$
coordinates lifts under $(q,\eta)\mapsto(e^{q/D},d\eta)$ to the domain
\[
  	\{\Rea q>\log r_1\}\times (d^{-1}\Lambda_\vartheta)^{n-1}.
\]
In particular, $|\eta_j|\le R_\vartheta/d$ on this lifted domain.
%
The Jacobian matrix of \eqref{geom:weighted-phi} is lower
triangular with diagonal $x_1,\ldots,x_n$. Its inverse is given by
\begin{equation}\label{geom:weighted-inverse}
  	\dd q=\frac{\dd x_1}{x_1},\qquad
  	\dd\eta_j=\frac{\dd x_j}{x_j}
   	  -\frac1d\frac{\dd x_{j-1}}{x_{j-1}}
  	\quad(2\le j\le n).
\end{equation}
Fix $a_-<a_+$ and $T>0$. On the product 
\[
 	 \{a_-\le\Rea q\le a_+\}\times\overline\Delta_T^{\,n-1},
\]
the moduli $|x_j|$ are bounded above and away from zero,
uniformly for all sufficiently large $d$. Indeed,
$\rho_j\to r_j>0$ for $j\ge2$ by \eqref{geom:rho}, and
the real parts of the exponents in \eqref{geom:weighted-phi}
are uniformly bounded there. The entries of the Jacobian are
either zero or $x_j$ times nonnegative powers of $d^{-1}$.
The inverse entries are controlled by \eqref{geom:weighted-inverse}. 
Hence both the Jacobian matrix of \eqref{geom:weighted-phi} 
and its inverse are uniformly bounded on this product.

For $a_-<b_-<b_+<a_+$ and $0<T'<T$, Cauchy estimates give
uniform bounds for the $(q,\eta)$-derivatives of every fixed
order of both matrix-valued functions on
\[
  	\{b_-\le\Rea q\le b_+\}\times\overline\Delta_{T'}^{\,n-1}.
\]
The parametrization and both matrices are $2\pi iD$-periodic in $q$.


%
%
\subsection{Approximation on thin annular products}\label{sec:annular}

We first show that a holomorphic coordinate transformation
on an annular product, sufficiently close to the identity
in a suitable sense, can be approximated by automorphisms
of $\C^*\times\C^r$. The closeness to the identity is
measured on the logarithmic cover, where the domains
used in the proof do not depend on the weight of the
covering map. 

Fix $r\ge1$, a smooth strongly convex exhaustion $p:\R\times\C^r\to\R$,  
and regular levels $a_0<a_1<a_2<a_3<a_4$ above its minimum. 
For $D\ge1$, $c\in\R$, and $(s,\xi)\in \C^*\times\C^r$ set
\begin{equation}\label{eq:KDj}
  	\rho_D(s,\xi)=p(D\log|s|-c,\xi), \quad
  	K_{D,j}=\{\rho_D\le a_j\},\quad 
	U_{D,j}=\{\rho_D<a_j\}.
\end{equation}
The map $\pi_D:\C\times\C^r\to \C^*\times \C^r$ given by 
\[
	\pi_D(q,\xi)=(e^{q/D},\xi)\quad (q\in\C,\ \xi\in\C^r)
\]
is a holomorphic covering map, and
\begin{equation}\label{ann:weighted-coordinate}
 	 (\rho_D\circ\pi_D)(q,\xi)=p(\Rea q-c,\xi).
\end{equation}
For fixed $D$, the sublevels of $\rho_D$ bound $|s|$ above and away from zero and bound $\xi$, so $\rho_D$ is an exhaustion on $\C^*\times \C^r$. The real Hessian of its lift is positive semidefinite with kernel $\R\,\partial_{\Ima q}$. Since this kernel contains no complex line, $\rho_D$ is strictly plurisubharmonic. 
Its compact sublevels are $\OO(\C^*\times\C^r)$-convex by the equality of the
holomorphic and plurisubharmonic hulls on a Stein manifold
\cite[Corollary~2.5.3]{Forstneric2017}.

For a vector-valued function $h$ defined near a compact set
$K\subset\C^*\times\C^r$, its weighted $C^m(K)$ norm is the
Euclidean $C^m$ norm of $h\circ\pi_D$ on $\pi_D^{-1}(K)$.
We use the induced operator norm for differentials. For maps
with values in $\C^*\times\C^r$, weighted approximation means
approximation of compatible lifts in these same coordinates.

\begin{lemma}\label{ann:runge-perturbation}
There is $\varepsilon_0>0$, depending only on $p$ and the levels
$a_0,\ldots,a_4$, with the following properties. Let
$v=(v_q,v_\xi)$ be a holomorphic map to $\C\times\C^r$ on a
neighbourhood of $K_{D,4}$ and assume that
\begin{equation}\label{eq:epsilon0}
  \|v\|_{C^1(K_{D,4})}<\varepsilon_0
\end{equation}
in the weighted norm. Then the maps
\begin{equation}\label{ann:small-isotopy}
  \psi_t(s,\xi)=
  \bigl(s e^{t v_q(s,\xi)/D},\,\xi+t v_\xi(s,\xi)\bigr),
  \qquad 0\le t\le1,
\end{equation}
have the following properties.
\begin{enumerate}
\item $\psi_t$ is a holomorphic embedding on $U_{D,4}$ for every $t\in[0,1]$.
\item The sets $\psi_t(K_{D,0})$ and $\psi_t(K_{D,1})$ are
$\OO(\C^*\times\C^r)$-convex for every $t\in[0,1]$.
\item The map $\psi_1$ can be approximated on $K_{D,0}$ by
holomorphic automorphisms of $\C^*\times\C^r$ in the weighted
$C^m$ norm for every finite $m$.
\end{enumerate}
\end{lemma}

\begin{proof}
\textup{(i)}
Write $\widetilde U_j=\pi_D^{-1}(U_{D,j})$ and
$\widetilde K_j=\pi_D^{-1}(K_{D,j})$. These are the open and
closed sublevels of $p(\Rea q-c,\xi)$, respectively. In
particular, $\widetilde U_4$ is convex. Set
$\widehat v=v\circ\pi_D$. The lift of \eqref{ann:small-isotopy}
starting at the identity is
\[
  \widehat\psi_t(z)=z+t\widehat v(z),\qquad z=(q,\xi).
\]
If $\|\dd\widehat v\|_{\widetilde K_4}<1/2$, integration along
segments gives
\[
  \|\widehat\psi_t(z)-\widehat\psi_t(w)\|
  \ge \tfrac12\|z-w\|
  \qquad(z,w\in\widetilde U_4).
\]
Also, $\dd\widehat\psi_t=I+t\dd\widehat v$ is invertible.
The lift commutes with every deck translation
\[
	T_m(q,\xi)=(q+2\pi iDm,\xi)\quad (m\in\Z). 
\]
If two images under $\psi_t$ agree, the images of their lifts differ by some
$T_m$. Equivariance and injectivity of $\widehat\psi_t$ then
show that the original lifts differ by the same translation.
Hence $\psi_t$ is an embedding on $U_{D,4}$.

We also need the inverse on a neighbourhood of $K_{D,3}$.
The distance
\[
  \delta_0=\dist(\widetilde K_3,\C^{r+1}\setminus
                         \widetilde U_4)>0
\]
is the distance between the corresponding nested sublevels and
complement in $(\Rea q-c,\xi)$, so it is independent of $D$ and
$c$. Choose $0<\rho<\delta_0/3$ and put
\[
	W=\{y:\dist(y,\widetilde K_3)<\rho\}. 
\]
For $y\in W$, the closed ball $\overline B(y,\rho)$ lies in $\widetilde U_4$. 
If $\|\widehat v\|_{\widetilde K_4}<\rho/2$, the map
$z\mapsto y-t\widehat v(z)$ is a contraction of this ball into
itself. Its fixed point is the unique preimage of $y$ under
$\widehat\psi_t$. Thus the holomorphic inverse is defined on $W$.
It commutes with the deck translations there and descends to
$\psi_t^{-1}$ on $\pi_D(W)$.

\textup{(ii)}
Choose $\mu>0$ such that
\[
	4\mu<\min\{a_2-a_1,a_3-a_2\}.
\]
The forward displacement on the
cover is bounded by $\|\widehat v\|_{\widetilde K_4}$, as is the
inverse displacement on $W$. For $\varepsilon_0$ small enough,
$\widehat\psi_t(\widetilde K_1)\subset\widetilde U_4$.
The gradient of $p$ is bounded on its compact sublevel at $a_4$.
Applying this bound along the segments joining points to their
forward or inverse images gives, after decreasing $\varepsilon_0$,
\begin{equation}\label{ann:pullback-estimate}
  \begin{aligned}
    	|\rho_D\circ\psi_t^{-1}-\rho_D|&<\mu
      	 &&\text{on }U_{D,3},\\
   	 |\rho_D\circ\psi_t-\rho_D|&<\mu
     	  &&\text{on }K_{D,1}.
  \end{aligned}
\end{equation}
The smallness threshold for $\varepsilon_0$ is independent of $D$, $c$, and $t$. 
Define
\begin{equation}\label{ann:global-exhaustion}
  \widetilde\rho_{D,t}=
  \begin{cases}
    \max\{\rho_D\circ\psi_t^{-1},\,2\rho_D-a_2\},
       & \rho_D<a_3,\\
    2\rho_D-a_2, & \rho_D\ge a_3.
  \end{cases}
\end{equation}
On $a_3-\mu<\rho_D<a_3$, the term $2\rho_D-a_2$ dominates
$\rho_D\circ\psi_t^{-1}$ by \eqref{ann:pullback-estimate}.
Thus $\widetilde\rho_{D,t}$ is a continuous plurisubharmonic
exhaustion on $\C^*\times\C^r$. 
On $\{\rho_D\le a_1+\mu\}$, the reverse inequality holds:
\[
  	2\rho_D-a_2<\rho_D-\mu<\rho_D\circ\psi_t^{-1}.
\]
In particular, $\widetilde\rho_{D,t}=\rho_D\circ\psi_t^{-1}$
there. Globally, $\widetilde\rho_{D,t}\ge\rho_D-\mu$.

For $\lambda\in[a_0,a_1]$, the forward bound in
\eqref{ann:pullback-estimate} gives 
\[
	\psi_t(\{\rho_D\le\lambda\}) \subset \{\rho_D<a_1+\mu\}
	\quad (t\in [0,1]).
\]
Conversely, $\widetilde\rho_{D,t}(w)\le\lambda$ implies
$\rho_D(w)\le a_1+\mu$. On this region the inverse is defined
and $\widetilde\rho_{D,t}(w)=\rho_D(\psi_t^{-1}(w))$.
Comparing levels, with either strict or non-strict inequalities, gives
\begin{equation}\label{ann:exact-sublevel}
    \psi_t(\{\rho_D\le\lambda\})
      =\{\widetilde\rho_{D,t}\le\lambda\},\qquad 
    \psi_t(\{\rho_D<\lambda\}) =\{\widetilde\rho_{D,t}<\lambda\}
\end{equation}
for all $t\in[0,1]$. The compact sublevels on the right are holomorphically convex
by the hull criterion used above. Taking $\lambda=a_0,a_1$ proves \textup{(ii)}.

\textup{(iii)}
By \eqref{ann:exact-sublevel},
$\psi_t(U_{D,1})=\{\widetilde\rho_{D,t}<a_1\}$.
Every compact subset of this domain is contained in a
holomorphically convex sublevel $\{\widetilde\rho_{D,t}\le\lambda\}$ with
$\lambda\in[a_0,a_1)$. Oka--Weil approximation therefore shows
that $\psi_t(U_{D,1})$ is Runge in $\C^*\times\C^r$.
The maps $\psi_t$ form a smooth isotopy of holomorphic
embeddings of $U_{D,1}$ starting at the inclusion. Since
$\C^*\times\C^r$ has the density property
\cite{Varolin2001}, see also
\cite[Theorem~4.10.9(b)]{Forstneric2017}, 
the Forstneri\v c--Rosay--Varolin theorem 
\cite[Theorem~4.10.5]{Forstneric2017} gives automorphisms
$\Psi$ approximating $\psi_1$ uniformly on compact subsets of $U_{D,1}$.
Fix $D$ and a compact neighbourhood $L$ of $K_{D,0}$ in
$U_{D,1}$. Write $\Psi=(\Psi_s,\Psi_\xi)$ where the subscript denotes
the respective component, and likewise for $\psi_1$.
For sufficiently close approximation on $L$, the
quotient $\Psi_s/(\psi_1)_s$ is near $1$ there. Using the branch
$\operatorname{Log}$ on $\{|w-1|<1\}$ with $\operatorname{Log}1=0$,
choose the lift of $\Psi\circ\pi_D$ near $\pi_D^{-1}(L)$ by
\[
  	\widehat\Psi-\widehat\psi_1
 	 =
 	 \left(
    	D\operatorname{Log}\frac{\Psi_s}{(\psi_1)_s},
    	\,\Psi_\xi-(\psi_1)_\xi
  	\right)\circ\pi_D .
\]
Uniform convergence of this difference to zero on
$\pi_D^{-1}(L)$ and Cauchy estimates on the smaller lifted
set $\pi_D^{-1}(K_{D,0})$ give the weighted $C^m$
approximation. No uniformity in $D$ is needed in this last step.
\end{proof}

We now apply 
Lemma \ref{ann:runge-perturbation} to a family of maps defined on the product
of a strip and a polydisc. Fix $u_-<u_+$ and $\tau>0$, and let
\[
  f_d:\{q\in\C:u_-<\Rea q<u_+\}\times\Delta_\tau^r
       \longrightarrow\C^{r+1},\qquad d\in\N,
\]
be holomorphic maps periodic under $q\mapsto q+2\pi iD_d$,
where $D_d\ge1$. Write $\eta=(\eta_1,\ldots,\eta_r)$ for the normal coordinate 
and set
\begin{equation}\label{eq:Bdq}
  B_d(q)=
  \bigl[\partial_q f_d(q,0)\;\;
        \partial_{\eta_1}f_d(q,0)\;\;\cdots\;\;
        \partial_{\eta_r}f_d(q,0)\bigr].
\end{equation}

\begin{proposition}\label{ann:squeezed}
Assume that $B_d(q)$ is invertible on the strip and that, for
some $M>0$ and every $d\in\N$,
\[
  	\sup_{\substack{u_-<\Rea q<u_+\\ \eta\in\Delta_\tau^r}}
    	   \|f_d(q,\eta)\|\le M,\qquad
  	\sup_{u_-<\Rea q<u_+}\|B_d(q)^{-1}\|\le M.
\]
Given $u_-<u_1<u_2<u_+$ and $R>0$, set
\begin{equation}\label{eq:QdR}
  	Q_{d,R}=\{u_1\le D_d\log|s|\le u_2\} \times\overline\Delta_R^r.
\end{equation}
There is $d_0\in\N$ such that for every $d\ge d_0$ one has $R/d<\tau$ 
and the map
\begin{equation}\label{eq:Fd}
  	F_d(s,\xi)=f_d(D_d\log s,\xi/d) 
\end{equation}
can be approximated arbitrarily closely on $Q_{d,R}$ in the
weighted $C^m$ norm, for every $m\ge0$, by holomorphic
immersions $\C^*\times\C^r\to\C^{r+1}$.  
\end{proposition}

Note that the expression \eqref{eq:Fd} is independent of the choice of
$\log s$ by the $2\pi iD_d$-periodicity of $f_d$ in $q$.

\begin{proof}
Choose compact intervals
\[
  [u_1,u_2]\Subset I_0\Subset I_1\Subset I_2\Subset I_3
  \Subset(u_-,u_+)
\]
and a radius $0<\tau_0<\tau$. Write
\[
	S_j=\{q:\Rea q\in I_j\}\quad (j=0,\ldots,3)
\]
All these choices are independent of $d$ and $D_d$.

The curve $f_d(q,0)$ and the normal columns
$\partial_{\eta_j}f_d(q,0)$ descend under $s=e^{q/D_d}$.
With respect to the nowhere vanishing form
$\theta=D_d\,\dd s/s$, their frame matrix is $B_d(q)$.
Apply Proposition~\ref{norm:annular-data} with $X=\C^*$ and
the compact Runge annulus
\[
  \{s\in\C^*:D_d\log|s|\in I_3\}.
\]
The descended data are holomorphic on the larger open annulus
\[
	\{s\in\C^*:u_-<D_d\log|s|<u_+\}.
\]
For each $d$, choose the global holomorphic curve and normal
columns supplied by Proposition~\ref{norm:annular-data} so that,
after lifting to $S_3$, they approximate $f_d(q,0)$ and
$\partial_{\eta_j}f_d(q,0)$, respectively, within $d^{-2}$
in the $C^1$ norm in $q$. This is possible because, for fixed
$d$, differentiation with respect to $q$ is given by
$\partial_q=(s/D_d)\partial_s$ on the lifted annulus.

By Theorem~\ref{th:norm-extension}, the approximating curve
and normal columns extend to a holomorphic immersion
$\widetilde F_{0,d}:\C^*\times\C^r\to\C^{r+1}$, with normal
coordinate $\eta$. Put
\[
  \widehat F_{0,d}(q,\eta)
     =\widetilde F_{0,d}(e^{q/D_d},\eta).
\]
On $S_3$, its differential at $(q,0)$ differs from $B_d(q)$
by $O(d^{-2})$, so the inverse differential there is uniformly
bounded for large $d$. Cauchy estimates for $f_d$ and the
$C^1$ approximation give uniform bounds on $S_3$ for the
lifted approximating curve and normal columns and their first
$q$-derivatives. In \eqref{norm:coefficients}, with the form
$\theta$ chosen above, each lifted coefficient is the first
coordinate of the $q$-derivative of the corresponding
approximating normal column in the frame formed by the
$q$-derivative of the approximating curve and the
approximating normal columns. These coefficients are uniformly
bounded by the inverse frame bound. Formulas
\eqref{norm:triangular-functions} and
\eqref{norm:extension-formula} consequently bound
$\widehat F_{0,d}$ uniformly on
$S_3\times\overline\Delta_{R'}^r$ for each fixed $R'>0$.
Cauchy estimates now give uniform Hessian bounds for $f_d$
and $\widehat F_{0,d}$ on
$S_2\times\overline\Delta_{\tau_0}^r$. Their values and
first normal derivatives at $\eta=0$ differ by $O(d^{-2})$.
Taylor's formula 
gives
\begin{equation}\label{ann:central-discrepancy}
  \|f_d(q,\eta)-\widehat F_{0,d}(q,\eta)\|
  \le C(d^{-2}+\|\eta\|^2)
  \qquad
  \bigl((q,\eta)\in S_2\times\overline\Delta_{\tau_0}^r\bigr).
\end{equation}
Here and below the constants in the estimates on the cover
are independent of $d$, $D_d$, and $\Ima q$.
Take $q\in S_1$, $\xi\in\Delta_{R+2}^r$, and
$z=(q,\xi/d)$. For large $d$, we have
$(R+2)/d<\tau_0/2$. The Hessian bound and the inverse bound
at $(q,0)$ give a uniform bound for
$(\dd\widehat F_{0,d}(z))^{-1}$. We seek a displacement
$w_d=(\sigma_d,\upsilon_d)$ satisfying
\begin{equation}\label{ann:inverse-equation}
  \widehat F_{0,d}(q+\sigma_d,\xi/d+\upsilon_d)
     =f_d(q,\xi/d).
\end{equation}
Consider the map
\[
  w\longmapsto
  w+(\dd\widehat F_{0,d}(z))^{-1}
       \bigl[f_d(z)-\widehat F_{0,d}(z+w)\bigr].
\]
For large $d$, the points $z=(q,\xi/d)$ under consideration
lie in $S_1\times\overline\Delta_{\tau_0/2}^r$, which is at
positive distance from the boundary of $S_2\times\Delta_{\tau_0}^r$.
Choose a ball about $0$, of radius independent
of $d$, $D_d$, and $z$, such that $z+w$ stays in $S_2\times\Delta_{\tau_0}^r$. 
By the uniform Hessian and inverse differential bounds,
we may take the radius small enough that the displayed map has
derivative of norm at most $1/2$ on the ball.
Its value at $w=0$ is $O(d^{-2})$
by \eqref{ann:central-discrepancy}, so for large $d$ it maps
the closed ball into itself. Its unique fixed point satisfies
\begin{equation}\label{ann:correction-size}
  \|w_d(q,\xi)\|=O(d^{-2}).
\end{equation}
Iteration from $0$ converges locally uniformly and shows that
$w_d$ is holomorphic on
$\Int S_1\times\Delta_{R+2}^r$. Uniqueness and periodicity of
the data give period $2\pi iD_d$ in $q$.

Returning to $s=e^{q/D_d}$ and to the coordinate $\xi=d\eta$ gives the source map
\begin{equation}\label{ann:descended-correction}
  	\psi_d(s,\xi)=
 	 \bigl(s e^{\sigma_d(q,\xi)/D_d},\,
     	   \xi+d\upsilon_d(q,\xi)\bigr).
\end{equation}
Its lifted displacement in $(q,\xi)$ is $\widehat v=(\sigma_d,d\upsilon_d)$.
The product $S_0\times\overline\Delta_{R+1}^r$ lies at positive
distance from the boundary of
$\operatorname{Int}(S_1)\times\Delta_{R+2}^r$, independently
of $d$ and $D_d$. Hence \eqref{ann:correction-size} and Cauchy
estimates on the smaller product give 
\begin{equation}\label{ann:small-weighted-correction}
  \|\widehat v\|_{C^1(S_0\times\overline\Delta_{R+1}^r)}
      =O(d^{-1}).
\end{equation}
Choose the exhaustion and levels in
Lemma~\ref{ann:runge-perturbation} so that
\begin{equation}\label{eq:inclusions}
  Q_{d,R}\subset\Int K_{D_d,0},\qquad
  K_{D_d,4}\subset
  \pi_{D_d}(S_0\times\overline\Delta_{R+1}^r).
\end{equation}
To do this, set $c=(u_1+u_2)/2$, $A=(u_2-u_1)/2$, and take
\begin{equation}\label{ann:rounded-exhaustion}
  p(u,\xi)=(u/A)^{2k}
     +\sum_{j=1}^r (|\xi_j|/R)^{2k}
     +\varepsilon(u^2+\|\xi\|^2),
  \qquad u=\Rea q-c.
\end{equation}
Choose a slightly larger product containing
$[-A,A]\times\overline\Delta_R^r$ in its interior and
contained in $(\Int I_0-c)\times\Delta_{R+1}^r$.
For sufficiently large $k$, at least one power term exceeds
$r+2$ on the boundary of the larger product, whereas the
sum of the power terms is at most $r+1$ on the smaller
product. Choose $\varepsilon>0$ so small that the maximum of
$p$ on the smaller product is less than $r+2$. The quadratic
term gives a positive definite real Hessian. Five levels
between that maximum and $r+2$ give \eqref{eq:inclusions}.
These choices are independent of $d$ and $D_d$.

For all sufficiently large $d$,
\eqref{ann:small-weighted-correction} meets the threshold
of Lemma~\ref{ann:runge-perturbation}. The threshold $d_0$
is independent of $D_d$ and of the order $m$ of the desired
approximation. Fix $d\ge d_0$. By part \textup{(iii)} of
the lemma, $\psi_d$ can be approximated arbitrarily closely
on $K_{D_d,0}$ by automorphisms
$\Psi=(\Psi_s,\Psi_\xi)$ of $\C^*\times\C^r$. Each map
\[
  G(s,\xi)=\widetilde F_{0,d}
     \left(\Psi_s(s,\xi), d^{-1}{\Psi_\xi(s,\xi)}\right)
\]
is a global immersion, since it is the composition of
$\widetilde F_{0,d}$ with two automorphisms of the source.
With $\psi_d$ in place of $\Psi$, the same expression equals
$F_d$ by \eqref{ann:inverse-equation}. Thus these maps $G$
approximate $F_d$ uniformly on a compact neighbourhood of
$Q_{d,R}$ in $K_{D_d,0}$. Cauchy estimates on the cover give
the asserted weighted $C^m$ approximation.
\end{proof}

\begin{corollary}\label{ann:exterior-approx}
Let $n\ge2$, and let $f$ be a holomorphic immersion
on a neighbourhood of $\overline\Delta_b^{\,n}$.
Assume that the radii in \eqref{geom:fixed-data}
satisfy $r_j<b$ for $j=1,\ldots,n$. Fix $0<c_1<c_2<b$ and $R>0$.
Then, for all sufficiently large integers $d$,
the map $\Phi_d$ takes a neighbourhood of
\[
	A_{d,R}=\{c_1\le |s|^{d^{n-1}}\le c_2\} \times\overline\Delta_R^{\,n-1}
\]
into $\Delta_b^n$. Moreover, the holomorphic
immersion $f\circ\Phi_d$, defined on a
neighbourhood of $A_{d,R}$, can be approximated
arbitrarily closely on $A_{d,R}$, with derivatives
through any prescribed finite order, by
holomorphic immersions
$\C^*\times\C^{n-1}\to\C^n$.
\end{corollary}

\begin{proof}
Choose $c_0,c_3$ such that $0<c_0<c_1<c_2<c_3<b$. 
Set $D_d=d^{n-1}$ and
\begin{equation}\label{eq:xd}
  	x_d(q,\eta)=\Phi_d(e^{q/D_d},d\eta).
\end{equation}
On the strip $\log c_0<\Rea q<\log c_3$, the first coordinate
of $x_d$ has modulus between $c_0$ and $c_3$. For $j\ge2$
and $\eta\in\Delta_\tau^{n-1}$, the real part of the exponent
in \eqref{geom:weighted-phi} has absolute value at most
$C/d+2\tau$. Since $\rho_j\to r_j<b$, we may choose a fixed
$\tau>0$ so small that, for all sufficiently large $d$, the
remaining coordinate moduli are bounded above by a constant
strictly less than $b$ and below by a positive constant.
Thus $f_d=f\circ x_d$ is defined and uniformly bounded on
this strip times $\Delta_\tau^{n-1}$.

Writing $J_d=\dd x_d$, we have
\[
  B_d(q)^{-1}
    =J_d(q,0)^{-1}\bigl(\dd f(x_d(q,0))\bigr)^{-1}.
\]
The first factor is uniformly bounded by
\eqref{geom:weighted-inverse} and the lower bounds on the
coordinate moduli. The second is uniformly bounded because
$f$ is an immersion and the images lie in a fixed compact
subset of $\Delta_b^n$. The map $x_d$, and hence $f_d$, is
periodic under $q\mapsto q+2\pi iD_d$.
Apply Proposition~\ref{ann:squeezed} with outer strip
boundaries $\log c_0,\log c_3$ and with $u_1=\log c_1$, $u_2=\log c_2$. 
Taking $s=e^{q/D_d}$, we have
\[
  f_d(q,\xi/d)=f(\Phi_d(s,\xi)),\qquad e^{\Rea q}=|s|^{D_d}.
\]
This gives the required approximation on the stated product.
For each fixed $d$, the weighted and ordinary derivative
norms for maps to $\C^n$ are equivalent on this compact
annular product, by the local change of coordinates
$q=D_d\log s$.
\end{proof}

%
%
\subsection{Gluing and approximation on polydiscs}\label{sec:polydiscs}

The annular model from Corollary~\ref{ann:exterior-approx} can
be joined to the given immersion by splitting a small change of
source coordinates. The next lemma produces that change from
the difference of the two maps.

\begin{lemma}
\label{prelim:transition}
Let \(f:U\to\C^n\) be a holomorphic immersion on an open set
$U\subset\C^n$, and let $K\Subset U$ be a compact set. Then there exist
a neighbourhood \(V\Subset U\) of \(K\), a radius \(r>0\) for
uniqueness in the source, a target perturbation radius \(\delta>0\), and
a holomorphic map
\[
 	B:V\times\{v\in\C^n:|v|<\delta\}\longrightarrow U
\]
satisfying
\[
 	B(z,0)=z,\qquad f(B(z,v))=f(z)+v,\qquad |B(z,v)-z|\le 2M_f|v|,
\]
where \(M_f\) is an upper bound for \(\|(\dd f_z)^{-1}\|\)
on \(V\) in the Euclidean operator norm. The point \(B(z,v)\)
is the unique solution $\zeta\in U$ of $f(\zeta)=f(z)+v$ within distance
$r$ of $z$. Moreover, the following assertions hold.
\begin{enumerate}
\item If \(g\) is holomorphic near \(K\) and
\(\sup_K|g-f|<\delta/2\), there is a holomorphic map $\gamma$ on a neighbourhood of $K$ with
\[
 	\gamma(z)=B(z,g(z)-f(z)),\qquad f\circ\gamma=g .
\]
\item Under the hypotheses of \textup{(i)}, if \(K\) is a compact
piece of a smooth real submanifold with a smooth parametrization, then 
for every integer $k\ge0$, if $\|g-f\|_{C^k(K)}$ is sufficiently small, one has
\[
	 \|\gamma-\Id\|_{C^k(K)}
	 \le C_{f,K,k}\|g-f\|_{C^k(K)} .
\]
\item Under the hypotheses of \textup{(i)}, for each open subset 
\(W_1\Subset\Int K\), 
if the uniform error $\|g-f\|_K$ is sufficiently small, then $\gamma|_{W_1}$ 
is an embedding. 
\end{enumerate}
\end{lemma}

\begin{proof}
Apply the holomorphic inverse function theorem with parameters to the map 
\[
 	(z,\zeta)\longmapsto(z,f(\zeta)-f(z))
\]
along \(\{(z,z):z\in K\}\). The derivative in \(\zeta\) is
\(\dd f_z\) there. Compactness gives uniform \(V,r,\delta\);
uniqueness within the source radius makes the local branches
agree. This is the equidimensional inverse construction
underlying~\cite[Lemma~5.1]{Forstneric2003}. Decreasing the
target radius gives \(\|\partial_v B\|\le 2M_f\), since at
\(v=0\) the derivative is \((\dd f_z)^{-1}\).

\textup{(i)} The strict bound on \(K\) gives \(|g-f|<\delta\) on a
neighbourhood of \(K\), so \(B(z,g(z)-f(z))\) is defined there.
The identity
\[
 	B(z,v)-z=\int_0^1 \partial_v B(z,tv)\,v\,\dd t
\]
gives the displacement bound.

\textup{(ii)} With \(v=g-f\), differentiate
this integral along the given parametrization of \(K\). Each
term has a factor \(g-f\) or one of its derivatives in the
given real coordinates. The derivatives of \(B\) stay bounded
on fixed compact subsets of its parameter domain, giving
the \(C^k(K)\) estimate in \textup{(ii)}.

\textup{(iii)} Choose \(\ell>0\) such that the closed \(2\ell\)-neighbourhood 
of \(\overline W_1\) lies in \(\Int K\). The displacement
estimate and Cauchy estimates give
\[
 	\sup_K|\gamma-\Id|<\ell/3,\qquad
 	\|\dd\gamma-I\|<1/2
 	\quad\text{within distance }\ell\text{ of }\overline W_1
\]
when the error is small enough. Integration along segments
gives \(|\gamma(z)-\gamma(w)|\ge |z-w|/2\) for points of
\(W_1\) at distance less than \(\ell\). For pairs at distance at
least \(\ell\), the displacement bound ensures distinct images.
The derivative is invertible on \(W_1\) by the same bound.
\end{proof}

\begin{proposition}\label{prod:finite-extension}
Let $f$ be a holomorphic immersion from a neighbourhood of
$\overline\Delta_1^{\,n}$ into $\C^n$, $n\ge2$.
For every $R>1$ and every $\varepsilon>0$, there exists a holomorphic 
immersion \(\widetilde f\) from a neighbourhood of \(\overline\Delta_R^{\,n}\)
to $\C^n$ satisfying
$
 	\sup_{\overline\Delta_1^{\,n}}|\widetilde f-f|<\varepsilon .
$
\end{proposition}

\begin{proof}
Take \(b>1\) such that \(f\) is immersive near
\(\overline\Delta_b^{\,n}\). Choose \(a,r_1,\ldots,r_n\) as in
\eqref{geom:fixed-data} with \(r_1<b\); for example, take
\(r_j=b^{(n-j+1)/(n+1)}\) and \(b^{-1/(n+1)}<a<1\).
Fix the radial levels
\begin{equation}\label{prod:radial-margins}
 r_1<c_0<c_1<\delta_1<\delta_2<c_2<c_3<b .
\end{equation}
The cut levels $\delta_1,\delta_2$, used below in~\eqref{prod:compact-pair},
keep the overlap strictly inside the approximation annulus, measured
in the radial variable \(|(h_d)_1|=|s|^D\) of~\eqref{prod:coordinate-range}.
With these choices the bound \(C\) in
\eqref{geom:polynomial-bound}, the ratio bound \(\vartheta\)
and the logarithm bound \(R_{\vartheta}\) are independent
of the degree. Fix a transverse radius \(T>R_{\vartheta}\).

Choose \(d\in\N\) large enough for the exterior geometry and
Corollary~\ref{ann:exterior-approx} with these radii.
By \eqref{geom:basin-parametrization}, for large \(d\) the
image $h_d(\overline\Delta_1^{\,n})$ stays in a fixed compact subset of 
$\Delta_b^n$. Uniform continuity of \(f\), together with \(c_1>1\) and
\(r_j(Cc_2)^{1/d}\to r_j<b\), allows us to fix \(d\) so that
\begin{equation}\label{prod:degree-conditions}
 \|f\circ h_d-f\|_{\overline\Delta_1^{\,n}}<\varepsilon/2,
 \qquad \|(h_d)_1\|_{\overline\Delta_1^{\,n}}<c_1,
 \qquad r_j(Cc_2)^{1/d}<b\quad(2\le j\le n).
\end{equation}
Use the weight \(D=d^{n-1}\) for this degree.
The two open sets in \(\C^n\)
\[
	 U_A^0=\{z:|(h_d)_1(z)|<c_2\},\qquad
 	U_B^0=\{z:|(h_d)_1(z)|>c_1\}
\]
cover $\C^n$. On \(U_A^0\) the coarse basin bound
\eqref{geom:polynomial-bound} gives
\[
	 |(h_d)_j(z)|\le r_j(Cc_2)^{1/d}<b \quad(2\le j\le n).
\]
Together with \(|(h_d)_1|<c_2<b\), this makes the map 
\begin{equation}\label{prod:inner-map}
 	f_A=f\circ h_d:U_A^0\longrightarrow\C^n
\end{equation}
a holomorphic immersion. On \(U_B^0\) the exterior coordinates
from Proposition~\ref{geom:exterior} give a holomorphic embedding
\(\chi_d\circ h_d:U_B^0\to\C^*\times\C^{n-1}\), with
\begin{equation}\label{prod:coordinate-range}
 	|s|^D=|(h_d)_1(z)|,\qquad |\xi_j|\le R_{\vartheta}.
\end{equation}
Thus a global immersion \(G:\C^*\times\C^{n-1}\to\C^n\) gives an immersion
\begin{equation}\label{prod:outer-map}
 	f_B=G\circ\chi_d\circ h_d:U_B^0\longrightarrow\C^n .
\end{equation}
Following 
\cite[proof of Proposition~4.2]{ADGWX2026}, 
we decompose $K=\overline\Delta_R^{\,n}$ into the compact pair
\begin{equation}\label{prod:compact-pair}
 	K_A=K\cap\{|(h_d)_1|\le\delta_2\},\qquad
 	K_B=K\cap\{|(h_d)_1|\ge\delta_1\}.
\end{equation}
Their union \(K\) has a basis of convex, hence Stein,
neighbourhoods. The closures of \(K_A\setminus K_B\) and
\(K_B\setminus K_A\) lie in $\{|(h_d)_1|\le\delta_1\}$ and $\{|(h_d)_1|\ge\delta_2\}$,
respectively, and are disjoint.
If $K_B$ is empty, \eqref{prod:compact-pair} and $\delta_1<c_2$
give $K\subset U_A^0$; the first inequality in
\eqref{prod:degree-conditions} then gives the required approximation by $f_A$.
Otherwise fix relatively
compact open neighbourhoods \(W_1,W_2\) of \(K_A\cap K_B\)
with
\[
 	\overline W_1\Subset W_2,\qquad
 	\overline W_2\Subset U_A^0\cap U_B^0 .
\]
By \eqref{prod:coordinate-range}, the image
\((\chi_d\circ h_d)(\overline W_2)\) lies in 
\(\{c_1\le |s|^D\le c_2\}\times\overline\Delta_T^{\,n-1}\).
On this overlap
\begin{equation}\label{prod:overlap-identity}
	 f_A=f\circ\Phi_d\circ\chi_d\circ h_d.
\end{equation}
By Corollary~\ref{ann:exterior-approx} we can approximate \(f\circ\Phi_d\)
by an immersion \(G:\C^*\times\C^{n-1}\to\C^n\) on this product, 
making \(\|f_B-f_A\|_{\overline W_2}\) arbitrarily small with \(d,W_1,W_2\) 
fixed, where $f_B$ is defined by \eqref{prod:outer-map}.

Apply Lemma~\ref{prelim:transition} to \(f_A\) on
\(\overline W_2\). For \(f_B-f_A\) sufficiently small there, the
parametrized local inverse \(B\) gives the holomorphic transition map 
\[
	\gamma(z)=B(z,f_B(z)-f_A(z))
\]
near \(\overline W_2\) with
\begin{equation}\label{prod:transition}
 	f_A\circ\gamma=f_B,\qquad
 	\|\gamma-\Id\|_{\overline W_2}
 	\le 2M_{f_A}\|f_B-f_A\|_{\overline W_2}.
\end{equation}
Since \(W_1\Subset W_2\), Lemma~\ref{prelim:transition}\textup{(iii)}
makes \(\gamma|_{W_1}\) an injective immersion for sufficiently small error
on \(\overline W_2\).
The overlap neighbourhood \(W_1\) and the pair \((K_B,K_A)\) meet the 
hypotheses of Forstneri\v{c}'s compositional splitting
theorem~\cite[Theorem~9.7.1]{Forstneric2017}. It gives 
open neighbourhoods $U_A\Subset U_A^0$ of $K_A$ and 
$U_B\Subset U_B^0$ of $K_B$, respectively, 
and injective holomorphic maps $\alpha:U_A\to \C^n$ 
and $\beta:U_B\to\C^n$, close to the identity, such that 
\begin{equation}\label{prod:splitting-order}
 	\alpha(U_A)\subset U_A^0,\qquad \beta(U_B)\subset U_B^0,\qquad
 	\gamma\circ\beta=\alpha\quad\text{on }U_A\cap U_B .
\end{equation}
For the fixed pair and overlap neighbourhood, the splitting maps 
$\alpha$ and $\beta$ can be made arbitrarily close to the identity by taking 
$\gamma$ sufficiently close to the identity on $W_1$.
On \(U_A\cap U_B\), the splitting uses \(\gamma|_{W_1}\), so 
\(\beta(U_A\cap U_B)\subset W_1\) and \eqref{prod:splitting-order} implies 
\[
	 f_A\circ\alpha=f_A\circ\gamma\circ\beta=f_B\circ\beta.
\]
The two compositions therefore glue to a holomorphic immersion
\(\widetilde f\) on a neighbourhood of \(K=\overline\Delta_R^{\,n}\).
By \eqref{prod:degree-conditions}, 
$\overline\Delta_1^{n} \subset K_A\setminus K_B\). 
Take \(\alpha\) close enough to the identity that
\(\|f_A\circ\alpha-f_A\|_{\overline\Delta_1^{n}}<\varepsilon/2\).
The bound \(\|f_A-f\|_{\overline\Delta_1^{n}}<\varepsilon/2\)
in \eqref{prod:degree-conditions} gives the required approximation.
\end{proof}

An inductive use of Proposition~\ref{prod:finite-extension}
gives the following. 

%
%
\begin{theorem}\label{prod:polydisc-approx}
Let \(P\subset\C^n\) be a closed polydisc with positive radii, \(n\ge2\).
Given a holomorphic immersion \(f:U\to \C^n\) on a neighbourhood 
of \(P\), a number \(\varepsilon>0\) and an integer \(k\ge0\), there is a 
holomorphic immersion \(F:\C^n\to\C^n\) with
\[
 	\|F-f\|_{C^k(P)}<\varepsilon.
\]
\end{theorem}

\begin{proof}
It suffices to consider the case $k=0$. For $k\ge1$, apply the $C^0$ 
case on a slightly larger closed polydisc inside the given neighbourhood 
of $P$, and use Cauchy estimates.

Let $p$ be the centre of $P$ and choose $1=R_0<R_1<\cdots$ with 
$R_j\to\infty$. Set $P_j=p+R_j(P-p)$ for $j\ge0$. Then, $P_j$ 
contained in the interior of $P_{j+1}$ for every $j$ and 
$\bigcup_{j=0}^\infty P_j=\C^n$.
Applying Proposition ~\ref{prod:finite-extension} inductively yields
a sequence of holomorphic immersions $f_j:U_j\to\C^n$
on open neighbourhoods of $P_j$, with $f_0=f$, such that 
$f_{j+1}$ approximates $f_j$ uniformly on a neighbourhood of $P_j$
for every $j=0,1,\ldots$. Choose the successive uniform errors on $P_j$ 
to be summable, with sum less than $\varepsilon$. 
By approximating on slightly
larger polydiscs and using Cauchy estimates, choose the errors
also so that the least singular value of $\dd f_{j+1}$ on $P_j$
is at least $(1-2^{-j-2})$ times that of $\dd f_j$ at each point.
The maps then converge locally uniformly to a holomorphic map
$F:\C^n\to\C^n$ with $\|F-f\|_{P_0}<\varepsilon$.
On each $P_m$, the least singular value stays bounded away from
zero, since $\prod_{j=m}^\infty(1-2^{-j-2})>0$.
Hence $F$ is an immersion.
\end{proof}

\begin{corollary}\label{prod:product-approx}
Let \(U_1,\ldots,U_n\subset\C\), \(n\ge2\), be simply connected
domains and \(f:U=U_1\times\cdots\times U_n\to\C^n\) a holomorphic
immersion. For every compact set \(K\) in the product, every
\(\varepsilon>0\), and every integer \(k\ge0\), there is a
holomorphic immersion \(F:\C^n\to\C^n\) with
\[
 	\|F-f\|_{C^k(K)}<\varepsilon .
\]
\end{corollary}

\begin{proof}
By Cauchy estimates, it suffices to prove uniform approximation on arbitrary 
compact sets in $U$. A factor equal to \(\C\) may be replaced by a large
round disc containing the projection of \(K\). Choose Riemann
maps \(\kappa_j:\Delta\to U_j\) and let 
\(\kappa=(\kappa_1,\ldots,\kappa_n):\Delta^n\to U\) be their product. 
Choose \(0<\rho<1\) with \(\kappa^{-1}(K)\subset\Delta_\rho^n\).
Theorem~\ref{prod:polydisc-approx} gives an entire immersion
\(H:\C^n\to\C^n\) with $\|H-f\circ\kappa\|_{\Delta_\rho^{n}}<\varepsilon/2$.
Setting $U_\rho=\kappa(\Delta_\rho^{n})$, it follows that 
\begin{equation}\label{eq:H}
	\|H\circ\kappa^{-1} -f\|_{U_\rho}<\varepsilon/2.
\end{equation}
Each compact set \(\kappa_j(\overline\Delta_\rho)\subset U_j\) is 
polynomially convex and \(\kappa_j^{-1}\) is noncritical near it. 
By \cite[Theorem~3.1]{Forstneric2003} there are 
entire noncritical functions \(\iota_j:\C\to\C\)
arbitrarily close to \(\kappa_j^{-1}\) on $\kappa_j(\overline\Delta_\rho)$. 
The product map $\iota=(\iota_1,\ldots,\iota_n):\C^n\to\C^n$ 
is an immersion. By uniform continuity of $H$ near 
\(\kappa^{-1}(K)\subset\Delta_\rho^n\), the errors can be chosen so that
$\|H\circ\iota-H\circ\kappa^{-1}\|_K<\varepsilon/2$. 
This and \eqref{eq:H} imply \(\|H\circ\iota-f\|_K<\varepsilon\). 
Thus the entire immersion \(F=H\circ\iota:\C^n\to\C^n\) 
satisfies the corollary.
\end{proof}

%
%
\section{Approximation on a real hyperplane}
\label{sec:real-approximation}

The main result of this section is Proposition \ref{flat:c1}, which
shows that we can approximate holomorphic immersions defined near 
compact convex subsets of a real hyperplane by entire immersions, 
with \(C^1\) control on those subsets.
For \(n\ge2\), use coordinates \(z=(z_1,z')\in\C\times\C^{n-1}\)
with $z'=(z_2,\ldots,z_n)$ and the real hyperplane
\begin{equation}\label{eq:mathcalH}
	 \mathcal H=\{z:\Ima{}z_1=0\}.
\end{equation}
On a compact set \(S\subset\mathcal H\), the tangential
\(C^1(S)\) norm uses the values and first derivatives in
\(\Rea{}z_1,\Rea{}z_j,\Ima{}z_j\) $(j=2,\ldots,n)$.
For holomorphic maps the remaining derivative is given by
\(\partial_{\Ima{}z_1}=i\partial_{\Rea{}z_1}\),
so the tangential and ambient \(C^1(S)\) norms are equivalent.
Directed approximation from Section~\ref{sec:dirrected} first gives
independent complex tangential derivatives. A periodic correction in
the \(\Rea{}z_1\)-direction replaces the 
leading transverse coefficient (that is, the coefficient of the 
$z_1$-derivative modulo the span of the $z'$-derivatives) 
by a nonvanishing oscillation, normalized to keep the \(C^1\) error
small on the given convex set. At sufficiently high frequency,
the error terms in the differential are small on a larger product
of a real interval and a polydisc, so the corrected map is an immersion
near that product. Approximation on products from
Section~\ref{sec:products} then gives the required entire immersion.
Similar oscillatory corrections of maps have been used in the literature
for various purposes: by Nash \cite{Nash1954} for constructing isometric 
immersions and embeddings in low codimensions, by 
Gromov \cite{Gromov1973,Gromov1986} in convex integration theory, 
by Alarc{\'o}n et al. \cite{AlarconForstnericLopez2021} in the 
Calabi--Yau problem for minimal surfaces, and others.

A function \(v(s)\) holomorphic near the unit circle in $\C$ has
Laurent constant term
\begin{equation}\label{sel:constant-term}
 	\CT_s v=\frac{1}{2\pi i}\int_{|s|=1}v(s)\,\frac{\dd s}{s}
	= \int_{0}^1 v(e^{2\pi i \vartheta})\,d\vartheta.
\end{equation}

\begin{lemma}\label{sel:annular-seed}
For every $r_0\in(0,1)$, there exists a holomorphic function
\[
 	H_0:\C\times\{|s|>r_0\}\longrightarrow\C
\]
such that
\[
 	H_0(1,s)=0,\qquad \CT_s e^{H_0(h,\cdotp)}=h\quad(h\in\C).
\]
\end{lemma}

\begin{proof}
The holomorphic map $w\mapsto w e^{-1/w}$ on $\C^*$ has a single-valued
inverse \(W\) near infinity. Indeed, in the reciprocal coordinate \(u=1/w\) it 
becomes \(u\mapsto u e^u\), which has derivative \(1\) at \(0\). 
Choose \(R>0\) so large that \(W(Rs)\) is
defined for every \(|s|>r_0\). The function
\[
 	H_0(h,s)=(h-1)W(Rs)
\]
is jointly holomorphic there and vanishes when \(h=1\).
Setting \(Rs=w e^{-1/w}\), we have 
\[
 	\frac{\dd s}{s}=\left(\frac1w+\frac1{w^2}\right)\dd w .
\]
Note that $W(Rs)=w$ and hence $H_0(h,s)=(h-1)w$. The contour 
\(W(R\partial\Delta)\), with the orientation induced from the positively 
oriented unit circle, has winding number one about zero
since $W(\zeta)=\zeta+O(1)$ as $\zeta\to\infty$. 
Cauchy's integral formula and its derivative yield
\[
\begin{aligned}
 	\CT_s e^{H_0(h,\cdotp)}
 	&= \frac1{2\pi i}\int_{|s|=1} e^{(h-1)w}\frac{\dd s}{s} \\
	&=  \frac1{2\pi i}\int_{w\in W(R\partial\Delta)}
     	  e^{(h-1)w}\left(\frac1w+\frac1{w^2}\right)\,\dd w
 	=1+(h-1)=h. 
\end{aligned} 
\]
This proves the lemma.
\end{proof}

Take \(r_0=1/4\). Let $H_0$ be as in Lemma \ref{sel:annular-seed}.
On the annulus \(\mathcal A=\{1/4<|s|<4\}\), the function 
\(\mathcal V(h,s)=e^{H_0(h,s)}\) is nowhere zero and satisfies 
\begin{equation}\label{eq:marthcalV}
	\mathcal V(1,s)=1,\qquad \CT_s\mathcal V(h,\cdot)=h. 
\end{equation}
For $\theta\in\C$ in the strip  
\[
	\mathcal S=\left\{ |\Ima{}\theta|<\tau:= \frac{\log4}{2\pi} \right\}, 
\]
we have \(e^{2\pi i\theta}\in \mathcal A\). Consider the jointly holomorphic 
function on $\C\times \mathcal S$ given by 
\begin{equation}\label{eq:mathcalW}
 	\mathcal W(h,\theta)=
 	\int_0^\theta\bigl(\mathcal V(h,e^{2\pi i\vartheta})-h\bigr)\,d\vartheta,
\end{equation}
where the integration is along the segment from $0$ to $\theta$. We have 
\begin{equation}\label{sel:primitive-identity}
 	\mathcal W(1,\theta)=0,\qquad
 	\partial_\theta\mathcal W(h,\theta)
       =\mathcal V(h,e^{2\pi i\theta})-h .
\end{equation}
Since $\partial_\theta\mathcal W$ is $1$-periodic in $\theta$, 
\(\mathcal W(h,\theta+1)-\mathcal W(h,\theta)\) is constant in
\(\theta\). At \(\theta=0\) we have
\[
	\mathcal W(h,1)-\mathcal W(h,0)=
	\int_0^1\bigl(\mathcal V(h,e^{2\pi i\vartheta})-h\bigr)\,d\vartheta
	= \CT_s\mathcal V(h,\cdotp)-h=0
\]
(see \eqref{sel:constant-term} and \eqref{eq:marthcalV}).
Thus \(\mathcal W\) is \(1\)-periodic in $\theta$.
Both \(\mathcal V(h,e^{2\pi i\theta})-h\) and
\(\mathcal W(h,\theta)\) vanish at \(h=1\), so their quotients
by \(h-1\) extend holomorphically there. By compactness on
\(\{|h-1|\le1/2\}\times[0,1]\) and periodicity,
there is a constant \(C_0\) such that for \(|h-1|\le1/2\) and
real \(\theta\),
\begin{equation}\label{flat:relative-selector}
 \begin{aligned}
 |\mathcal V(h,e^{2\pi i\theta})-h|&\le C_0|h-1|,\\
 |\mathcal W(h,\theta)|&\le C_0|h-1|,\qquad
 |\partial_h\mathcal W(h,\theta)|\le C_0.
 \end{aligned}
\end{equation}

\begin{proposition}\label{flat:c1}
Let $\mathcal H\subset\C^n$ be the hyperplane \eqref{eq:mathcalH}, 
and let \(f:U\to\C^n\) be a holomorphic immersion on an open
neighbourhood \(U\) of a nonempty compact convex set 
\(S\subset\mathcal H\). For every \(\varepsilon>0\), there is a holomorphic 
immersion \(G:\C^n\to\C^n\) with
\[
 	\|G-f\|_{C^1(S)}<\varepsilon .
\]
\end{proposition}

\begin{proof}
We use coordinates $z=(z_1,z')$ on $\C^n$
with $z'=(z_2,\ldots,z_n)$ and $\mathcal H=\{\Ima{}z_1=0\}$. 
Choose a compact convex thickening \(K=S+\overline B_{\C^n}(0,r_K)\)
inside \(U\), with radius \(r_K>0\). Fix also a compact real interval
\(I\subset\R_{\Rea{}z_1}\) and a closed polydisc \(B\subset\C^{n-1}_{z'}\) 
with \(S\subset\Int_{\mathcal H}(I\times B)\).
For each sufficiently small \(\eta>0\),
Theorem~\ref{thm:dir-approximation} 
gives an entire map \(A:\C^n\to\C^n\) with the matrix 
\(A_{z'}=[\partial_{z_2}A\;\cdots\;\partial_{z_{n}}A]\) of rank
\(n-1\) everywhere and
\begin{equation}\label{flat:leaf-approximation}
 	\|A-f\|_{C^2(K)}<\eta .
\end{equation}
For $z\in\C^n$ define the linear functional $\ell_{A,z}:\C^n\to\C$ by 
\[
	\ell_{A,z}(v)=\det(A_{z'}(z),v) \quad (v\in\C^n).
\]
Since $A_{z'}$ has rank $n-1$ everywhere, Cartan's Theorem~B
gives an entire map $N_0:\C^n\to\C^n$ with
$\ell_{A,z}(N_0(z))=1$ for every $z\in\C^n$.
Thus $[A_{z'}\;N_0]$ is a global holomorphic frame.
For sufficiently small $\eta$, the function
$\ell_{A,z}(f_{z_1}(z))$ is nowhere zero on $K$, and hence
on a convex open neighbourhood $V$ of $K$ contained in $U$.
In the frame $[A_{z'}\;N_0]$, we may therefore write
\[
  f_{z_1}=A_{z'}a+e^bN_0 \quad\text{on }V,
\]
where $a:V\to\C^{n-1}$ and $b:V\to\C$ are holomorphic.
By Oka--Weil approximation on a slightly larger compact
convex neighbourhood of $K$ in $V$ and Cauchy estimates,
we can approximate $a,b$ as closely as desired in $C^1(K)$
by polynomial maps $\widetilde a,\widetilde b$. The entire map
\[
	N=A_{z'}\widetilde a+e^{\widetilde b}N_0
\] 
then satisfies
\begin{equation}\label{flat:normal-approximation}
 	D_A(z) 
	= \det[A_{z'}(z) \; N(z)]\ne0\ \ \text{for }z\in \C^n,
	\qquad
 	\|N-f_{z_1}\|_{C^1(K)}<\eta .
\end{equation}
The last row \(\lambda\) of the inverse matrix \([A_{z'}\;N]^{-1}\) is the dual
covector for the transverse column:
\begin{equation}\label{eq:lambda}
 	\lambda A_{z'}=0,\qquad \lambda N=1,\qquad
 	\lambda v=\frac{\det(A_{z'},v)}{D_A}\quad(v\in\C^n).
\end{equation}
Thus the transverse coefficient of \(A_{z_1}\) and its error are
\begin{equation}\label{flat:transverse-coefficient}
 	c=\lambda A_{z_1},\qquad c-1=\lambda(A_{z_1}-N).
\end{equation}
On \(K\), the frame \([A_{z'}\;N]\) is \(C^1\)-close to the
invertible frame \([f_{z'}\;f_{z_1}]\). The inverse is uniformly
bounded, and differentiating the inverse identity bounds its
first derivatives. The product rule in
\eqref{flat:transverse-coefficient} therefore gives
\begin{equation}\label{flat:coefficient-bound}
\begin{split}
 	\|\lambda\|_{C^1(K)}+\|N\|_{C^1(K)} & \le C_f, \\ 
	 \|c-1\|_{C^1(K)}
 	&\le C_f\bigl(\|A-f\|_{C^2(K)}+\|N-f_{z_1}\|_{C^1(K)}\bigr)
\end{split}
\end{equation}
when both frame errors are below a threshold \(\rho>0\).
Here \(C_f,\rho\) depend only on \(f,K\).

We now introduce a periodic correction of $A$. 
At a positive integer frequency \(k\), the periodic function
\(\mathcal W\) \eqref{eq:mathcalW} gives the corrected map
\[ 
 	A_k(z)=A(z)+\frac1k N(z)\mathcal W(c(z),kz_1).
\] 
This map is holomorphic for \(|\Ima{}z_1|<\tau/k=\log4/(2\pi k)\). 
Identity \eqref{sel:primitive-identity} gives
\begin{equation}\label{flat:derivatives}
 \begin{split}
 	\dd A_k(z)={}&\dd A(z)+
 	N(z)\bigl(\mathcal V(c(z),e^{2\pi i kz_1})-c(z)\bigr)\,\dd z_1\\
 	&+\frac1k\bigl(\mathcal W(c(z),kz_1)\,\dd N(z) +
 	N(z)(\partial_h\mathcal W)(c(z),kz_1)\,\dd c(z)\bigr).
 \end{split}
\end{equation}
If \(\eta<\min\{\rho,1/(4C_f)\}\), then \(|c-1|<1/2\) on \(K\).
On \(S\), the relative bounds~\eqref{flat:relative-selector} give
\begin{equation}\label{flat:retained-error}
 	\|A_k-A\|_{C^1(S)}
 	\le C_1\left(\|c-1\|_{C^0(S)}
          +\frac1k\|c-1\|_{C^1(S)}\right).
\end{equation}
Indeed, differentiating the phase $kz_1$ cancels the factor $1/k$ only in the 
$\dd z_1$-term. On \(S\) this term is bounded by
\(C_0\|N\|_{C^0(S)}|c-1|\). The value correction and the remaining derivative 
terms have a factor $1/k$. The periodic primitive is bounded
by \(C_0|c-1|\) and its \(h\)-derivative by \(C_0\). Thus \(C_1\)
depends only on the fixed bounds, \(f\), and \(K\), uniformly over
the allowed \(A,N\) and all \(k\ge1\). Choose a number $\eta$ with 
\[
 	0<\eta<\min\left\{\rho,\frac1{4C_f},
             \frac{\varepsilon}{2(1+4C_1C_f)}\right\}
\]
and fix maps \(A,N\) satisfying conditions \eqref{flat:leaf-approximation} 
and \eqref{flat:normal-approximation} for this $\eta$.
Estimates \eqref{flat:coefficient-bound} and
\eqref{flat:retained-error} give, for every integer \(k\ge1\),
\begin{equation}\label{flat:uniform-first-order}
 	\|A_k-f\|_{C^1(S)} \le \eta+4C_1C_f\eta<\varepsilon/2 .
\end{equation}
Let $I$ and $B$ be the sets chosen at the beginning of the proof.
On the compact set \(I\times B\subset \mathcal H\) containing $S$, 
the coefficient \(c\) in \eqref{flat:transverse-coefficient} takes values in a 
compact subset of \(\C\). The phase \(kz_1\) is real and may be reduced 
modulo \(1\). Thus \(\mathcal V,\mathcal W,\partial_h\mathcal W\) in
\eqref{flat:derivatives} are bounded uniformly in \(k\)
on \(I\times B\). These bounds may depend on the maps $A$ and $N$.

Let $\lambda$ be given by \eqref{eq:lambda}.
With columns ordered as $(z_2,\ldots,z_{n},z_1)$, the last column
of the $O(1)$ part of $\dd A_k$ in \eqref{flat:derivatives} has 
$\lambda$-component
\begin{equation}\label{eq:lambda1}
 	\lambda\bigl(A_{z_1}+N(\mathcal V(c,e^{2\pi i kz_1})-c)\bigr)
	 =c+\bigl(\mathcal V(c,e^{2\pi i kz_1}) - c\bigr) 
	 =\mathcal V(c,e^{2\pi i kz_1}) .
\end{equation}
The other columns of that part are \(A_{z'}\), so multilinearity gives
\begin{equation}\label{flat:rank-estimate}
	 \det\bigl((A_k)_{z'},(A_k)_{z_1}\bigr)
 	=D_A(z)\mathcal V(c(z),e^{2\pi i kz_1})+E_k(z),
 	\qquad \sup_{I\times B}|E_k|\le C/k .
\end{equation}
Each determinant contributing to \(E_k\) uses at least one
column from the \(1/k\) term in \eqref{flat:derivatives}, with
all column entries bounded on \(I\times B\).
Since \(D_A\) and \(\mathcal V\) are nowhere zero, we obtain
\begin{equation}\label{flat:mu}
 	\mu=\min_{\substack{z\in I\times B\\|\zeta|=1}}
           |D_A(z)\mathcal V(c(z),\zeta)|>0.
\end{equation}
Moving the \(z_1\)-column to the front multiplies the determinant
in~\eqref{flat:rank-estimate} by \((-1)^{n-1}\) and gives the
standard Jacobian determinant. From \eqref{flat:rank-estimate}
and \eqref{flat:mu} it follows that \(A_k\) is immersive on
\(I\times B\) for every integer \(k>C/\mu\).
Fix such a number $k$. By compactness, full rank persists on
a neighbourhood of \(I\times B\) within $\{|\Ima z_1|<\tau/k\}$. For a 
sufficiently small radius \(0<\delta<\tau/k\),
\(A_k\) is an immersion on \(T_\delta\times\Int{}B\), where 
\[
 	T_\delta=\{z_1\in\C:\operatorname{dist}(z_1,I)<\delta\}.
\]
Indeed, every point of this product is within \(\delta\) of
\(I\times B\), which has a positive distance to the complement
of the full-rank neighbourhood.
The domain $T_\delta$ is convex, and $\Int B$ is a product of open discs.
Since $S$ is compactly contained in this product, applying the $C^1$
case of Corollary~\ref{prod:product-approx} with a sufficiently small
ambient tolerance yields an entire immersion $G$ satisfying
$\|G-A_k\|_{C^1(S)}<\varepsilon/2$. By \eqref{flat:uniform-first-order} and the triangle inequality, $\|G-f\|_{C^1(S)}<\varepsilon$.
\end{proof}

%
%
\section{Inverse approximation near real faces}
\label{sec:inverse}

To glue immersions across a real face $S$ contained in a hyperplane
$\mathcal H\subset \C^n$ as in the previous section, 
we need approximation by global immersions
on an open complex neighbourhood. Starting from the \(C^1\) approximation 
in Section~\ref{sec:real-approximation}, we fix an entire immersion and
its source transition. Polynomial approximation on hypersurface graphs
gives polynomial convexity of the face images along the transition
isotopy, allowing the inverse transition to be approximated by
automorphisms. Precomposition then gives entire immersions converging
to the original map on a neighbourhood of the deformed
face in $\C^n$. We now explain the details. 

The notion of the polynomial hull of a compact set \(K\subset\C^n\) 
was recalled in Subsect.\ \ref{ss:mainresults}.

\begin{lemma}
\label{inv:hull}
Suppose that \(K\subset\C^n\) is compact and polynomially convex and that
\(\gamma\) is an injective holomorphic immersion on a neighbourhood of \(K\).  
If polynomial maps \(P_j:\C^n\to\C^n\) converge uniformly to 
\(\gamma^{-1}\) on \(L=\gamma(K)\), then \(L\) is polynomially convex.
\end{lemma}

\begin{proof}
We may assume \(K\ne\varnothing\), since otherwise \(L\) is empty and
hence polynomially convex. 
For each coordinate of \(P_j-P_\ell\), the supremum norm on \(\widehat L\) 
equals that on \(L\). Thus $\{P_j\}$ is uniformly Cauchy on \(\widehat L\)
and has a limit \(P\) extending \(\gamma^{-1}\). For every polynomial
\(Q\), the hull inequality and uniform convergence give
\[
	\sup_{P(\widehat L)} |Q| = 
	 \sup_{\widehat L}|Q\circ P|=\lim_{j\to\infty}\sup_{\widehat L}|Q\circ P_j|
          =\lim_{j\to\infty}\sup_{L}|Q\circ P_j|
          =\sup_K|Q|.
\]
Hence \(P(\widehat L)\subset\widehat K=K\). Since $K=\widehat K$, 
the Oka--Weil approximation~\cite[Corollary 5.2.9]{Hormander1990} 
gives polynomial maps \(Q_m\) converging uniformly to \(\gamma\)
on \(K\). For each \(m\) and \(j\), the supremum norm on \(\widehat L\) of each
coordinate of \(Q_m\circ P_j-\Id\) equals that on \(L\). Letting
\(j\to\infty\) and then \(m\to\infty\) gives the same equality for
each coordinate of \(\gamma\circ P-\Id\), which vanishes on \(L\).
Thus \(\gamma\circ P=\Id_{\widehat L}\) and 
\(\widehat L\subset\gamma(K)=L\).
\end{proof}

Write \(z_1=x+iy\) in the coordinates of
Section~\ref{sec:real-approximation}. The orthogonal projection
\(\pi:\C^n\to \mathcal H\) onto the real hyperplane \(\mathcal H=\{y=0\}\) is
\begin{equation}\label{eq:pi}
 	\pi(x+iy,z')=(x,z').
\end{equation}

The following lemma gives polynomial approximation of ambient
holomorphic functions on compact subsets of a graph over a convex
base. Its proof in Appendix~\ref{app:graph-approximation} uses the
Gaussian--Laplace kernel construction of Boggess, Dwilewicz, and
Jupiter~\cite{BDJ2008}.

\begin{lemma}
\label{inv:levi-flat-approximation}
For a $C^2$ function $h:\Omega\to\R$ on a nonempty convex open set
$\Omega\subset \mathcal H=\R\times\C^{n-1}$, $n\ge2$, let
\[
 	M_h=\{(x+ih(x,z'),z'):(x,z')\in\Omega\} \subset\C^n
\]
be its graph. If \(a\) is a holomorphic function on a neighbourhood of $M_h$, 
then for every compact set $L\subset M_h$, \(a|_L\) can be approximated 
uniformly by holomorphic polynomials. 
\end{lemma}

We now apply Lemma~\ref{inv:levi-flat-approximation} to prove
polynomial convexity of the images of a compact convex real face
under small holomorphic deformations.

\begin{proposition}
\label{inv:face-convexity}
If \(n\ge2\) and \(\mathcal F,S\) are compact convex subsets of 
\(\mathcal H=\R\times\C^{n-1}\) with nonempty relative interiors satisfying
$\mathcal F\subset\Int_{\mathcal H} S$, 
then there is a \(\delta>0\) 
such that every holomorphic map \(\gamma\) from a neighbourhood 
of \(S\) to $\C^n$ satisfying
$
 	\|\gamma-\Id\|_{C^1(S)}<\delta
$ 
has the following properties:
\begin{enumerate}
\item The maps \(\gamma_t=\Id+t(\gamma-\Id)\), \(0\leq t\leq1\),
are holomorphic embeddings on a common neighbourhood of \(S\)
in $\C^n$.
\item The set \(\gamma_t(\mathcal F)\) is polynomially convex for
every \(0\leq t\leq1\).
\end{enumerate}
\end{proposition}

\begin{proof}
\textup{(i)} 
For \(\delta\) small enough, \(\|\dd\gamma-I\|_S<1/2\) in complex operator norm. 
For this \(\gamma\), choose a radius \(r_\gamma>0\) so that the convex
complex thickening \(U=S+B(0,r_\gamma)\) lies relatively
compactly in the domain of $\gamma$ and the same bound holds on \(U\).
We use this \(U\) for every \(t\). Integration on segments
in \(U\) gives, for \(z,w\in U\) and \(0\le t\le1\),
\[
 	|\gamma_t(z)-\gamma_t(w)|
 	\ge (1-t\|\dd\gamma-I\|_U)|z-w|\ge\tfrac12|z-w|.
\]
The same derivative bound makes \(\dd\gamma_t\) invertible on \(U\).

\textup{(ii)} To express the deformed face \(\gamma_t(\mathcal F)\)
as part of a graph over \(\mathcal H\), use the projected map
$T_t$ on the neighbourhood $U\cap\mathcal H$ of $S$ in $\mathcal H$:
\[
 	T_t=\pi\circ\gamma_t|_{\mathcal H}
   	  =\Id_{\mathcal H}+t\pi(\gamma-\Id)|_{\mathcal H}.
\]
Here, $\pi$ is given by \eqref{eq:pi}.
To apply Lemma~\ref{inv:levi-flat-approximation}, we seek a 
convex open set \(\Omega\subset\mathcal H\) with
\[
 	T_t(\mathcal F)\subset\Omega\subset T_t(\Int_{\mathcal H}S)
 	\qquad(0\le t\le1).
\]
Since \(\pi\) is the orthogonal projection, the derivative of
\(T_t-\Id_{\mathcal H}\) has norm at most
\(t\|\dd\gamma-I\|_S<1/2\) on \(S\). Convexity gives
\begin{equation}
 	|T_t(p)-T_t(q)|\ge\tfrac12|p-q|
 	\quad (p,q\in S,\quad 0\le t\le1).
 	\label{inv:projected-injectivity}
\end{equation}
The bound \(\|\dd T_t-I\|<1/2\) also gives invertibility of
the real derivative. Together with \eqref{inv:projected-injectivity},
this makes \(T_t\) a real-analytic diffeomorphism from
\(\Int_{\mathcal H}S\) onto its image in $\mathcal H$.

Compact containment \(\mathcal F\subset\Int_{\mathcal H}S\) gives
a positive distance to the complement:
\[
 a=\operatorname{dist}\bigl(\mathcal F,\mathcal H
                              \setminus\Int_{\mathcal H}S\bigr)>0 .
\]
Choose the convex open base
\[
 	\Omega=\{u\in\mathcal H:\operatorname{dist}(u,\mathcal F)<a/3\}.
\]
If \(\delta<a/12\), then \(T_t(\mathcal F)\subset\Omega\).
Choose $p\in\mathcal F$ with $\|u-p\|<a/3$. Since 
\[ 
	\dist\bigl(p,\mathcal H\setminus\Int_{\mathcal H}S\bigr)\ge a, 
\] 
the triangle inequality gives 
\[ 
	\dist\bigl(u,\mathcal H\setminus\Int_{\mathcal H}S\bigr)
	 >a-\frac a3=\frac{2a}{3}. 
\] 
This show that the closed real ball 
$\overline B_{\mathcal H}(u,a/3)\subset \mathcal H$
of radius \(a/3\) centred at \(u\) is contained in \(\Int_{\mathcal H}S\).
If $\delta<a/12$, then $\|T_t(p)-p\|<a/12$ throughout $S$. The map 
\[ 
	p\longmapsto u-(T_t(p)-p) 
\] 
therefore maps the ball $\overline B_{\mathcal H}(u,a/3)$ into itself. Moreover, 
$\|I-\dd T_t\|<1/2$ there, so this map is a contraction. Its unique fixed point 
$p$ satisfies $T_t(p)=u$, and hence 
\[ 
	\Omega\subset T_t(\Int_{\mathcal H}S)\quad (t\in[0,1]).
\] 
Over \(\Omega\), the resulting graph is
\[
	 \mathcal G_t=\gamma_t\bigl(T_t^{-1}(\Omega)\bigr),
\]
where $T_t^{-1}$ is taken on \(\Int_{\mathcal H}S\).
Its height function on $\Omega$ is 
$u\mapsto\Ima[(\gamma_t(T_t^{-1}(u)))_1]$. The graph contains
\(\gamma_t(\mathcal F)\) since \(T_t(\mathcal F)\subset\Omega\).
Fix \(t\in[0,1]\). The inclusion
\(T_t^{-1}(\Omega)\subset\Int_{\mathcal H}S\subset U\)
shows that \(\mathcal G_t \subset \gamma_t(U)\). 
Applying Lemma~\ref{inv:levi-flat-approximation} to each 
component of $\gamma_t^{-1}$ on $\mathcal G_t$
gives polynomial maps \(P_{\nu,t}:\C^n\to\C^n\) such that
$
 	\lim_{\nu\to\infty} 
	\|P_{\nu,t}-\gamma_t^{-1}\|_{C^0(\gamma_t(\mathcal F))}=0.
$
Since \(\mathcal F\) is convex, 
Lemma~\ref{inv:hull} gives polynomial convexity of
\(\gamma_t(\mathcal F)\). 
\end{proof}

\begin{corollary}
\label{inv:inverse-approximation}
In the setting of Proposition~\ref{inv:face-convexity}, for every holomorphic
map $\gamma$ on a neighbourhood of $S$ satisfying 
$\|\gamma-\Id\|_{C^1(S)}<\delta$, there exist an open neighbourhood 
\(V\subset\C^n\) of \(\gamma(\mathcal F)\) 
and a sequence of holomorphic automorphisms
\(\Psi_\nu:\C^n\to\C^n\) such that
\[
 	\Psi_\nu\longrightarrow\gamma^{-1}
 	\quad\text{locally uniformly on $V$ as $\nu\to\infty$}.
\]
The derivatives of \(\Psi_\nu\) of every finite order
converge to the corresponding derivatives of \(\gamma^{-1}\),
uniformly on compact subsets of \(V\).
\end{corollary}

\begin{proof}
Let \(U\) be the common embedding neighbourhood from
Proposition~\ref{inv:face-convexity}(i). 
Set \(\gamma_t=\Id+t(\gamma-\Id)\) for \(0\leq t\leq1\). 
On \(\gamma(U)\), the smooth isotopy of holomorphic embeddings
\[
 	\tau_t=\gamma_{1-t}\circ\gamma^{-1},\qquad 0\le t\le1,
\]
starts at the identity, ends at \(\gamma^{-1}\), and carries
\(\gamma(\mathcal F)\) onto \(\gamma_{1-t}(\mathcal F)\).
The compact set $\gamma(\mathcal F)$ and all its images
$\tau_t(\gamma(\mathcal F))=\gamma_{1-t}(\mathcal F)$ are
polynomially convex by Proposition~\ref{inv:face-convexity}\textup{(ii)}.
The conclusion now follows from the implication 
\(\textup{(a)}\Rightarrow\textup{(b)}\) in
\cite[Theorem 2.1]{ForstnericRosay1993}.
\end{proof}

\begin{proposition}
\label{inv:trace-improvement}
(Notation as above.) Let \(\mathcal F,S\subset\mathcal H\) be compact
convex sets with nonempty relative interiors and
\(\mathcal F\subset\Int_{\mathcal H}S\).
Given a holomorphic immersion $f:U_f\to\C^n$ on a neighbourhood 
of $S$, there exist constants $\delta_f,C_{f}>0$ such that, for every 
entire immersion $G$ with $\|G-f\|_{C^1(S)}<\delta_f$, there is 
a neighbourhood $U_\gamma$ of $S$ and a holomorphic map
$\gamma:U_\gamma\to U_f$ satisfying
\begin{equation}\label{eq:gamma}
 	G=f\circ\gamma\quad\text{on }U_\gamma,
	\qquad
 	\|\gamma-\Id\|_{C^1(S)}\le C_{f}\|G-f\|_{C^1(S)}.
\end{equation}
For these $G$ and $\gamma$, there exist a neighbourhood 
\(V\subset U_f\) of $\Gamma=\gamma(\mathcal F)$ and holomorphic 
automorphisms \(\Psi_\nu\) of \(\C^n\) such that the entire immersions
$
 	G\circ\Psi_\nu:\C^n\to\C^n
$
converge locally uniformly to \(f\) on \(V\).
In particular, for every nonnegative integer \(m\) and every
\(\eps>0\) there is $\nu$ such that 
\[
	\|G\circ\Psi_\nu -f\|_{C^m(\Gamma)}<\eps.
\]
\end{proposition}

\begin{proof}
The first claim leading to \eqref{eq:gamma} follows from 
Lemma~\ref{prelim:transition}\textup{(i), (ii)}.
Decrease $\delta_f>0$ so that $C_f\delta_f$ is below
the threshold in Proposition~\ref{inv:face-convexity}.
By that proposition, after shrinking $U_\gamma$ around $S$, we may 
assume that $\gamma:U_\gamma\to\gamma(U_\gamma)$ is a biholomorphism.
Fix $G$ and $\gamma$, and set $\Gamma=\gamma(\mathcal F)$.
By Corollary~\ref{inv:inverse-approximation},
there are an open neighbourhood $V_0$ of $\Gamma$
and holomorphic automorphisms $\Psi_\nu:\C^n\to\C^n$ such that
$\Psi_\nu\to\gamma^{-1}$ locally uniformly on $V_0$. The set 
\[
    	V=V_0\cap\gamma(U_\gamma),
\]
is an open neighbourhood $V$ of $\Gamma$
on which $\gamma^{-1}$ is defined and satisfies
$\gamma^{-1}(V)\subset U_\gamma$. The first formula in \eqref{eq:gamma}
implies $G\circ\gamma^{-1}=f\circ\gamma\circ\gamma^{-1}=f$ on $V$.
The compositions
\[
    H_\nu=G\circ\Psi_\nu:\C^n\longrightarrow\C^n
\]
are entire holomorphic immersions.
The convergence of $\Psi_\nu$ to $\gamma^{-1}$
locally uniformly on $V$ implies that
$H_\nu \to G\circ\gamma^{-1}=f$ locally uniformly on $V$.
Cauchy estimates give convergence of all
finite-order derivatives uniformly on $\Gamma$.
\end{proof}

%
%
%
%
\section{Approximation of immersions on convex sets}
\label{sec:convex}

In this section, we prove Theorem~\ref{thm:cap}.
We enclose the given compact convex set in a polytope and remove
its halfspace constraints one at a time until we reach a polydisc.
For each cut, the source transition deforms the separating real face,
and Section~\ref{sec:inverse} gives entire immersions converging to
the given map on a fixed neighbourhood of the deformed face.
The overlap can thus be fixed before choosing the approximation used
in splitting and gluing. Polydisc approximation from 
Section~\ref{sec:products} then completes the proof of Theorem~\ref{thm:cap}.

We now explain the details of this scheme.

\begin{lemma}
\label{conv:geometry}
Let \(C_1\subset\C^n\) be a compact convex set with nonempty interior,
and let $\ell:\C^n\to\R$ be a nonconstant real affine functional.
Choose a number $a$ satisfying 
\[
 	\min_{C_1}\ell<a<\max_{C_1}\ell 
\]
and set 
\[
	 C_0=C_1\cap\{\ell\le a\}.
\]
Then, for every open neighbourhood \(U\) of \(C_0\), there exist affine unitary
coordinates \(z=(x+iy,z')\), a compact convex neighbourhood \(K\)
of \(C_1\), gap and slab-width parameters \(g>b>0\), and compact
convex sets \(S_0,S_1,S_2\subset\mathcal H=\{y=0\}\) such that
\begin{enumerate}
 \item \(C_1\subset\Int K\) and \(C_0\subset\{y\leq-g\}\);
 \item \(K\cap\{y\leq3b\}\Subset U\);
 \item \(S_0\subset\Int_{\mathcal H} S_1\), \(S_1\subset\Int_{\mathcal H}S_2\),
       \(S_2\Subset \mathcal H\cap U\), and the projection of \(K\cap\{|y|\leq2b\}\) 
        to \(\mathcal H\) lies in \(\Int_{\mathcal H} S_0\).
\end{enumerate}
\end{lemma}

\begin{proof}

The compact set \(C_1\setminus U\) is disjoint from
\(\{\ell\le a\}\), so there is a positive increment \(\delta\)
of the cutting level with
\begin{equation}
 C_1\cap\{\ell\leq a+3\delta\}\Subset U,
 \qquad a+3\delta<\max_{C_1}\ell.
 \label{conv:old-collar}
\end{equation}
Choose an enlargement radius \(\varepsilon>0\) small enough that
\[
 K=C_1+\overline B(0,\varepsilon),\qquad C_1\subset\Int K,\qquad
 K\cap\{\ell\leq a+2\delta\}\Subset U.
\]
For \(z\in K\cap\{\ell\le a+2\delta\}\), take a nearest point
\(x\in C_1\), so \(|x-z|\le\varepsilon\).
If \(\|\dd\ell\|\varepsilon<\delta\), then
\(\ell(x)\le\ell(z)+\|\dd\ell\|\varepsilon<a+3\delta\).
Thus \(x\) lies in the cap in~\eqref{conv:old-collar}.
If \(\varepsilon\) is also smaller than the distance from this cap
to \(\C^n\setminus U\), then \(z\in U\).

Use affine unitary coordinates on $\C^n$ in which the normal coordinate
\(y\) vanishes on the hyperplane \(\{\ell=a+\delta\}\). 
Let \(g\) be its distance from the original hyperplane \(\{\ell=a\}\):
\[
  	y=\frac{\ell-(a+\delta)}{\|\dd\ell\|},\qquad
 	g=\frac{\delta}{\|\dd\ell\|}.
\]
Then \(C_0\subset\{y\le-g\}\) and \(K\cap\{y\le g\}\Subset U\).
Choose a slab-width parameter \(0<b<g/3\) so small that the
\(2b\)-neighbourhood of this fixed cap lies in \(U\).
The slab \(K\cap\{|y|\le2b\}\) lies in the cap
\(K\cap\{y\le g\}\), since \(2b<g\). The orthogonal projection onto $\mathcal H$ moves points of the slab by at most \(2b\), giving a compact convex image in
\(\mathcal H\cap U\).
Successive small closed-ball thickenings in \(\mathcal H\)
give the nested compact sets \(S_0,S_1,S_2\) in (iii).
\end{proof}

The following proposition provides the crucial ingredient of the proof.

\begin{proposition}
\label{conv:halfspace}
Under the hypotheses of Lemma~\ref{conv:geometry}, let \(f\)
be a holomorphic immersion on an open neighbourhood
of \(C_0\). For every \(\eps>0\), there is a holomorphic immersion
\(F\) on a neighbourhood of \(C_1\) satisfying
\[
 	\sup_{C_0}|F-f|<\eps.
\]
\end{proposition}

\begin{proof}
If \(n=1\), the compact convex set \(C_0\) is polynomially convex,
and the noncritical approximation theorem of
Forstneri\v{c}~\cite[Theorem~3.1]{Forstneric2003} gives the
required entire immersion. 

Assume now \(n\ge2\) and let \(U\) be an open neighbourhood of \(C_0\) 
on which \(f\) is a holomorphic immersion. 
Apply Lemma~\ref{conv:geometry} to fix the affine unitary coordinates
$z=(x+iy,z')$, the compact convex set $K$, the parameters $g>b>0$,
and the sets $S_0,S_1,S_2\subset\mathcal H$. The affine unitary
source coordinates preserve the uniform error and the immersion property.
For \((\mathcal F,S)=(S_1,S_2)\), Proposition~\ref{inv:trace-improvement}
gives constants \(\delta,C_{f}>0\), and for each entire immersion 
\(G:\C^n\to\C^n\) with \(\|G-f\|_{C^1(S_2)}<\delta\) 
a holomorphic transition \(\gamma\) near \(S_2\) with
\begin{equation}
 	f\circ\gamma=G,\qquad
 	\|\gamma-\Id\|_{C^1(S_2)} \le C_{f}\|G-f\|_{C^1(S_2)}.
 	\label{conv:first-transition}
\end{equation}
Choosing \(\delta>0\) small enough, \eqref{conv:first-transition} gives
\[
 	\sup_{S_2}|\gamma-\Id|<\min\{b/4,\,
 	\operatorname{dist}(S_0,\mathcal H\setminus\Int_{\mathcal H}S_1)\}.
\]
Compact containment \(S_0\Subset\Int_{\mathcal H}S_1\) makes this
distance positive; the bound permits inversion of the projection over \(S_0\).
Choose \(G\) within this tolerance by Proposition~\ref{flat:c1}
and fix \(G\) and \(\gamma\). Proposition~\ref{inv:trace-improvement}
gives a neighbourhood \(V_0\Subset U\) of \(\Gamma=\gamma(S_1)\)
and holomorphic automorphisms \(\Psi_\nu\) of \(\C^n\) such that the
entire immersions $H_\nu=G\circ\Psi_\nu:\C^n\to\C^n$ converge locally 
uniformly to \(f\) on \(V_0\). 

Apply the proof of Proposition~\ref{inv:face-convexity}(ii)
at \(t=1\) with \((\mathcal F,S)=(S_1,S_2)\). 
Let $\pi$ denote the projection \eqref{eq:pi}.
The real-analytic diffeomorphism \(T=\pi\circ\gamma|_{\mathcal H}\) maps
\(\Int_{\mathcal H}S_2\) onto an open set containing \(S_1\).
For \(p\in S_0\), let \(q=T^{-1}(p)\in\Int_{\mathcal H}S_2\). Then
\[
	 |q-p|=|q-T(q)|\le\sup_{S_2}|\gamma-\Id|
	 <\operatorname{dist}(S_0,\mathcal H\setminus\Int_{\mathcal H}S_1).
\]
Thus \(q\in\Int_{\mathcal H}S_1\), and \(S_0\) lies in the open set
\(T(\Int_{\mathcal H}S_1)\). Over this open set the deformed face has height function $\varphi_0$, given by
\[
 	\varphi_0(p)=\Ima\bigl[(\gamma(T^{-1}(p)))_1\bigr],
 	\qquad p=(x,z') .
\]
Multiply $\varphi_0$ by a smooth cutoff taking values
in \([0,1]\), equal to one near \(S_0\) and compactly supported
in \(T(\Int_{\mathcal H}S_1)\). Extend by zero to a smooth height
function \(\varphi\) on \(\mathcal H\).

For $p\in T(\Int_{\mathcal H}S_1)$, one has $T^{-1}(p)\in\mathcal H$ and hence
\(|\varphi_0(p)|\le|\gamma(T^{-1}(p))-T^{-1}(p)|\).
The cutoff takes values in \([0,1]\), giving
\begin{equation}
 \sup_{\mathcal H}|\varphi|\le\sup_{S_2}|\gamma-\Id|<b/4 .
 \label{conv:graph-height}
\end{equation}
The level function 
\[ 
	u(z)=u(x+iy,z')=y-\varphi(\pi(z))
\] 
measures signed vertical displacement
from the extended graph, positive above it. The set 
\[
	 S_\Gamma=\{(x+i\varphi(p),z'):p=(x,z')\in S_0\}
\]
is the part of the actual graph over \(S_0\). The cutoff equals one there, so
\begin{equation}
 	S_\Gamma\subset\gamma(\Int_{\mathcal H} S_1)
	 \subset\gamma(S_1)\Subset U .
 	\label{conv:actual-graph}
\end{equation}
On \(\Sigma=K\cap\{u=0\}\), the height bound
\eqref{conv:graph-height} gives \(|y|<b/4\).
Lemma~\ref{conv:geometry}(iii) then places \(\pi(\Sigma)\) in
\(\Int_{\mathcal H}S_0\), so \(\Sigma\subset S_\Gamma\subset V_0\).

Choose an open neighbourhood \(V\Subset V_0\) of \(\Sigma\).
Since \(|u|>0\) on \(K\setminus V\), compactness gives
a collar half-width \(0<w<b\) with
\[
 	K\cap\{|u|\le2w\}\subset V .
\]
For fixed levels \(0<\delta_1<\delta_2<w\), set
\begin{equation}
	 K_A=K\cap\{u\le\delta_2\},\qquad
	 K_B=K\cap\{u\ge\delta_1\}.
 	\label{conv:compact-pair}
\end{equation}
Figure~\ref{fig:source-pair} shows the cut and the collar.

\begin{figure}[!htbp]
\centering
\resizebox{.72\linewidth}{!}{%
\begin{tikzpicture}[
  x=1cm,y=1cm,
  font=\fontsize{9.5}{11.5}\selectfont,
  line cap=round,line join=round,
  >={Stealth[length=1.4mm,width=1.0mm]},
  declare function={phi(\x)=0;},
  levelone/.style={pairorange,line width=.75pt,dash pattern=on 3.1pt off 1.8pt},
  leveltwo/.style={pairblue,line width=.85pt,densely dotted},
  collar/.style={pairteal!85,line width=.7pt,dash pattern=on 5pt off 2.8pt},
  leader/.style={line width=.45pt,->},
  level leader/.style={leader,shorten >=2.3pt},
  small/.style={font=\fontsize{8.8}{10.5}\selectfont}
]
\definecolor{pairblue}{RGB}{32,81,135}
\definecolor{pairorange}{RGB}{177,78,14}
\definecolor{pairpurple}{RGB}{112,61,133}
\definecolor{pairteal}{RGB}{0,115,105}
\definecolor{pairsigma}{RGB}{156,45,65}
\path[use as bounding box] (-4.6,-3.95) rectangle (4.65,3.70);

\path[fill=pairteal!8]
  plot[domain=-3.85:3.85,samples=90] (\x,{phi(\x)+1.22})
  .. controls (4.08,.92) and (4.08,-.73) .. (3.85,{phi(3.85)-.92})
  -- plot[domain=3.85:-3.85,samples=90] (\x,{phi(\x)-.92})
  .. controls (-4.08,-.76) and (-4.08,.91) .. (-3.85,{phi(-3.85)+1.22})
  -- cycle;

\begin{scope}
  \clip (0,0) ellipse[x radius=3.6,y radius=2.25];
  \fill[pairblue!11] (-4,-2.5) rectangle (4,2.5);
  \path[fill=pairorange!14]
    plot[domain=-4:4,samples=100] (\x,{phi(\x)+.32})
    -- (4,2.5) -- (-4,2.5) -- cycle;
  \path[fill=pairpurple!24]
    plot[domain=-4:4,samples=100] (\x,{phi(\x)+.78})
    -- plot[domain=4:-4,samples=100] (\x,{phi(\x)+.32})
    -- cycle;
\end{scope}

\draw[collar]
  plot[domain=-3.85:3.85,samples=90] (\x,{phi(\x)+1.22})
  .. controls (4.08,.92) and (4.08,-.73) .. (3.85,{phi(3.85)-.92})
  -- plot[domain=3.85:-3.85,samples=90] (\x,{phi(\x)-.92})
  .. controls (-4.08,-.76) and (-4.08,.91) .. (-3.85,{phi(-3.85)+1.22})
  -- cycle;

\begin{scope}
  \clip (0,0) ellipse[x radius=3.6,y radius=2.25];
  \draw[levelone] plot[domain=-4:4,samples=100] (\x,{phi(\x)+.32});
  \draw[leveltwo] plot[domain=-4:4,samples=100] (\x,{phi(\x)+.78});
  \draw[pairsigma,line width=.95pt]
    plot[domain=-4:4,samples=100] (\x,{phi(\x)});
\end{scope}
\draw[black!90,line width=.85pt] (0,0) ellipse[x radius=3.6,y radius=2.25];

\pgfmathsetmacro{\oldangle}{asin(-1.35/1.95)}
\pgfmathsetmacro{\oldx}{3.2*cos(\oldangle)}
\path[fill=pairblue!27,draw=pairblue,line width=.7pt]
  (-\oldx,-1.35) -- (\oldx,-1.35)
  arc[start angle=\oldangle,end angle={-180-\oldangle},x radius=3.2,y radius=1.95]
  -- cycle;

\node[anchor=west,small] at (-4.40,3.36)
  {Real schematic slice $(p,y)$};
\node at (0,2.72)
  {$K=\textcolor{pairblue}{K_A}\cup\textcolor{pairorange}{K_B}\quad\text{(convex)}$};

\pgfmathsetmacro{\levelleaderslope}{tan(50)}
\node[pairteal] at (-3.40,2.70) {$V\cap\text{slice}$};
\draw[level leader,pairteal] (-3.40,2.48)
  -- (-4.06,{phi(-3.52)+1.22+.54*\levelleaderslope})
  -- (-3.52,{phi(-3.52)+1.22});

\node[pairblue] at (3.27,2.70) {$u=\delta_2$};
\draw[level leader,pairblue] (3.27,2.48)
  -- (3.88,{phi(2.92)+.78+.96*\levelleaderslope})
  -- (2.92,{phi(2.92)+.78});

\node[pairsigma] at (-3.25,-2.67) {$\Sigma:\ u=0$};
\draw[level leader,pairsigma] (-3.25,-2.43) -- (-4.24,-2.43)
  -- (-4.24,{phi(-2.95)-1.29*\levelleaderslope})
  -- (-2.95,{phi(-2.95)});

\node[pairblue] at (0,-2.64) {$C_0$};
\draw[leader,pairblue] (0,-2.43) -- (0,-1.95);

\node[pairorange] at (3.27,-2.67) {$u=\delta_1$};
\draw[level leader,pairorange] (3.27,-2.43) -- (4.24,-2.43)
  -- (4.24,{phi(3.15)+.32+1.09*\levelleaderslope})
  -- (3.15,{phi(3.15)+.32});

\draw[->,black!65,line width=.55pt] (-3.88,-3.60) -- (-2.95,-3.60)
  node[right,inner sep=2pt] {$p$};
\draw[->,black!65,line width=.55pt] (-3.88,-3.60) -- (-3.88,-3.17)
  node[above,inner sep=2pt] {$y$};

\node[pairblue] at (0,-.68) {$K_A$ with $f$};
\node[pairorange] at (0,1.70) {$K_B$ with $H_\nu$};
\node[pairpurple,small] at (0,.55) {$K_A\cap K_B$};
\end{tikzpicture}%
}
\caption{Schematic real two-dimensional slice of the source pair in
Proposition~\ref{conv:halfspace} for \(n\ge2\), with the level sets of $u$ drawn as horizontal lines. The overlap
$K_A\cap K_B$ (purple) lies in the slice of the fixed complex collar
$V\Subset V_0$ (teal).
The line \(\Sigma=K\cap\{u=0\}\) lies in \(S_\Gamma\).}
\label{fig:source-pair}
\end{figure}
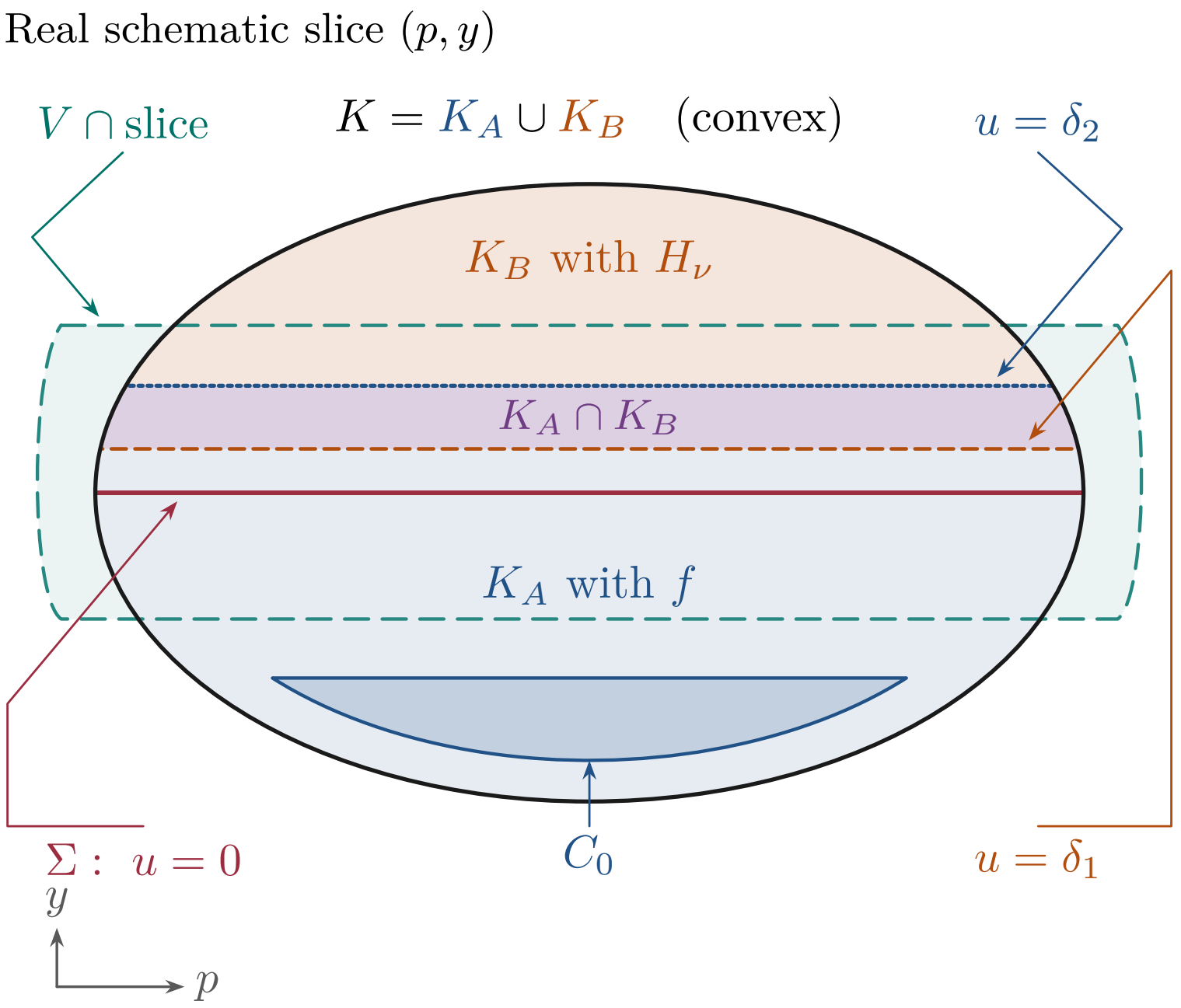

The union \(K\) is convex, hence a Stein compact, and
\(K_A\cap K_B\subset V\). The closures of
\(K_A\setminus K_B\) and \(K_B\setminus K_A\) are separated
by the levels \(\delta_1,\delta_2\). Moreover,
\[
	 y<\frac{5b}{4}<3b\quad\text{on }K_A, 
	 \qquad u\le -g+\frac b4<-\frac g2\quad\text{on }C_0 .
\]
Hence \(K_A\Subset U\) by Lemma~\ref{conv:geometry}(ii), and
\(C_0\) lies in \(K_A\) away from \(K_B\), since \(u<0\) on \(C_0\).
If \(K_B\) is empty, \(C_1\subset K=K_A\Subset U\), so
\(f\) itself gives the extension. Otherwise fix
an open neighbourhood \(W_1\Subset V\) of \(K_A\cap K_B\).

With the cut and overlap fixed, choose an open neighbourhood
\(W_2\) of \(\overline W_1\) with \(W_2\Subset V\).
As \(H_\nu\to f\) uniformly on \(\overline W_2\), the
parametrized local inverse \(B\) from Lemma~\ref{prelim:transition}
gives, for large $\nu$, a holomorphic transition map near $\overline W_2$:
\[
 \eta_\nu(z)=B(z,H_\nu(z)-f(z)),\qquad f\circ\eta_\nu=H_\nu .
\]
By Lemma~\ref{prelim:transition}\textup{(iii)}, the restriction
\(\eta_\nu|_{W_1}\) is an embedding. The displacement estimate gives
\(\eta_\nu\to\Id\) uniformly there.

Following Forstneri\v{c}'s method of gluing by changes of source
coordinates~\cite[\S\S5--6]{Forstneric2003}, apply his compositional
splitting theorem~\cite[Theorem~9.7.1]{Forstneric2017} to the
ordered pair \((K_B,K_A)\) and overlap \(W_1\).
The embeddings \(\beta_\nu\) near \(K_B\) and \(\alpha_\nu\) near
\(K_A\) tend to the identity on fixed domains. Since \(K_A\) and \(K_B\) are compact,
shrink their domains to fixed open neighbourhoods $U_A$ of $K_A$ and $U_B$ of
\(K_B\), with \(U_A\Subset U\) and \(U_A\cap U_B\) contained in
the fixed neighbourhood of \(K_A\cap K_B\) where the splitting holds.
For large \(\nu\) one has
\begin{equation}
 \alpha_\nu(U_A)\subset U,\qquad
 \beta_\nu(U_A\cap U_B)\subset W_1,\qquad
 \eta_\nu\circ\beta_\nu=\alpha_\nu\quad\text{on }U_A\cap U_B .
 \label{conv:source-splitting}
\end{equation}
The inclusion \(\alpha_\nu(U_A)\subset U\) follows from
\(U_A\Subset U\) and the small displacement of \(\alpha_\nu\).
The splitting identity for
\(\eta_\nu|_{W_1}\) places \(\beta_\nu(U_A\cap U_B)\) in \(W_1\).
Consequently on \(U_A\cap U_B\),
\[
 f\circ\alpha_\nu=f\circ\eta_\nu\circ\beta_\nu=H_\nu\circ\beta_\nu.
\]
These compositions glue to an immersion \(F_\nu\) on
\(U_A\cup U_B\), a neighbourhood of \(C_1\).
On \(C_0\) the map is \(f\circ\alpha_\nu\), which converges
uniformly to \(f\) there since \(\alpha_\nu\to\Id\).
Choose \(\nu\) large enough for the prescribed error.
\end{proof}

\begin{proof}[Proof of Theorem~\ref{thm:cap}]
The assertion is immediate for \(K=\varnothing\), so assume
\(K\ne\varnothing\). If \(n=1\),
choose a compact convex neighbourhood of \(K\) in the domain
where \(f'\ne0\). Forstneri\v{c}'s noncritical approximation
theorem~\cite[Theorem~3.1]{Forstneric2003} gives uniform
approximation there by entire functions with nonzero derivative.
Cauchy estimates give the required $C^r(K)$ approximation,
which completes the proof for $n=1$.

Assume \(n\ge2\) and choose a compact convex polytope \(P\) with
\begin{equation} \label{conv:initial-polytope}
 	K\subset\Int P\subset P\Subset U.
\end{equation}
We use the finite chain of halfspace cuts of OpenAI~\cite[p.~27]{OpenAI2026}
and An et al.~\cite[proof of Theorem~1.5]{ADGWX2026}, applying
Proposition~\ref{conv:halfspace} at each step to preserve full rank.
Write \(P=\bigcap_{j=1}^m\{\ell_j\le a_j\}\) with nonconstant
real affine functionals \(\ell_j\), and choose a closed polydisc
\(Q=\overline\Delta_R^{\,n}\) containing \(P\) in its interior.
Inside \(Q\), removing the first \(j\) halfspace constraints
gives the compact set \(C_j\):
\begin{equation}
	 C_j=Q\cap\bigcap_{i=j+1}^m\{\ell_i\le a_i\}
 	\qquad (j=0,\ldots,m).
 	\label{conv:finite-chain}
\end{equation}
Every \(C_j\) contains the full-dimensional polytope \(P\).
The endpoints are \(C_0=P\) and \(C_m=Q\), and for \(1\le j\le m\)
one has \(C_{j-1}=C_j\cap\{\ell_j\le a_j\}\).

By \eqref{conv:initial-polytope}, \(K\subset\Int P\). Choose
\(\varepsilon_0>0\) so small that Cauchy estimates turn a uniform error
below \(\varepsilon_0\) on \(P\) into the prescribed \(C^r(K)\) error. 
Start with \(f_0=f\) near \(P\). 
When $C_j\ne C_{j-1}$, some point of $C_j$ satisfies
$\ell_j>a_j$. On the other hand, $C_j$ contains the
full-dimensional polytope $P\subset\{\ell_j\le a_j\}$,
so $\min_{C_j}\ell_j<a_j$. Hence Proposition~\ref{conv:halfspace} supplies 
an immersion $f_j$ near $C_j$ with
$\|f_j-f_{j-1}\|_{C_{j-1}}<\varepsilon_0/(2m)$.
When the sets coincide, keep the preceding map. Since every
\(C_{j-1}\) contains \(P\), the step errors sum on \(P\) to
\(\|f_m-f\|_P<\varepsilon_0/2\).
Theorem~\ref{prod:polydisc-approx} approximates \(f_m\) on \(Q\)
by an entire immersion \(F\) within \(\varepsilon_0/2\).
Thus \(\|F-f\|_P<\varepsilon_0\), which gives the required
\(C^r(K)\) approximation by the choice of \(\varepsilon_0\).
\end{proof}

Theorem \ref{thm:cap} shows that \(\C^n\) satisfies property $S_n$ in 
\cite[Definition~2.1(a)]{Forstneric2004}. 
To obtain Theorem~\ref{thm:main}, we apply the h-principle for 
holomorphic submersions~\cite[Theorem~2.2(a),(b)]{Forstneric2004}
using its equidimensional extension~\cite[p.~1933]{Forstneric2004}.
For completeness, we outline this proof.

\begin{proof}[Proof of Theorem~\ref{thm:main}]
If $K=\varnothing$, apply \cite[Theorem~4.1 and Remark\ 2, p.\ 1933]{Forstneric2004} with the empty approximation 
set and take $V=\varnothing$. Assume henceforth that
$K\ne\varnothing$. Choose a nonnegative plurisubharmonic
exhaustion \(\rho\) of \(X\) with \(\rho^{-1}(0)=K\) and $\rho$ 
strongly plurisubharmonic on $\C^n\setminus K$ 
\cite[Proposition~2.5.1]{Forstneric2017}. For sufficiently small
\(c>0\), the compact set \(L=\{\rho\le c\}\) satisfies
\(K\subset\Int L\subset L\subset U\). It is \(\OO(X)\)-convex
by the equality of holomorphic and plurisubharmonic
hulls~\cite[Theorem 5.1.6]{Hormander1990}.
On a neighbourhood of \(L\), \(f_0\) is a holomorphic immersion
and $\Theta_0=\dd f_0$. 
Apply \cite[Theorem~4.1 and the remark on p.~1933]{Forstneric2004} to the 
pair $(f_0,\Theta_0)$ on $L$ with tolerance $\varepsilon$. This gives a 
homotopy $(f_t,\Theta_t)$ through formal immersion pairs, ending at a global 
holomorphic immersion \(f_1:X\to\C^n\) and its differential 
\(\Theta_1=\dd f_1\). For each $t\in[0,1]$, the homotopy is holonomic on 
$V=\mathring L$ with $\Theta_t|_{TV}=\dd(f_t|_V)$ and 
$\sup_{x\in L}\|f_t(x)-f_0(x)\|<\varepsilon$. 
\end{proof}

%
%
\section{Applications}
\label{sec:applications}

In this section, we apply the preceding results to construct surjective local
biholomorphisms, realize prescribed homotopy and period classes,
and obtain holomorphic symplectic and contact forms on Stein manifolds.
We expect that several further results along these lines are possible.

\begin{corollary}\label{cor:surjective}
Every holomorphically parallelizable Stein manifold \(X\)
of complex dimension \(n\ge1\) admits a surjective local
biholomorphism \(F:X\to\C^n\) with \(F^{-1}(y)\) infinite for
every \(y\in\C^n\). Moreover, \(F\) can be chosen so that
\(\dd F\) is homotopic through continuous complex vector bundle
isomorphisms to any prescribed isomorphism
\(\Theta:TX\to X\times\C^n\).
\end{corollary}

\begin{proof}
It suffices to prove the connected case. Indeed, for a 
disconnected $X$, apply that case on each connected component to the 
restriction of the prescribed bundle isomorphism $\Theta$. The resulting maps 
and bundle homotopies assemble on $X$, and every fibre is infinite.

We adapt the disjoint-ball construction 
in~\cite[proof of Theorem~1.1]{Forstneric2017Surjective},
using Theorem~\ref{thm:main} to preserve full rank and the prescribed
homotopy class of the differential.
Apply Theorem~\ref{thm:main}
with \(K=\varnothing\) and a constant initial map to obtain a
holomorphic immersion \(F_0:X\to\C^n\) and a bundle homotopy
from \(\Theta\) to \(\dd F_0\). Choose a closed coordinate ball
\(B_*\Subset X\) with centre \(x_*\) and coordinate radius \(r_*>0\).
Let \(\sigma>0\) be the smallest singular value of
\(\dd F_0(x_*)\) in these coordinates. Choose 
numbers \(\varepsilon_j>0\) with
\[
 	\sum_{j\ge1}\varepsilon_j<\min\{1/4,r_*\sigma/2\}.
\]
The first bound keeps the later errors on each ball $B_j$ constructed 
in the sequel below \(1/4\); the second keeps the limit differential invertible 
at \(x_*\). Construct \(K_j,B_j,F_j\) inductively. At stage \(j\ge1\), choose
\(K_j\) from a fixed \(\OO(X)\)-convex exhaustion so that it contains
\(B_*\), all previously chosen source balls, and, for \(j>1\),
a neighbourhood of \(K_{j-1}\). Take its exhaustion index at least
\(j\), so that the interiors of the \(K_j\) exhaust \(X\).
Noncompactness of \(X\) gives a point \(x_j\notin K_j\).
The disjoint-ball construction cited above gives a closed coordinate
ball \(B_j\) centred at \(x_j\), disjoint from \(K_j\), such that
\(K_j\cup B_j\) is \(\OO(X)\)-convex. On a slightly larger coordinate ball 
\(B_j'\) disjoint from \(K_j\), take an affine coordinate map \(g_j\) with
\(g_j(B_j)=\overline{B(0,j+2)}\).
The change of frame from \(\dd F_{j-1}\) to \(\dd g_j\) on \(B_j'\) is
\[
 	A_j(x)=\dd g_j(x)\circ(\dd F_{j-1}(x))^{-1}
       \in\GL_n(\C),\qquad x\in B_j' .
\]
Choose a path in $\GL_n(\C)$ from $I$ to $A_j(x_j)$.
For each $x\in B'_j$, concatenate it with the path
\[
  u\longmapsto A_j(x_j+u(x-x_j)),\qquad 0\le u\le1,
\]
written in the ball coordinates. This gives a continuous
homotopy $A_{j,t}(x)$ from $I$ to $A_j(x)$. Choose a smooth cutoff function 
$\chi_j:X\to [0,1]$ supported in $B'_j$, equal to $1$ on a neighbourhood of 
$B_j$, and hence equal to $0$ on a neighbourhood of $K_j$. 
For $0\le s\le1$, set on $B'_j$ 
\[ 
	\widetilde F_{j,s} =F_{j-1}+s\chi_j(g_j-F_{j-1}), 
\] 
\[ 
	\widetilde\Theta_{j,s}(x) = A_{j,s\chi_j(x)}(x)\circ\dd F_{j-1}(x). 
\] 
Extend the pair by $(F_{j-1},\dd F_{j-1})$ outside $B'_j$. This is a homotopy of formal equidimensional submersions starting at $(F_{j-1},\dd F_{j-1})$. It is constant, and hence holonomic, on a neighbourhood of $K_j$. On a neighbourhood of $B_j$ its endpoint is 
\[ 
	(\widetilde F_{j,1},\widetilde\Theta_{j,1}) =(g_j,\dd g_j), 
\] 
so the endpoint pair is holonomic on a neighbourhood of $K_j\cup B_j$. No holonomicity is required in the transition region where $0<\chi_j<1$.
Apply Theorem~\ref{thm:main} to the endpoint pair on \(K_j\cup B_j\)
with tolerance \(\min\{\varepsilon_j,1/4\}\). 
Along the resulting homotopy of pairs, the base maps remain within
$\varepsilon_j$ of $F_{j-1}$ on $K_j$, and the bundle isomorphisms agree
with their differentials near $K_j$. The endpoint is a global
immersion \(F_j:X\to\C^n\) with
\[
	 \|F_j-F_{j-1}\|_{K_j}<\varepsilon_j,\qquad \|F_j-g_j\|_{B_j}<1/4 .
\]
Let \(\Lambda_{j,s}\), \(0\le s\le1\), be the bundle homotopy
from \(\dd F_{j-1}\) to \(\dd F_j\) obtained by concatenating
the bundle components of these two paths.

Summability of the errors on the exhaustion \(K_j\) yields a
locally uniform holomorphic limit \(F=\lim_{j\to\infty}F_j\).
Since \(B_j\subset K_\ell\) for \(\ell>j\), the later errors
on \(B_j\) sum to less than \(1/4\). Together with
\(\|F_j-g_j\|_{B_j}<1/4\), this gives
\begin{equation}\label{app:ball-error}
 	\|F-g_j\|_{B_j}<1/2\qquad(j\ge1).
\end{equation}
Cauchy estimates on \(B_*\), applied on discs in complex unit directions, give
\[
 	\|\dd F(x_*)-\dd F_0(x_*)\|
 	\le r_*^{-1}\sum_{j\ge1}\varepsilon_j<\sigma/2 .
\]
Thus \(\dd F(x_*)\) is invertible. In the trivialization
by \(\dd F_0\), the Jacobians converge locally uniformly:
\[
 	\det\bigl(\dd F_j\circ(\dd F_0)^{-1}\bigr)
 	\longrightarrow \det\bigl(\dd F\circ(\dd F_0)^{-1}\bigr).
\]
By Hurwitz's theorem, 
these nowhere-vanishing determinants have a nowhere-vanishing limit 
on the connected manifold \(X\), since the limit is nonzero at \(x_*\).

Fix an integer $m\ge1$. For every $j>m$, the first segment of
$\Lambda_{j,s}$, coming from $\widetilde\Theta_{j,s}$, is constant on $K_m$,
while on the second segment Cauchy estimates from $K_{m+1}$ to $K_m$ give
\[
 	\sup_{0\le s\le1}\|\Lambda_{j,s}-\dd F_{j-1}\|_{K_m}
 	\le C_m\varepsilon_j
\]
for the concatenated path. The constant \(C_m\) is independent
of \(j\) since \(K_m\subset\Int K_{m+1}\) and \(K_{m+1}\subset K_j\).
Also, \(\dd F_{j-1}\to\dd F\) uniformly on \(K_m\) by Cauchy
estimates. Concatenate the paths \(\Lambda_{j,s}\) on the intervals
\([1-2^{-(j-1)},1-2^{-j}]\) and take \(\dd F\) at time \(1\).
The estimates give continuity at time \(1\) in the compact-open
topology. Since \(\dd F\) is invertible, this is a homotopy
through bundle isomorphisms. Prepending the initial homotopy
from \(\Theta\) to \(\dd F_0\) places $\dd F$ in the desired homotopy class.
For \(|y|\le j+1\) and \(x\in\partial B_j\), the bound
\[
 	|g_j(x)-y|\ge1>|F(x)-g_j(x)|
\]
keeps the straight-line homotopy from \(g_j-y\) to \(F-y\)
away from zero on the boundary. The affine map \(g_j\) sends \(B_j\) 
bijectively onto the closed ball of radius \(j+2\), so $g_j-y$ has a unique zero 
in $\Int B_j$, with local degree $+1$. The degree is therefore \(+1\) throughout
the homotopy. In particular, \(F-y\) has a zero in \(\Int B_j\), so
\[
 	\overline{B(0,j+1)}\subset F(\Int B_j).
\]
Each \(y\in\C^n\) has a preimage in \(\Int B_j\) for all
sufficiently large \(j\). The balls \(B_j\) are pairwise disjoint,
so \(F^{-1}(y)\) is infinite.
\end{proof}

On a Stein manifold \(X\), Majcen~\cite[Theorem~4]{Majcen2007} constructed
\(q\) pointwise linearly independent closed holomorphic
\(1\)-forms with prescribed classes in \(H^1(X;\C)\) whenever
\(1\le q<\dim X\) and \(T^*X\) contains a topologically
trivial rank-\(q\) complex subbundle. For a parallelizable
Stein \(n\)-fold, the full-rank approximation property descends
from \(\C^n\) to its quotients by coverings. The torus case realizes prescribed translation periods, and the \((\C^*)^n\) case gives a full
closed coframe with prescribed integral periods.

\begin{corollary}\label{cor:torus-periods}
\emergencystretch=1em
Let \(X\) be a holomorphically parallelizable Stein manifold of
complex dimension \(n\ge1\).
\begin{enumerate}
\item Every continuous map \(f_0:X\to T\) to a complex torus
\(T=\C^n/\Lambda\) is homotopic to a holomorphic immersion \(f:X\to T\).
\item Given classes \(a_1,\ldots,a_n\in H^1(X;\Z)\),
there is a closed $\C^n$-valued holomorphic $1$-form 
\((\alpha_1,\ldots,\alpha_n)\) on $X$ such that \([\alpha_j]\) is the
image of \(a_j\) in \(H^1(X;\C)\) for every \(j\).
\end{enumerate}
\end{corollary}

\begin{proof}
Theorem~\ref{thm:cap} establishes property $S_n$ for $\C^n$.
Covering invariance of property $S_n$~\cite[Proposition~2.7]{Forstneric2004}
then yields property $S_n$ for $T$ via the quotient map
and for \((\C^*)^n\) via the componentwise exponential.
For either target \(Y\) and a continuous map \(f_0:X\to Y\),
the bundles \(TX\) and \(f_0^*TY\) are trivial. Choose a continuous
complex bundle isomorphism 
\[
 	\Theta_0:TX\longrightarrow f_0^*TY .
\]
The h-principle for 
holomorphic submersions~\cite[Theorem~2.2(a)]{Forstneric2004},
with its equidimensional extension~\cite[p.~1933]{Forstneric2004},
deforms the formal pair \((f_0,\Theta_0)\) to an immersion and its differential.

\smallskip
{\em Proof of \textup{(i)}}: Applying this to the given map \(f_0:X\to T\)
yields a holomorphic immersion \(f:X\to T\).

\smallskip
{\em Proof of \textup{(ii)}}: The circle $S^1 $ is a \(K(\Z,1)\), that is, 
an Eilenberg--Mac Lane space: its fundamental group is $\mathbb Z$, and its higher homotopy groups vanish.
Hence, each cohomology class \(a_j\in H^1(X;\Z)\) 
is represented by a continuous map to \(\C^*\simeq S^1\),
with the generator normalized by positive winding. Together
these maps give \(f_0:X\to(\C^*)^n\). By (i) there exists 
a holomorphic immersion \(F=(F^1,\ldots,F^n):X\to (\C^*)^n\)
homotopic to $f_0$. Pulling back the logarithmic coframe gives the closed 
holomorphic coframe
\[
 	\alpha_j=\frac{1}{2\pi i}\frac{\dd F^j}{F^j},	\qquad 1\le j\le n .
\]
For each piecewise smooth closed curve \(\gamma\),
\[
 	\int_\gamma\alpha_j
 	=\operatorname{wind}(F^j\circ\gamma,0)
 	=\langle a_j,[\gamma]\rangle. \qedhere
\]
\end{proof}

Note that in part~\textup{(i)} of Corollary \ref{cor:torus-periods}, lifting $f$ 
to the universal cover $\C^n$ of $T=\C^n/\Lambda$ 
on the universal cover of each connected component of $X$ produces 
a primitive of the pulled-back invariant coframe, and its increments under 
deck transformations are the periods in \(\Lambda\) given by the 
homomorphism induced by \(f_0\) on that component.

Recall that a \emph{holomorphic symplectic form} on a complex manifold 
$X$ of dimension $2n$ is a (scalar-valued) holomorphic $2$-form $\omega$ 
that is closed, $d\omega=0$, and nondegenerate in the sense that its
top wedge power $\omega^{\wedge n}$ is nowhere zero. 
Thus, $\omega^{\wedge n}$ trivializes the canonical bundle $K_X$ of $X$.
The form $\omega$ is \emph{exact} if $\omega=d\lambda$ for a 
holomorphic $1$-form $\lambda$ on $X$.

A \emph{holomorphic contact form} on a complex manifold
$X$ of dimension $2n+1$ is a (scalar-valued) 
holomorphic $1$-form $\alpha$ such that
\[
  	\alpha\wedge(d\alpha)^{\wedge n}
\]
is nowhere zero, so it trivializes $K_X$.
 Equivalently, $\alpha$ is nowhere zero and the
restriction of $d\alpha$ to $\ker\alpha$ is nondegenerate on each fibre.

On a complex surface, every holomorphic $2$-form is closed, so it is
symplectic if and only if it is nowhere zero. On a complex threefold,
a holomorphic $1$-form $\alpha$ is a contact form if and only if
$\alpha\wedge d\alpha$ is nowhere zero.

Pulling back the standard symplectic and contact forms gives
the next consequences. 

\begin{corollary}\label{cor:low-dimensional-forms}
Let $X$ be a Stein manifold. Then:
\begin{enumerate}
\item If $\dim_{\C}X=2$, $X$ admits an exact holomorphic symplectic
form if and only if \(K_X\) is holomorphically trivial.
\item If $\dim_{\C}X=3$, $X$ admits a holomorphic contact form if and only if 
\(K_X\) is holomorphically trivial.
\end{enumerate}
In both cases, holomorphic triviality of \(K_X\) is equivalent
to \(c_1(TX)=0\) in \(H^2(X;\Z)\).
\end{corollary}

\begin{proof}
For \(n=2,3\), the splitting theorem~\cite[Corollary~8.3.2(2)]{Forstneric2017} gives
\[
 	TX\cong\OO_X^{n-1}\oplus\det TX
   	 \cong\OO_X^{n-1}\oplus K_X^{-1}.
\]
Hence triviality of \(K_X\) implies holomorphic parallelizability.
Since \(c_1(K_X)=-c_1(TX)\), Grauert's principle for line
bundles~\cite{Grauert1958} gives \(K_X\cong\OO_X\) if and only if
\(c_1(TX)=0\). Under these equivalent conditions,
Theorem~\ref{thm:main} gives a local biholomorphism \(F:X\to\C^n\).

\smallskip
{\em Proof of \textup{(i)}}: For \(F=(F^1,F^2)\), the pullback
\[
 	\omega=\dd F^1\wedge\dd F^2=\dd(F^1\,\dd F^2)
\]
is exact and symplectic. Conversely, a holomorphic
symplectic form on a surface trivializes the canonical bundle \(K_X\).

\smallskip
{\em Proof of \textup{(ii)}}: For \(F=(F^1,F^2,F^3)\), the holomorphic $1$-form 
\(\alpha=\dd F^1+F^2\,\dd F^3\) satisfies
\[
 	\alpha\wedge\dd\alpha
	 =\dd F^1\wedge\dd F^2\wedge\dd F^3\ne0 .
\]
Conversely, the contact volume form \(\alpha\wedge\dd\alpha\)
of a holomorphic contact form trivializes the canonical bundle \(K_X\).
\end{proof}

A formal complex contact structure on a Stein
threefold is a pair \((\alpha,\beta)\) with \(\alpha\)
a nowhere zero smooth \((1,0)\)-form and \(\beta\) a nondegenerate
complex alternating smooth $2$-form on 
\(\ker\alpha\)~\cite[Definition~1.1]{Forstneric2020Contact}.
The top-degree form \(\alpha\wedge\beta\) is nowhere zero and is
independent of the extension of \(\beta\) to \(TX\).
Forstneri\v{c}'s general realization
theorem~\cite[Theorem~1.2]{Forstneric2020Contact} gives a contact
structure on a Stein domain diffeotopic to the original manifold.
In dimension three, we complete \(\alpha\) to a smooth coframe
whose last two forms wedge to \(\beta\) on \(\ker\alpha\), and
apply the immersion theorem on \(X\) itself.

\begin{corollary}\label{cor:formal-contact}
Every formal complex contact structure \((\alpha,\beta)\) on a Stein
threefold \(X\) is homotopic through formal complex contact structures 
to \((\theta,\dd\theta|_{\ker\theta})\) 
for a holomorphic contact form \(\theta\) on \(X\).
\end{corollary}

\begin{proof}
Since $\alpha$ is a nowhere zero smooth $(1,0)$-form, 
its kernel $E=\ker\alpha\subset TX$ is a smooth complex vector 
subbundle of rank two. The form $\beta$ is a nowhere zero section of
$\bigwedge^2 E^*=(\det E)^*$, so $\det E$ is smoothly trivial.

By the Oka--Grauert principle~\cite[Theorem~5.3.1(i)]{Forstneric2017},
there is a holomorphic vector bundle $E_{\mathrm{hol}}\to X$ that is
isomorphic to $E$ as a smooth complex vector bundle. Since $X$ is a
Stein threefold and $E_{\mathrm{hol}}$ has rank two, the splitting
theorem~\cite[Corollary~8.3.2(2)]{Forstneric2017} gives
\[
  	E_{\mathrm{hol}}\cong\OO_X\oplus\det E_{\mathrm{hol}}.
\]
The determinant line bundle on the right is smoothly isomorphic to
$\det E$, hence smoothly trivial. It follows that $E=\ker \alpha$ is smoothly trivial.

Choose a smooth coframe $(\eta_1,\eta_2)$ of $E^*$. Since both
$\beta$ and $\eta_1\wedge\eta_2$ are nowhere zero sections of
$\bigwedge^2 E^*$, there is a unique nowhere zero smooth function
$b:X\to\C^*$ such that $\beta=b\,\eta_1\wedge\eta_2$.
Replacing $\eta_2$ by $b\eta_2$, we obtain
$\eta_1\wedge\eta_2=\beta$ on $E$.

To extend these forms to $TX$, choose a smooth Hermitian metric on
$TX$. The restriction of $\alpha$ to the orthogonal complement
$E^\perp$ is a smooth complex line bundle isomorphism
$E^\perp\to X\times\C$. Let $v$ be the section of $E^\perp$ satisfying
$\alpha(v)=1$. The smooth bundle map
\[
  	P:TX\longrightarrow E,\qquad P(w)=w-\alpha(w)v,
\]
is the projection onto $E$ along the line spanned by $v$.
Define $\widetilde\eta_j=\eta_j\circ P$ for $j=1,2$.
Then $(\alpha,\widetilde\eta_1,\widetilde\eta_2)$ is a smooth
$(1,0)$-coframe on $X$: a vector annihilated by all three forms
lies in $E$ and is annihilated by its coframe, so it is zero.
Moreover,
\[
  	(\widetilde\eta_1\wedge\widetilde\eta_2)|_E=\beta.
\]

Apply Theorem~\ref{thm:main} with $K=\varnothing$, a constant initial
map $X\to\C^3$, and the bundle isomorphism
\[
  	\Theta_0:TX\longrightarrow X\times\C^3,\qquad
  	w\in T_xX\longmapsto
  	\bigl(x,(\alpha(w),\widetilde\eta_1(w),\widetilde\eta_2(w))\bigr).
\]
We obtain a holomorphic immersion $F=(F^1,F^2,F^3):X\to\C^3$
and a continuous homotopy through complex bundle isomorphisms from
$\Theta_0$ to $\dd F$. In terms of the component forms, this is a
continuous homotopy of coframes from
$(\alpha,\widetilde\eta_1,\widetilde\eta_2)$ to
$(\dd F^1,\dd F^2,\dd F^3)$.

Reparametrize the homotopy to be constant near both endpoints.
Its component forms then define a continuous section of the pullback
of $(T^{*1,0}X)^{\oplus 3}$ to $X\times[0,1]$ that is smooth near
$X\times\{0,1\}$. By relative smooth approximation, we can replace it
by a smooth section that agrees with it on smaller neighbourhoods of
the endpoints. We choose the approximation pointwise close enough
that the three forms remain a coframe. More precisely, with respect
to the chosen Hermitian metric on $TX$ and the standard metric on
$\C^3$, we may take the operator-norm error at each $(x,t)$ to be
less than half the least singular value of the original
isomorphism there. 
Write $(a_{1,t},a_{2,t},a_{3,t})$ for the resulting smooth family of
coframes. For each $t$, the restrictions of $a_{2,t}$ and $a_{3,t}$
to $\ker a_{1,t}$ form a coframe of that rank-two bundle. Indeed, a
vector in $\ker a_{1,t}$ annihilated by both restrictions is
annihilated by all three forms. Hence
\[
  	\left(a_{1,t},
   	 (a_{2,t}\wedge a_{3,t})|_{\ker a_{1,t}}\right),
  	\qquad 0\le t\le 1,
\]
is a smooth homotopy through formal complex contact structures from
$(\alpha,\beta)$ to
\[
  	\left(\dd F^1,(\dd F^2\wedge\dd F^3)|_{\ker\dd F^1}\right).
\]
For the final part of the homotopy, set
\[
  	\theta_s=\dd F^1+sF^2\,\dd F^3,\qquad 0\le s\le 1.
\]
Since
\[
  	\theta_s\wedge\dd F^2\wedge\dd F^3
  	=\dd F^1\wedge\dd F^2\wedge\dd F^3
\]
is nowhere zero, $(\theta_s,\dd F^2,\dd F^3)$ is a coframe for every
$s$. Thus the pairs
\[
  	\left(\theta_s,
    	(\dd F^2\wedge\dd F^3)|_{\ker\theta_s}\right)
\]
give a second formal contact homotopy, starting at the endpoint of
the first. At $s=1$, the holomorphic form
$\theta=\theta_1=\dd F^1+F^2\,\dd F^3$ satisfies
\[
  	\dd\theta=\dd F^2\wedge\dd F^3,\qquad
  	\theta\wedge\dd\theta
  	  =\dd F^1\wedge\dd F^2\wedge\dd F^3.
\]
Hence $\theta$ is a holomorphic contact form, and the endpoint of
the second homotopy is $(\theta,\dd\theta|_{\ker\theta})$.
Reparametrizing the two homotopies to be constant near their common
endpoint and concatenating them gives the desired smooth homotopy.
\end{proof}

%
%
\appendix
\section{Proof of Lemma~\ref{inv:levi-flat-approximation}}
\label{app:graph-approximation}

We prove polynomial approximation for holomorphic functions near a hypersurface graph over a convex base. The Gaussian--Laplace
kernel construction of Boggess, Dwilewicz, and
Jupiter~\cite[Sections~4--8]{BDJ2008} gives entire functions on
fixed slices. Estimates on an ambient cylinder allow these
functions to be patched and corrected on a fixed strongly convex
domain containing the real convex hull of the target compact set.

The proof is organized as follows. The first step constructs entire approximants with a fixed real slice parameter. The second step proves convergence on the graph and controls the variation of these approximants with respect to the slice parameter. In the final step we patch the fixed-slice approximants by solving a 
$\bar\partial$-equation on a fixed strongly convex domain and then apply 
Oka--Weil approximation.

\begin{proof}[Proof of Lemma~\ref{inv:levi-flat-approximation}]
There is nothing to prove if \(L=\varnothing\). The unitary map 
$R(z_1,z')=(-iz_1,z')$ changes the graph to
\[
 \begin{gathered}
 	\{(\widetilde h(y,u,v)+iy,u+iv):(y,u,v)\in\widetilde\Omega\},\\
 	\widetilde\Omega=\{(y,u,v):(-y,u+iv)\in\Omega\},\qquad
 	\widetilde h(y,u,v)=h(-y,u+iv).
 \end{gathered}
\]
The base \(\widetilde\Omega\subset\R^{2n-1}\) is open and convex,
and \(\widetilde h\) is \(C^2\). It suffices to approximate
\(a\circ R^{-1}\) on \(R(L)\), since composition with \(R\)
preserves polynomials. For the rest of the proof, \(L\) and \(a\)
denote the rotated compact set $R(L)$ and function $a\circ R^{-1}$, respectively. The remaining argument
proceeds in three steps.

\emph{Step 1: Constructing the fixed-slice entire functions.}

Write \(Z=(z,w)=(x+iy,u+iv)\), and let
\[
 	\Phi(y,u,v)=(\widetilde h(y,u,v)+iy,u+iv),
 	\qquad \varpi(Z)=(y,u,v).
\]
Choose bounded convex open sets
\begin{equation}
 	\varpi(L)\Subset\Omega_1\Subset\Omega_2
 	\Subset\Omega_3\Subset\widetilde\Omega.
 	\label{app:graph-bases}
\end{equation}
Indeed, the compact real convex hull of \(\varpi(L)\) lies in
\(\widetilde\Omega\); successive small thickenings by Euclidean
balls give these sets. Multiplication by a smooth cutoff supported
in \(\widetilde\Omega\) and equal to one near
\(\overline{\Omega_3}\), followed by extension by zero, extends
\(\widetilde h\) to a compactly supported \(C^2\) function on
\(\R^{2n-1}\). Use the same notation \(\widetilde h\) and \(\Phi\)
for the extensions, and let \(M=\Phi(\R^{2n-1})\).

Take a cutoff \(\chi\in C_c^\infty(\Omega_3)\) equal to one near
\(\overline{\Omega_2}\). Let $f:M\to\C$ be the compactly supported $C^2$ function given by
\[
 	f(\Phi(Y))=\chi(Y)a(\Phi(Y))\quad(Y\in\Omega_3),
 	\qquad f=0\quad\text{elsewhere on }M.
\]
Thus \(f=a\) near \(L\), and \(f\circ\Phi\) is uniformly
continuous. Choose a finite closed interval \(I\) whose interior
contains \(\widetilde h(\overline{\Omega_3})\). In the real
coordinates \((x,y,u,v)\), set
\[
 	\mathcal K=I\times\overline{\Omega_1},\qquad
 	U=I^\circ\times\Omega_1,\qquad
 	Q=\max_{Z\in\mathcal K}|x-\widetilde h(y,u,v)|.
\]
Fix a separation distance \(d>0\) satisfying
\begin{equation}
 	\dist(\overline{\Omega_1},\supp(\dd\chi))\ge3d.
 	\label{app:graph-separation}
\end{equation}
The existence of these fixed choices follows from
\eqref{app:graph-bases} and \(\chi=1\) near \(\overline{\Omega_2}\).

For a slice parameter \(u_0\in\R^{n-1}\), orient
\[
 	M_{u_0}=\{\Phi(s,u_0,t):s\in\R,\ t\in\R^{n-1}\}
\]
by \((s,t_1,\ldots,t_{n-1})\). The holomorphic volume form
\(\omega=\dd\zeta\wedge\dd\eta_1\wedge\cdots\wedge
\dd\eta_{n-1}\) pulls back to
\[
 	J(s,u_0,t)\,\dd s\,\dd t,
 	\qquad J=(\widetilde h_s+i)i^{n-1}.
\]
With an exponent \(p>2\) and a weight \(\Lambda\ge1\) to be
chosen below, set the following quantities for each $\epsilon>0$:
\begin{align}
 	E_\epsilon(\zeta,\eta;Z;\alpha)
 	&=\frac{\alpha^2}{\epsilon^2}
   	\left((\zeta-z)^2+\Lambda\sum_{k=1}^{n-1}(\eta_k-w_k)^2\right)
  	 -\alpha^p,\notag\\
 	c_{\Lambda,p}
 	&=\frac{i^{-n}\Lambda^{(n-1)/2}}
         {\pi^{n/2}\int_0^\infty e^{-r^p}\,\dd r},
 	\label{app:graph-kernel}\\
 	\mathcal T_\epsilon^{u_0}(f)(Z)
 	&=\frac{c_{\Lambda,p}}{\epsilon^n}
  	 \int_0^\infty\int_{M_{u_0}}
     	 f(\zeta,\eta)e^{E_\epsilon(\zeta,\eta;Z;r)}
    	  r^n\omega\,\dd r.
 	\label{app:graph-integral}
\end{align}
Here $(\zeta-z)^2$ and $(\eta_k-w_k)^2$ are complex squares without conjugation, and the branch of \(\alpha^p\)
on the right half-plane is positive on the positive real axis.
The integral uses the pullback \(J\,\dd s\,\dd t\,\dd r\)
specified above; this accounts for the factor \(i^{-n}\).
For fixed \(\epsilon>0\) and \(u_0\), the integral is entire
in \(Z\). Indeed, $\supp f$ is compact, and when $Z$ lies in a compact subset of $\C^n$,
the integrand and each of its $Z$-derivatives are bounded in modulus by
\[
 	C(r^n+r^N)e^{\mu r^2/\epsilon^2-r^p}
\]
for positive constants \(C,\mu\) and a nonnegative integer \(N\).
This is integrable because
\(p>2\), and justifies differentiation under the integral sign.

%
%
\emph{Step 2: Proving convergence on $L$ and estimating slice differences.}
We first estimate the kernel at a source point $(\zeta,\eta)=\Phi(s,u',t)$ and a target point
\[
	 Z=(\widetilde h(y,u,v)+q+iy,u+iv)\in\mathcal K, \qquad |q|\le Q.
\]
Let \(\sigma=s-y\), \(\tau=t-v\), \(c=u'-u\), and \(B=\sup|\nabla\widetilde h|\). 
Choose a smooth cutoff function $\vartheta:\R\to[0,1]$ which is zero for
\(|\sigma|\le d/4\) and one for \(|\sigma|\ge d/2\). Set
\[
	 A=\frac{\widetilde h(s,u,v)-\widetilde h(y,u,v)}{\sigma}
       -\frac{\vartheta(\sigma)q}{\sigma},\qquad
 	R_0=\widetilde h(s,u',t)-\widetilde h(s,u,v)
       -(1-\vartheta(\sigma))q,
\]
where the two quotients in $A$ at $\sigma=0$ are interpreted as
\(\widetilde h_y(y,u,v)\) and zero, respectively. These real quantities satisfy
\begin{equation}
 	\zeta-z=\sigma(A+i)+R_0,\quad
 	|A|\le A_*:=B+4Q/d,\quad
 	|R_0|\le B(|c|+|\tau|)+|(1-\vartheta)q|.
 	\label{app:graph-decomposition}
\end{equation}
Set
\[
 	\theta=\tfrac12\arctan A,\quad
 	\theta_*=\tfrac12\arctan A_*<\pi/4,\quad
 	b_A=\sqrt{1+A^2},\quad c_0=(1+A_*^2)^{-1/2}.
\]
Choose \(2<p<\pi/(2\theta_*)\) when \(\theta_*>0\), and \(p=3\) otherwise. 
Since \(e^{2i\theta}=(1+iA)/b_A\) and \(e^{2i\theta}(A+i)=ib_A\),
\begin{align}
 	\Rea\bigl(e^{2i\theta}(\zeta-z)^2\bigr)
 	&=-b_A\sigma^2+R_0^2/b_A,\notag\\
 	\Rea\left(e^{2i\theta}\sum_{k=1}^{n-1}(c_k+i\tau_k)^2\right)
 	&=\frac{|c|^2-|\tau|^2-2A c\cdot\tau}{b_A}.
	 \label{app:graph-angle}
\end{align}
The first expression is at most 
\[
	-\sigma^2+C_2(|c|^2+|\tau|^2+(1-\vartheta)^2q^2)
\]
for a constant \(C_2\ge1\). The inequality
\(2|A c\cdot\tau|\le|\tau|^2/2+2A_*^2|c|^2\)
bounds the second expression by \(-c_0|\tau|^2/2+(1+2A_*^2)|c|^2\).
Choose
\[
 	\Lambda_0\ge4C_2/c_0,\qquad
	 C\ge C_2+1+2A_*^2,\qquad
	 0<\delta\le\min\{1,c_0/4,\cos(p\theta_*)\}.
\]
For every \(\Lambda\ge\Lambda_0\) and \(\alpha=re^{i\theta}\),
these bounds give
\begin{equation}
 \Rea E_\epsilon
 \le-\frac{\delta r^2}{\epsilon^2}
          (\sigma^2+\Lambda|\tau|^2)-\delta r^p
       +\frac{\Lambda C r^2}{\epsilon^2}|c|^2
       +\frac{C r^2}{\epsilon^2}(1-\vartheta)^2q^2.
 \label{app:graph-ambient-bound}
\end{equation}
With $(\zeta,\eta)$ and $Z$ fixed, deform the ray of integration
$\alpha=r\in[0,\infty)$ in \eqref{app:graph-integral} to
$\alpha=re^{i\theta}$, $r\ge0$. On the intervening sector,
\(\Rea\alpha^p\ge\cos(p\theta_*)|\alpha|^p\).
The integral over the outer connecting arc is bounded by a polynomial
times $e^{A' r^2/\epsilon^2-c' r^p}$ and tends to zero as $r\to\infty$;
the integral over the inner arc is $O(r^{n+1})$ and tends to zero as $r\to0$. The angle $\theta$ may depend on the
full tuple, including \(q\). We only deform the integral
pointwise, and do not differentiate the angle. The integrable
majorants below justify integration of these identities.

Increase \(\Lambda\ge\Lambda_0\) until
\(CQ^2\le\delta\Lambda d^2/2\), and fix it. If the source
base belongs to \(\supp(\dd\chi)\) and \(|c|\le d\),
\eqref{app:graph-separation} implies
\(\sigma^2+|\tau|^2\ge8d^2\).
When \(|\sigma|\ge d/2\), the last term of
\eqref{app:graph-ambient-bound} vanishes and the negative
\(\sigma\)-term is at most \(-\delta d^2r^2/(4\epsilon^2)\).
When \(|\sigma|<d/2\), one has
\(|\tau|^2\ge31d^2/4\); half the negative \(\tau\)-term
absorbs the \(q\)-term and leaves a bound at least as strong.
Choose a slice distance \(\Delta>0\) such that
\[
 \Delta\le d,\qquad \Lambda C\Delta^2\le\delta d^2/8.
\]
Consequently, for these sources, all \(Z\in\mathcal K\), and
\(|c|\le\Delta\),
\begin{equation}
 \Rea E_\epsilon
 \le-\frac{\delta d^2r^2}{8\epsilon^2}-\delta r^p.
 \label{app:graph-separated-bound}
\end{equation}
The exponent \(p\) was fixed before \(\Lambda\), and
\(\Delta\) afterwards; none depends on \(\epsilon\).

Write \(u(Z)=\Rea w\). The integral defining \(\mathcal T_\epsilon^{u(Z)}\)
also converges absolutely for the constant function $1$ and satisfies
\begin{equation}
 \mathcal T_\epsilon^{u(Z)}(1)(Z)=1.
 \label{app:graph-normalization}
\end{equation}
For fixed \(r>0\) and \(t\), deform the curve
\(\zeta=\widetilde h(s,u(Z),t)+is\) to
\(\zeta=x+is\), where \(x=\Rea z\).
The integrals over the horizontal connecting segments at $s=\pm T$
tend to zero as $T\to\infty$, since \(\widetilde h\) is bounded
and the \(\zeta\)-Gaussian decays there. The Gaussian integrals
in \(s,t\), including the volume form, then equal
\[
 i^n\pi^{n/2}\Lambda^{-(n-1)/2}\epsilon^n r^{-n}.
\]
Multiplication by
\(c_{\Lambda,p}\epsilon^{-n}r^n e^{-r^p}\)
and integration in \(r\) prove
\eqref{app:graph-normalization}.
The contour shift and interchange of integration are justified by absolute
integrability: since $\widetilde h$ is bounded, the $(s,t)$-integral of
the modulus of the original Gaussian integrand is bounded by
\(C\epsilon^n r^{-n}e^{\mu r^2/\epsilon^2}\),
leaving an integrable bound
\(C'e^{\mu r^2/\epsilon^2-r^p}\) after multiplication.

Subtract \(f(Z)\) times \eqref{app:graph-normalization} from
\eqref{app:graph-integral} at \(Z=\Phi(y,u,v)\in L\). Here \(q=0\) and \(c=0\), so
\eqref{app:graph-ambient-bound} and the ray deformation bound
the difference by a constant times the integral of
\[
 |f(\Phi(s,u,t))-f(\Phi(y,u,v))|
 \epsilon^{-n}r^n
 e^{-\delta r^2(\sigma^2+\Lambda|\tau|^2)/\epsilon^2-\delta r^p}
 \,\dd\sigma\,\dd\tau\,\dd r.
\]
The measure in this display has finite mass independent of
$\epsilon$, as seen from the change of variables
$(\sigma,\tau)=(\epsilon/r)(\xi,\upsilon)$.
For each fixed \(\nu>0\), its mass on
\(\sigma^2+|\tau|^2\ge\nu^2\) tends to zero: after this
substitution, the Gaussian tail tends to zero for every
\(r>0\) and is dominated by \(C e^{-\delta r^p}\).
Uniform continuity of \(f\circ\Phi\) controls the complementary
region uniformly on \(L\). Hence
\begin{equation}
 \lim_{\epsilon\to 0} \sup_{Z\in L}
 |\mathcal T_\epsilon^{u(Z)}(f)(Z)-a(Z)| = 0.
 \label{app:graph-moving-limit}
\end{equation}

The second estimate holds on the ambient cylinder:
\begin{equation}
 |\mathcal T_\epsilon^{u_0}(f)(Z)
       -\mathcal T_\epsilon^{u(Z)}(f)(Z)|\le A_f\epsilon,
 \qquad Z\in\mathcal K,\quad |u_0-u(Z)|\le\Delta,
 \label{app:graph-slice-comparison}
\end{equation}
where \(A_f\) is independent of \(\epsilon,Z,u_0\).
For \(u_0\ne u=u(Z)\), join the slices by the \(C^2\) strip
\[
 (\lambda,s,t)\longmapsto
 \Phi(s,(1-\lambda)u+\lambda u_0,t),\qquad0\le\lambda\le1.
\]
On the graph near the support of \(f\), ambient holomorphicity
of \(a\) gives \(\dd a\wedge\omega=0\), so 
\[
 \dd(f\omega)=a\,\dd(\chi\circ\varpi)\wedge\omega.
\]
Away from that patch both sides vanish. The strip parametrization
is \(C^2\), and the pullback of \(f e^{E_\epsilon}\omega\) has
\(C^1\) coefficients. Stokes's theorem therefore applies on a finite
strip whose \((s,t)\)-sides lie outside \(\supp\chi\).
The side integrals vanish, and
\(\dd(e^{E_\epsilon}\omega)=0\) in the source variables because
this is a holomorphic form of top degree.
The difference of the slice integrals is thus an integral
supported over \(\supp(\dd\chi)\). Its coefficients are bounded,
as is the volume of its parameter support, uniformly for the
parameters in \eqref{app:graph-slice-comparison}.
On the original real ray, compact support and \(p>2\)
justify integration in \(r\) after applying Stokes's theorem; after the pointwise ray deformation,
\eqref{app:graph-separated-bound} bounds the modulus of the difference by
\[
 \frac{A'_f}{\epsilon^n}
 \int_0^\infty
   e^{-\delta d^2r^2/(8\epsilon^2)}r^n\,\dd r
 =A'_f\epsilon\int_0^\infty e^{-\delta d^2s^2/8}s^n\,\dd s.
\]
This proves \eqref{app:graph-slice-comparison}; the case
\(u_0=u\) is immediate. The constant may depend on the fixed
function \(a\), the cutoffs, the graph, and \(\mathcal K\).

\emph{Step 3: Solving the $\bar\partial$-equation and obtaining polynomials.}

Let \(\mathcal C=\operatorname{conv}_{\R}L\).
The open set \(U\) is convex and contains \(L\), so
\(\mathcal C\Subset U\). We construct a fixed smooth strongly convex
domain \(D\) with \(\mathcal C\Subset D\Subset U\).
Choose \(\delta_0>0\) with
\(\dist(\mathcal C,\R^{2n}\setminus U)>\delta_0\), and let
\[
 R_{\mathcal C}=\max_{\mathcal C}|Z|,
 \quad r_0=\delta_0/8,\quad
 \kappa=\frac{\delta_0^2}{64(1+R_{\mathcal C}^2)},\qquad
 \rho=\phi_{r_0}*\dist(\,\cdot\,,\mathcal C)^2+\kappa|Z|^2,
\]
where \(\phi_{r_0}\) is a nonnegative smooth mollifier of
integral one supported in \(B(0,r_0)\).
The squared distance to a convex set is convex, so
\(D^2\rho\ge2\kappa\Id\). Moreover,
\[
 \rho\le r_0^2+\kappa R_{\mathcal C}^2\le\delta_0^2/32
       \quad\text{on }\mathcal C,\qquad
 \rho\ge(\delta_0-r_0)^2=49\delta_0^2/64
       \quad\text{outside }U.
\]
The sublevel set \(D=\{\rho<\delta_0^2/4\}\) is bounded,
contains \(\mathcal C\) compactly, and has closure in \(U\).
Since $\rho$ is strongly convex, its only critical point is its unique
global minimizer, at which $\rho<\delta_0^2/4$; 
hence $\dd\rho\ne0$ on $\partial D$.
Thus \(D\) is smooth and strongly convex, in particular
strictly pseudoconvex. It is independent of \(\epsilon\).

Cover the compact set \(u(\mathcal K)\) by finitely many open
sets \(V_j\subset\R^{n-1}\) of diameter less than
\(\Delta/2\), choose \(u_j\in V_j\), and choose a nonnegative
smooth partition of unity \(\psi_j\) on a neighbourhood of
\(u(\mathcal K)\) subordinate to this cover. These choices are
independent of \(\epsilon\). Compose the \(\psi_j\) with
\(u(Z)\). On a fixed neighbourhood of
\(\mathcal K\), let
\[
 	\mathcal S_\epsilon=\sum_j\psi_j\mathcal T_\epsilon^{u_j}(f),
 	\qquad \beta_\epsilon=\bar\partial\mathcal S_\epsilon.
\]
Since each fixed-slice function is entire and
\(\sum_j\bar\partial\psi_j=0\), the pointwise identity
\begin{equation}
 \beta_\epsilon(Z)=\sum_j(\bar\partial\psi_j)(Z)
 \bigl(\mathcal T_\epsilon^{u_j}(f)(Z)
       -\mathcal T_\epsilon^{u(Z)}(f)(Z)\bigr)
 \label{app:graph-gluing}
\end{equation}
holds. The moving-slice value in this identity is a common
scalar subtracted from the sum and is not differentiated.
Where a summand is nonzero, \(|u_j-u(Z)|<\Delta\).
Equations~\eqref{app:graph-moving-limit} and
\eqref{app:graph-slice-comparison} imply
\[
 	\|\beta_\epsilon\|_{L^\infty(\mathcal K)}\le A_1\epsilon,
	 \qquad
 	\lim_{\epsilon\to 0}\|\mathcal S_\epsilon-a\|_{C^0(L)} = 0.
\]
The form \(\beta_\epsilon\) is smooth on a neighbourhood of
\(\overline D\), and
\(\bar\partial\beta_\epsilon=\bar\partial^2\mathcal S_\epsilon=0\).
Range and Siu's theorem~\cite[Theorem~(3.9),
pp.~342--343]{RangeSiu1973} applies in its smooth-boundary case:
\(D\) is bounded and strictly pseudoconvex, and both
\(\beta_\epsilon\) and \(\bar\partial\beta_\epsilon=0\)
are continuous and bounded. Set
\(v_\epsilon=T_1\beta_\epsilon\), where \(T_1\) is the operator
in that theorem. Part~(i) gives \(v_\epsilon\in C^\infty(D)\);
the homotopy identity in part~(ii) and the estimate in part~(iii)
give
\[
 \bar\partial v_\epsilon=\beta_\epsilon,\qquad
 \|v_\epsilon\|_{L^\infty(D)}
 \le C_D\|\beta_\epsilon\|_{L^\infty(D)}
 \le C_D A_1\epsilon.
\]
Because \(D\) is fixed, \(C_D\) is independent of \(\epsilon\).
It follows that
\[
 G_\epsilon=\mathcal S_\epsilon-v_\epsilon\in\OO(D),\qquad
 \lim_{\epsilon\to 0} \|G_\epsilon-a\|_{C^0(L)} = 0.
\]

Real convexity of the compact set \(\mathcal C\) implies its polynomial convexity:
for \(Z_0\notin \mathcal C\), real hyperplane separation gives a complex
linear functional \(\ell\) with
\(\Rea\ell(Z_0)>\sup_{\mathcal C}\Rea\ell\). The entire function
\(e^\ell\), and hence a sufficiently accurate Taylor
polynomial on \(\mathcal C\cup\{Z_0\}\), separates \(Z_0\) from
\(\mathcal C\) in modulus. Since \(\mathcal C\Subset D\), Oka--Weil
approximation~\cite[Corollary 5.2.9]{Hormander1990} gives an entire
function within \(\epsilon/2\) of \(G_\epsilon\) on \(\mathcal C\).
A Taylor polynomial of this function on a ball containing \(\mathcal C\)
then gives a polynomial \(P_\epsilon\) with
\(\|P_\epsilon-G_\epsilon\|_{C^0(\mathcal C)}<\epsilon\).
Consequently,
\[
 \|P_\epsilon-a\|_{C^0(L)}
 \le\epsilon+\|G_\epsilon-a\|_{C^0(L)}.
\]
The right hand side converges to $0$ as $\epsilon \to 0$.
Composing with the rotation \(R\) gives the required
polynomial approximation in the original coordinates.
\end{proof}

\section*{AI Use Disclosure}

The authors developed the proof of the main theorem 
through iterative dialogue with GPT-6-Astra, building on their mathematical 
ideas, insights, and earlier works on the subject. 
GPT-6-Astra also assisted in drafting the manuscript, 
and GPT-6.2-Sol assisted with subsequent revisions and refinements.
The authors checked and improved the proofs, and they take 
full responsibility for the content of the final manuscript.

\section*{Funding}

Y.-H. Du is supported by the CAS Project for Young Scientists in Basic Research, Grant No. YSBR-033.

F. Forstneri\v{c} is supported by the European Union (ERC Advanced grant HPDR, 101053085) and grant P1-0291 from ARIS, Republic of Slovenia.

S.-Y. Xie acknowledges partial support from the National Key R\&D
Program of China under Grants No.~2023YFA1010500 and
No.~2021YFA1003100, from the National Natural Science Foundation of
China under Grants No.~12288201 and No.~12471081, as well as support from the Xiaomi Young Talents Program.

\bibliographystyle{amsplain}

\begin{thebibliography}{10}

\bibitem{AlarconForstneric2025}
Antonio Alarc{\'o}n and Franc Forstneri{\v c}, \emph{Oka-1 manifolds}. 
Math. Z., \textbf{311} (2025) no.~2, art.\ 33. 
\href{https://doi.org/10.1007/s00209-025-03833-4}{doi:10.1007/s00209-025-03833-4}.

\bibitem{AlarconForstnericLopez2021}
Antonio Alarc{\'o}n and Franc Forstneri{\v c}, and Francisco J. L\'{o}pez, 
\emph{Minimal surfaces from a complex analytic viewpoint},
Springer Monographs in Mathematics,
Springer, Cham, 2021. 
\href{https://doi.org/10.1007/978-3-030-69056-4}{doi:10.1007/978-3-030-69056-4}.
       
\bibitem{ADGWX2026}
Sicheng An, Yun-Heng Du, Bin Guo, Peng-Chao Wang, and Song-Yan Xie,
  \emph{Local characterizations of {Oka} manifolds}, arXiv preprint,
  version~4, 6 November 2026.
  \href{https://arxiv.org/abs/2610.10475v4}{arXiv:2610.10475v4}.

\bibitem{AndersenLempert1992}
Erik Anders{\'e}n and L{\'a}szl{\'o} Lempert, 
\emph{On the group of holomorphic automorphisms of {$\mathbb{C}^n$}}, Invent. Math. \textbf{110} (1992), no.~2, 371--388.

\bibitem{BedfordPambuccian1998}
Eric Bedford and Victor V. Pambuccian,
\emph{Dynamics of shift-like polynomial diffeomorphisms of $\C^N$}, Conformal Geometry and Dynamics \textbf{2} (1998), 45--55. 
\href{https://doi.org/10.1090/S1088-4173-98-00027-7}{doi:10.1090/S1088-4173-98-00027-7}.

\bibitem{BellNarasimhan1998}
Steven~R. Bell and Raghavan Narasimhan, 
\emph{Proper holomorphic mappings of complex spaces}, 
in \emph{Complex manifolds}, corrected reprint of the
  1990 edition, Springer, Berlin, 1998,
  pp.~1--38.
\href{https://doi.org/10.1007/978-3-642-61299-2_1}{doi:10.1007/978-3-642-61299-2\_1}.

\bibitem{Bishop1961AJM}
Errett~Bishop, 
\emph{Mappings of partially analytic spaces},
Amer. J. Math. \textbf{83} (1961), 209--242.
\href{https://doi.org/10.2307/2372953}{doi:10.2307/2372953}.

\bibitem{BoggessDwilewicz2004}
Al~Boggess and Roman Dwilewicz, \emph{{CR} approximation on a nonrigid
hypersurface graph in {$\mathbb{C}^n$}}, 
Pacific J. Math. \textbf{216} (2004), no.~2, 201--216.
\href{https://doi.org/10.2140/pjm.2004.216.201}{doi:10.2140/pjm.2004.216.201}.

\bibitem{BDJ2008}
Al~Boggess, Roman Dwilewicz, and Dan Jupiter, 
\emph{{CR} {Runge} sets on hypersurface graphs}, 
J. Geom. Anal. \textbf{18} (2008), no.~4, 980--1001.
\href{https://doi.org/10.1007/s12220-008-9045-8}{doi:10.1007/s12220-008-9045-8}.

\bibitem{BuzzardHubbard2000}
Gregery~T. Buzzard and John~H. Hubbard, 
\emph{A {Fatou--Bieberbach} domain avoiding a neighbourhood of a variety of codimension~2}, 
Math. Ann. \textbf{316} (2000), 699--702.
\href{https://doi.org/10.1007/s002080050350}{doi:10.1007/s002080050350}.

\bibitem{Cartan1958}
Henri Cartan, \emph{Espaces fibr{\'e}s analytiques},
{I}nternational symposium on algebraic topology, pp.\ 97--121,
Universidad Nacional Aut{\'o}noma de M{\'e}xico and UNESCO, 
Mexico City, 1958.

\bibitem{Forster1967}
Otto Forster, \emph{Some remarks on parallelizable {Stein} manifolds},
Bull. Amer. Math. Soc. \textbf{73} (1967), 712--716.
\href{https://doi.org/10.1090/S0002-9904-1967-11839-1}{doi:10.1090/S0002-9904-1967-11839-1}.

\bibitem{Forster1970} O.~Forster, \emph{Plongements des vari\'et\'es de Stein}, 
Comment. Math. Helv. \textbf{45} (1970), 170--184. 
\href{https://doi.org/10.1007/BF02567324}{doi:10.1007/BF02567324}.

\bibitem{Forstneric2003}
Franc Forstneri{\v{c}}, \emph{Noncritical holomorphic functions on {Stein}
  manifolds}, 
Acta Math. \textbf{191} (2003), no.~2, 143--189.
\href{https://doi.org/10.1007/BF02392963}{doi:10.1007/BF02392963}.

\bibitem{Forstneric2004}
Franc Forstneri{\v{c}}, \emph{Holomorphic submersions from {Stein} manifolds}, 
Ann. Inst. Fourier (Grenoble) \textbf{54} (2004), no.~6, 1913--1942.
\href{https://doi.org/10.5802/aif.2071}{doi:10.5802/aif.2071}.

\bibitem{Forstneric2006}  
Franc Forstneri{\v{c}}, 
\emph{Runge approximation on convex sets implies the {Oka} property},
Ann. Math. (2) \textbf{163} (2006), no.~2, 689--707.
\href{https://doi.org/10.4007/annals.2006.163.689}{doi:10.4007/annals.2006.163.689}.

\bibitem{Forstneric2016JEMS}
Franc Forstneri{\v{c}}, 
\emph{Noncritical holomorphic functions on {S}tein spaces}, 
J. Eur. Math. Soc. \textbf{18} (2016), no.~11, 2511--2543.
\href{http://dx.doi.org/10.4171/JEMS/647}{doi:10.4171/JEMS/647}

\bibitem{Forstneric2017}
Franc Forstneri{\v{c}}, 
\emph{{Stein} manifolds and holomorphic mappings: The homotopy
  principle in complex analysis}, second ed., 
  Ergebnisse der Mathematik und
  ihrer Grenzgebiete. 3. Folge, vol.~56, Springer, Cham, 2017.
\href{https://doi.org/10.1007/978-3-319-61058-0}{doi:10.1007/978-3-319-61058-0}.

\bibitem{Forstneric2017Surjective}
Franc Forstneri{\v{c}}, 
\emph{Surjective holomorphic maps onto {Oka} manifolds}, in 
\emph{Complex and symplectic geometry}, Springer INdAM Ser.,
  vol.~21, Springer, Cham, 2017, pp.~73--84.
\href{https://doi.org/10.1007/978-3-319-62914-8_6}{doi:10.1007/978-3-319-62914-8\_6}.

\bibitem{Forstneric2020Contact}
Franc Forstneri{\v{c}}, 
\emph{\textup{h}-principle for complex contact structures
  on {Stein} manifolds}, 
J. Symplectic Geom. \textbf{18} (2020), no.~3, 733--767.
\href{https://doi.org/10.4310/JSG.2020.v18.n3.a4}{doi:10.4310/JSG.2020.v18.n3.a4}.

\bibitem{ForstnericKutzschebauch2022}
Franc Forstneri{\v{c}} and Frank Kutzschebauch,
\emph{The first thirty years of {Anders{\'e}n}-{Lempert} theory},
Anal. Math. \textbf{48} (2022), no.~2, 489--544.
\href{https://doi.org/10.1007/s10476-022-0130-1}{doi:10.1007/s10476-022-0130-1}.

\bibitem{ForstnericRosay1993}
Franc Forstneri{\v{c}} and Jean-Pierre Rosay, 
\emph{Approximation of biholomorphic mappings by automorphisms of {$\mathbb{C}^n$}}, 
Invent. Math. \textbf{112} (1993), no.~2, 323--349.
\href{https://doi.org/10.1007/BF01232438}{doi:10.1007/BF01232438}.
Erratum: Invent. Math. 118 (1994), 573--574.
\href{https://doi.org/10.1007/BF01231544}{doi:10.1007/BF01231544}.

\bibitem{ForstnericSlapar2007MZ}
Franc Forstneri{\v{c}} and Marko Slapar, \emph{{Stein} structures and
  holomorphic mappings}, 
Math. Z. \textbf{256} (2007), no.~3, 615--646.
\href{https://doi.org/10.1007/s00209-006-0093-0}{doi:10.1007/s00209-006-0093-0}.

\bibitem{ForstnericSlapar2007MRL}
Franc Forstneri{\v{c}} and Marko Slapar, 
\emph{Deformations of Stein structures and extensions of holomorphic mappings}, 
Math.\ Res.\ Lett. \textbf{14} (2007), no.~2, 343--357. 
\href{https://doi.org/10.4310/MRL.2007.v14.n2.a15}{doi:10.4310/MRL.2007.v14.n2.a15}.

\bibitem{GiraldoSanchezArellano2025}
Luis Giraldo and Guillermo S{\'a}nchez-Arellano, 
\emph{Local {$H$}-principles for holomorphic partial differential relations},
  Math. Nachr. \textbf{298} (2025), no.~5, 1521--1548.
\href{https://doi.org/10.1002/mana.202300492}{doi:10.1002/mana.202300492}.

\bibitem{Grauert1958}
Hans Grauert, \emph{{Analytische Faserungen {\"u}ber
  holomorph-vollst{\"a}ndigen R{\"a}umen}}, 
Math. Ann. \textbf{135} (1958), 263--273.
\href{https://doi.org/10.1007/BF01351803}{doi:10.1007/BF01351803}.  

\bibitem{GrauertRemmert1979} 
Hans Grauert and Reinhold Remmert,
\emph{Theory of {S}tein spaces}. 
Grundlehren Math.\ Wiss., vol.~236, 
Springer-Verlag, Berlin--New York, 1979. 
\href{https://doi.org/10.1007/978-1-4757-4357-9}{doi:10.1007/978-1-4757-4357-9}.  

\bibitem{Gromov1969} 
M.~L.~Gromov, \emph{Stable mappings of foliations into manifolds}, Izv. Akad. Nauk SSSR Ser. Mat. \textbf{33} (1969), 707--734; English translation: Math. USSR-Izv. \textbf{3} (1969), 671--694. 
\href{https://doi.org/10.1070/IM1969v003n04ABEH000796}{doi:10.1070/IM1969v003n04ABEH000796}.

\bibitem{Gromov1973}
Mikhael Gromov, \emph{Convex integration of differential relations.~{I}},
Math. USSR-Izv. \textbf{7} (1973), no.~2, 329--343.
\href{https://doi.org/10.1070/IM1973v007n02ABEH001940}{doi:10.1070/IM1973v007n02ABEH001940}.

\bibitem{Gromov1986}
Mikhael Gromov, \emph{Partial differential relations}, 
Ergebnisse der Mathematik und ihrer Grenzgebiete. 
  3. Folge, vol.~9, Springer-Verlag, Berlin, 1986.
\href{https://link.springer.com/book/10.1007/978-3-662-02267-2}{doi:10.1007/978-3-662-02267-2}.

\bibitem{Gromov1989}
Mikhael Gromov, 
\emph{Oka's principle for holomorphic sections of elliptic bundles}, 
J. Amer. Math. Soc. \textbf{2} (1989), no.~4, 851--897.
\href{https://doi.org/10.1090/S0894-0347-1989-1001851-9}{doi:10.1090/S0894-0347-1989-1001851-9}.

\bibitem{GromovEliashberg1971}
Mikhael Gromov and Yakov Eliashberg, 
\emph{Nonsingular mappings of {Stein} manifolds}, 
Funct. Anal. Appl. \textbf{5} (1971), no.~2, 156--157.
\href{https://doi.org/10.1007/BF01076422}{doi:10.1007/BF01076422}.

\bibitem{GunningNarasimhan1967}
Robert~C. Gunning and Raghavan Narasimhan, 
\emph{Immersion of open {Riemann} surfaces}, 
Math. Ann. \textbf{174} (1967), no.~2, 103--108.
\href{https://doi.org/10.1007/BF01360812}{doi:10.1007/BF01360812}.

\bibitem{Hirsch1959}
Morris~W.~Hirsch, \emph{Immersions of manifolds}, 
Trans. Amer. Math. Soc. \textbf{93} (1959), no.~2, 242--276.
\href{https://doi.org/10.1090/S0002-9947-1959-0119214-4}{doi:10.1090/S0002-9947-1959-0119214-4}.
  
\bibitem{Hirsch1961} Morris~W.~Hirsch, 
\emph{On imbedding differentiable manifolds in Euclidean space}, 
Ann. of Math. (2) \textbf{73} (1961), 566--571. 
\href{https://doi.org/10.2307/1970318}{doi:10.2307/1970318}.

\bibitem{HoJacobowitzLandweber2012}
Pak~Tung~Ho and Howard~Jacobowitz and Peter~Landweber, 
\emph{Optimality for totally real immersions and independent
              mappings of manifolds into {$\C^N$}},
New York J. Math. \textbf{18} (2012), 463--477.      

\bibitem{Hormander1990}
Lars H{\"o}rmander, 
\emph{An introduction to complex analysis in several variables},
North-Holland Mathematical Library, vol.~7, 3rd ed., 
North-Holland, Amsterdam, 1990. 

\bibitem{Joricke2025}
Burglind J{\"o}ricke,
\emph{Braids, conformal module, entropy, and {Gromov}'s {Oka} principle},
Lecture Notes in Mathematics, vol.~2360, Springer, Cham, 2025.
\href{https://doi.org/10.1007/978-3-031-67288-0}{doi:10.1007/978-3-031-67288-0}.

\bibitem{Kolaric2011}
Dejan Kolari{\v{c}}, 
\emph{Parametric \textup{h}-principle for holomorphic immersions with approximation}, 
Differential Geom. Appl. \textbf{29} (2011), no.~3, 292--298.
\href{https://doi.org/10.1016/j.difgeo.2011.04.028}{doi:10.1016/j.difgeo.2011.04.028}.


\bibitem{Majcen2007}
Irena Majcen, 
\emph{Closed holomorphic {$1$}-forms without zeros on
  {Stein} manifolds}, 
Math. Z. \textbf{257} (2007), no.~4, 925--937.
\href{https://doi.org/10.1007/s00209-007-0153-0}{doi:10.1007/s00209-007-0153-0}.

\bibitem{Narasimhan1960AJM}
Raghavan~Narasimhan, \emph{Imbedding of holomorphically complete complex spaces},
Amer. J. Math. \textbf{82} (1960), 917--934.
\href{https://doi.org/10.2307/2372949}{doi:10.2307/2372949}.

\bibitem{Nash1954}
John Nash, \emph{{$C^1$} isometric imbeddings},
Ann. of Math. (2) \textbf{60} (1954), 383--396.
\href{https://doi.org/10.2307/1969840}{doi:10.2307/1969840}.

\bibitem{OpenAI2026}
{OpenAI}, \emph{Every complex {K3} surface is {Oka}}, preprint,
23 September 2026, version of 6 October 2026.
\url{https://github.com/openai/math/blob/adc7f1241b42e322a6451854ab7e4b4c146bf78a/preprints/Every-complex-K3-surface-is-Oka-September-23-2026/paper.pdf}.

\bibitem{Phillips1967}
Anthony Phillips, \emph{Submersions of open manifolds}, 
Topology \textbf{6} (1967), 171--206.
\href{https://doi.org/10.1016/0040-9383(67)90034-1}{doi:10.1016/0040-9383(67)90034-1}.

\bibitem{Poenaru1962} 
V.~Po\'enaru, \emph{Sur la th\'eorie des immersions}, 
Topology \textbf{1} (1962), 81--100. 
\href{https://doi.org/10.1016/0040-9383(65)90017-0}{doi:10.1016/0040-9383(65)90017-0}.

\bibitem{Ramspott1965} 
K.~J.~Ramspott, \emph{Stetige und holomorphe Schnitte in B\"undeln mit homogener Faser}, 
Math. Z. \textbf{89} (1965), 234--246. 
\href{https://doi.org/10.1007/BF02116867}{doi:10.1007/BF02116867}.

\bibitem{RangeSiu1973}
R.~Michael Range and Yum-Tong Siu,
\emph{Uniform estimates for the $\bar\partial$-equation on domains
with piecewise smooth strictly pseudoconvex boundaries},
Math. Ann. \textbf{206} (1973), 325--354.
\href{https://doi.org/10.1007/BF01355986}{doi:10.1007/BF01355986}.

\bibitem{RosayRudin1988}
Jean-Pierre Rosay and Walter Rudin, 
\emph{Holomorphic maps from \(\C^n\) to \(\C^n\)}, 
Trans. Amer. Math. Soc. \textbf{310} (1988), no.~1, 47--86.
\href{https://doi.org/10.1090/S0002-9947-1988-0929658-4}{doi:10.1090/S0002-9947-1988-0929658-4}.

\bibitem{Smale1959}
Stephen Smale, \emph{The classification of immersions of spheres in 
{E}uclidean spaces}, Ann. of Math. (2) \textbf{69} (1959), 327--344. 
\href{https://doi.org/10.2307/1970186}{doi:10.2307/1970186}.

\bibitem{Varolin2001}
Dror Varolin, \emph{The density property for complex manifolds and geometric
  structures}, 
J. Geom. Anal. \textbf{11} (2001), no.~1, 135--160.
\href{https://doi.org/10.1007/BF02921959}{doi:10.1007/BF02921959}.

\end{thebibliography}
\providecommand{\bysame}{\leavevmode\hbox to3em{\hrulefill}\thinspace}
\providecommand{\MR}{\relax\ifhmode\unskip\space\fi MR }
\providecommand{\MRhref}[2]{%
  \href{http://www.ams.org/mathscinet-getitem?mr=#1}{#2}
}
\providecommand{\href}[2]{#2}

\end{document}